\documentclass[11pt,reqno,a4paper]{amsart}

\usepackage[T1]{fontenc}
\usepackage[utf8]{inputenc}
\usepackage{lmodern}
\usepackage{microtype}
\usepackage{geometry}
\usepackage{amsmath,amssymb,amsthm,mathtools,mathrsfs,bm}
\usepackage{enumitem}
\usepackage{booktabs,array,tabularx}
\usepackage{aliascnt}
\usepackage[numbers,sort&compress]{natbib}
\usepackage[colorlinks=true,linkcolor=blue,citecolor=blue,urlcolor=blue]{hyperref}
\usepackage[nameinlink,noabbrev]{cleveref}

\allowdisplaybreaks
\setlist[itemize]{topsep=4pt,itemsep=2pt,parsep=1pt}
\setlist[enumerate]{topsep=4pt,itemsep=2pt,parsep=1pt}

\numberwithin{equation}{section}
\newtheorem{theorem}{Theorem}[section]
\newaliascnt{proposition}{theorem}
\newtheorem{proposition}[proposition]{Proposition}
\aliascntresetthe{proposition}
\newaliascnt{lemma}{theorem}
\newtheorem{lemma}[lemma]{Lemma}
\aliascntresetthe{lemma}
\newaliascnt{corollary}{theorem}

\aliascntresetthe{corollary}
\theoremstyle{definition}
\newtheorem{assumption}{Assumption}[section]
\newaliascnt{definition}{theorem}
\newtheorem{definition}[definition]{Definition}
\aliascntresetthe{definition}
\theoremstyle{remark}
\newaliascnt{remark}{theorem}
\newtheorem{remark}[remark]{Remark}
\aliascntresetthe{remark}

\crefname{theorem}{theorem}{theorems}
\Crefname{theorem}{Theorem}{Theorems}
\crefname{proposition}{proposition}{propositions}
\Crefname{proposition}{Proposition}{Propositions}
\crefname{lemma}{lemma}{lemmas}
\Crefname{lemma}{Lemma}{Lemmas}
\crefname{corollary}{corollary}{corollaries}
\Crefname{corollary}{Corollary}{Corollaries}
\crefname{definition}{definition}{definitions}
\Crefname{definition}{Definition}{Definitions}
\crefname{remark}{remark}{remarks}
\Crefname{remark}{Remark}{Remarks}
\Crefname{assumption}{Assumption}{Assumptions}

\theoremstyle{plain}
\newtheorem{THM}{Theorem}

\newcommand{\T}{\mathbb T}
\newcommand{\R}{\mathbb R}

\newcommand{\E}{\mathbb E}
\newcommand{\Prob}{\mathbb P}
\newcommand{\dd}{\,\mathrm d}

\newcommand{\Id}{\mathrm{Id}}

\newcommand{\supp}{\operatorname{supp}}

\newcommand{\1}{\mathbf 1}

\newcommand{\loc}{\mathrm{loc}}
\newcommand{\Jac}{\operatorname{Jac}}

\title[Strange attractors in 2D Navier--Stokes equations]{Strange attractors in 2D stochastic Navier--Stokes equations. Part I: SRB measure and entropy formula}

\author{Zeng Lian}
\address{School of Mathematics, Sichuan University, Chengdu, Sichuan 610016, P.~R.~China}
\email{lianzeng@scu.edu.cn}

\author{Rongchang Liu}
\address{School of Mathematics, Sichuan University, Chengdu, Sichuan 610064, P.~R.~China}
\email{rcliu@scu.edu.cn}

\author{Kening Lu}
\address{School of Mathematics, Sichuan University, Chengdu, Sichuan 610064, P.~R.~China}
\email{keninglu@scu.edu.cn}

\author{Jianhua Zhang}
\address{School of Mathematical Sciences, Chengdu University of Technology, Chengdu, 610059, China}
\email{leapfrog@cdut.edu.cn}

\date{}

\thanks{This work was supported by the Fundamental Research Funds for the Central Universities and the National Natural Science Foundation of China (Grant Nos.~12090010, 12090013, 12526207).}

\begin{document}

\begin{abstract}
For the Navier--Stokes equation on $\mathbb T^2$ with saturating finite-rank random forcing, we prove that the sample measures associated with the unique stationary
law are random Sinai--Ruelle--Bowen (SRB) measures whenever the top Lyapunov
exponent is positive. In particular, the Pesin entropy formula holds. 

Our proof is based on a \emph{noise-induced volume transport criterion} that identifies the SRB property for Markovian random dynamical systems in separable Hilbert spaces. Assuming the noise law has dense directions of continuity,  the dense range of the noise derivative 
allows us to extract finite-dimensional volume transverse to the
center-stable directions, and Pesin geometry then transports this volume from the remote past 
to unstable manifolds while eliminating the transverse error.
Preserving domination by the stationary
law yields a nonzero component with absolutely continuous unstable
conditionals, which ergodicity upgrades to the SRB property.
\end{abstract}

\maketitle

\tableofcontents

\section{Introduction}

Turbulent flows exhibit irregular motion across a wide range of spatial and temporal scales, yet their statistical behavior often displays reproducible patterns. Understanding how these statistics arise from the underlying fluid equations is a central problem in the mathematical theory of turbulence. Alongside the study of cascade and scaling laws \cite{Kolmogorov1941a,Kolmogorov1941b}, Kolmogorov emphasized the role of ergodic theory in understanding turbulent motion \cite{Sinai1989}. From this viewpoint, one seeks to describe the statistical laws of turbulence by distinguished invariant measures selected by the dynamics with strong mixing properties.

Ruelle's program gives a geometric form to this statistical viewpoint \cite{RuelleTurbulence,EckmannRuelle}. It proposes that the statistics of dissipative chaotic fluid motion should be described by Sinai--Ruelle--Bowen (SRB) measures supported on strange attractors. 
First constructed for uniformly hyperbolic attractors \cite{Sinai1972,BowenRuelle1975,Ruelle1976}, these measures are distinguished by possessing a positive Lyapunov exponent and conditional measures on unstable manifolds that are absolutely continuous with respect to the induced leaf volume. In finite-dimensional  systems, their physical relevance is typically captured by the property  that an ergodic SRB measure with no zero Lyapunov exponents has a basin of positive Lebesgue measure: for initial points in this basin, time averages of continuous observables converge to their averages with respect to the measure \cite{Pesin1977,PughShub1989}. This can hold even when the attractor itself has zero Lebesgue measure. The significance of such measures is also reflected in the Pesin
entropy formula: local instability accounts fully for the production
of dynamical information, with Kolmogorov--Sinai entropy equal to
the sum of positive Lyapunov exponents
\cite{BlumenthalYoungBanach,LedrappierYoung1985,LedrappierYoung1988,LiShu2013,LuoZhao2024}.

Establishing the existence of such measures for fluid equations would therefore connect their stationary statistics with the geometry of dynamical instability \cite{GallavottiCohen1995,Ruelle2012}. We address this problem for randomly forced two-dimensional Navier--Stokes equations. Under the forcing assumptions stated below, we prove that positivity of the top Lyapunov exponent implies that the stationary sample measures are random SRB measures and that the associated stationary skew product satisfies the Pesin entropy formula relative to the noise. The positivity of the top Lyapunov exponent is addressed in the companion paper \cite{LianLiuLuZhang2026}. Consider the Navier--Stokes equations on $\mathbb T^2$ in the vorticity form,
\begin{align}\label{eq:NS-intro}
  \dd w+\bigl[-\nu \Delta w+\left(\mathcal Kw\right)\cdot\nabla w\bigr]\dd t
  =F\,\dd t+\sum_{j=1}^d g_j\,\dd W_j(t),
\end{align}
where $\mathcal K$ is  the Biot-Savart operator, $F$ is a deterministic smooth forcing, $\{W_j\}$ are independent standard Brownian motions over the canonical Wiener space $(\Omega,\mathcal F,\mathbb P)$ and $g_j$ are smooth noise coefficients. 

\begin{THM}\label{thm:a}
Assume the Brownian forcing is saturating in the sense of \eqref{eq:brownian-hormander}. Then \eqref{eq:NS-intro} has a unique stationary measure $\rho$ such that, provided the top Lyapunov exponent satisfies $\lambda_1>0$, the corresponding sample measure $\mu_{\omega}$ is SRB for $\mathbb P$-almost every $\omega$,  and the stationary skew product satisfies the Pesin entropy formula 
\begin{align}
 h_{\mu}(\Phi\mid\mathbb P)
 =\sum_{\lambda_i>0}m_i\lambda_i,
\end{align}
where $\Phi$ is the time-one skew product generated by the solution map, $\mu=\mu_{\omega}\mathbb{P}(\dd\omega)$ is the skew invariant measure, $h_{\mu}(\Phi\mid\mathbb P)$ is the relative metric entropy,  $\lambda_i$ are the distinct Lyapunov exponents  and
$m_i$ are their multiplicities.   

The same conclusions also hold for saturating bounded degenerate noise considered in \cite{KNS20}. 
\end{THM}

We refer to \Cref{thm:main-application-NS} and \Cref{sec:ns-applications} for the precise statements.  Existence and uniqueness of the stationary measure $\rho$ for these classes of forcing have been established in \cite{HM06,HM08,KuksinShirikyan,KNS20}. However, since the  sample measures $\mu_{\omega}$ are the pullback limits of $\rho$ (see \cite{Arnold} and \Cref{prop:correspondence-Markov-measures}),  uniqueness and mixing of $\rho$ established in these works do not by themselves guarantee the SRB property, i.e.,  absolute continuity of the conditional measures of $\mu_{\omega}$ on unstable manifolds. Theorem~\ref{thm:a} shows that under the saturation condition,
positivity of the top Lyapunov exponent implies the SRB property
of the sample measures. The entropy formula then follows directly from the SRB property by \cite{LiShu2013,LuoZhao2024}.

To obtain the SRB property, we develop a \emph{noise-induced volume transport criterion} for Markovian random dynamical systems on separable Hilbert spaces. Theorem~\ref{thm:a} follows by verifying its hypotheses. We state an informal version here; the precise formulation is given in \Cref{thm:noise-induced-volume-transport}.

\begin{THM}\label{thm:b}
Consider a Markovian random dynamical system on a separable Hilbert space with an ergodic stationary measure. Assume that its state and derivative maps are injective, its derivative cocycle has a negative essential Lyapunov exponent, and its sample measures are carried by a strictly invariant random compact set.

Under suitable smoothness and integrability assumptions, suppose that the noise law has a dense set of continuity directions and that the noise (Malliavin) derivative has dense range on a set of positive stationary state--noise probability. If the top Lyapunov exponent is positive, then the sample measures form a random SRB family and the stationary skew product satisfies the Pesin entropy formula.
\end{THM}

For many classical dissipative evolution equations of the type
treated in \cite{Temam1997}, including parabolic, wave and dispersive
equations, injectivity of the solution and tangent maps, negativity
of the essential Lyapunov exponent, and the existence of a strictly
invariant random compact set carrying the sample measures can be
verified using standard PDE estimates and random attractor theory
under suitable additive forcing. The requirement that the noise law
have dense directions of continuity is also satisfied by the usual
Brownian forcing and by bounded decomposable noise with absolutely
continuous coordinate laws. Thus the main additional difficulties
are to establish dense range of the noise derivative and positivity
of the top Lyapunov exponent.
In particular, the dense range assumption could be verified by  propagations through nonlinear terms as in \cite{HM06,HM11,FoldesGlattHoltzRichardsThomann2015,KNS20,LiuLuNLW2026,LiuLuShiSNLS2026}. As for positivity of the top Lyapunov exponent, except for some  finite dimensional  models referenced in \cite{Arnold} and recent advances in  
\cite{BBPS,BedrossianBlumenthalPunshonSmith2022,BP,ChemnitzEngel2023,Baxendale}, little is known for infinite dimensional random dynamical systems.  

For Markovian random dynamical systems in finite dimensional compact Riemannian manifolds, \cite{LedrappierYoung1988} proved that if the stationary measures are absolutely continuous with respect to the Lebesgue measure and the system has a positive Lyapunov exponent, then the sample measures are SRB. Later, \cite{BlumenthalYoungRandom} give a different proof of the same result, by a geometric idea of transporting a volume contained in the density from the remote past. Our proof of the abstract criterion is inspired by the geometric method of \cite{BlumenthalYoungRandom} but is different due to the following challenges. 

First, there is no Lebesgue like canonical reference measure in infinite dimension. One might instead require the stationary measure to be
absolutely continuous with respect to some nondegenerate Gaussian measure, a question that has received considerable attention in the
study of stationary measures for SPDEs \cite{DaPratoZabczyk1996}. For the two-dimensional Navier--Stokes equations with a class of non-degenerate noise, \cite{CoeHairerTolomeo2025} recently proved equivalence with the Gaussian
invariant measure of the corresponding linear equation. However, such a requirement is usually challenging when the forcing is degenerate and the problem remains open for the 2D Navier-Stokes. In general, such absolute continuity
can fail even for nondegenerate diffusion in Hilbert space, as shown in \cite{Tolmachev1999}. A major advance of \Cref{thm:b} is that it is reference measure free, where the volume we need comes directly from the noise.
Since the unstable
space is finite-dimensional, the dense range of the noise derivative
allows us to choose finitely many directions of continuity of the noise
law whose images span a complement to the center-stable space on a set
of positive probability. Varying these coordinates gives a family of
disks. The conditional noise densities give positive mass to transverse
points on these disks, and stationarity ensures that their combined
endpoint measure is dominated by the stationary measure.

Second, the time-one maps of parabolic equations need not be onto,
whereas Blumenthal and Young work with random diffeomorphisms
\cite{BlumenthalYoungRandom}. The disks constructed above lie in the phase space, but the unstable manifold through a point depends on its past. We therefore work on the natural extension and retain the stationary
history that produced each selected endpoint. After iterating the disks forward a fixed number of steps, their tangents lie in unstable
cones on a set of positive mass. From this point on, we can trace a
piece of an image disk back to its source by inverting its projection
onto the next unstable space in graph coordinates. Along long returns
to a Pesin block, the transported pieces approach local unstable
manifolds in $C^1$, with uniformly bounded volume distortion. 

It remains to control the mass during transport to establish the
SRB property. As the density in \cite{BlumenthalYoungRandom} is assumed to be continuous, a positive lower bound for
the stationary density on a source ball provides a fixed amount of
volume to transport. 
In our setting, the densities on the disks may
vanish, so positive total mass alone gives no uniform control of the
normalized densities on the pieces we retain. We restrict to bounded source densities and retain pieces whose
average density is uniformly bounded away from zero. An overlap
estimate ensures that, after rescaling, these pieces carry a fixed
positive amount of mass dominated by the pullback distributions
of the stationary measure, and  bounded distortion gives uniform bounds on their
normalized densities after transport. Taking a weak limit while retaining the labels and coordinates of
the local unstable manifolds preserves these bounds and yields
a nonzero submeasure of the stationary extension with absolutely
continuous unstable conditionals. Ergodicity
then gives the SRB property for the whole stationary extension, thereby implying the entropy formula.

We end the introduction by  related  existing results for infinite dimensional dynamical systems. 
Nonuniform hyperbolic theory for infinite-dimensional systems was
initiated by \cite{Ruelle}. Strange attractors carrying SRB
measures were constructed for periodically forced parabolic equations
near Hopf bifurcations in \cite{LuWangYoung2013}, with an application
to the Brusselator. Existence results for a class of partially
hyperbolic attractors in Hilbert and Banach spaces were obtained in
\cite{LianLiuLu2016,LianLiuLu2017}. Absolute continuity of stable
foliations for mappings of Banach spaces was established in
\cite{BlumenthalYoungStable2017}. Ruelle's entropy inequality for random dynamical systems in Banach
spaces was established in \cite{LiShu2014}. Pesin entropy formulas and
characterizations of SRB measures have also been established for
deterministic mappings of Banach spaces
\cite{BlumenthalYoungBanach} and for random systems in Hilbert and
Banach spaces \cite{LiShu2013,LuoZhao2024}. A related connection
between dynamical instability and turbulent statistics was established
in \cite{BBPS}, where positivity of the Lagrangian Lyapunov exponent
leads to weak anomalous dissipation and Yaglom's law for passive
scalars advected by stochastic fluid flows.

\section{Settings and main results}
\label{sec:settings-main}
In this section, we give the necessary settings and assumptions, and then state the formal version of our main results. 

\subsection{Markovian RDS setting and random SRB measures}

Let $X$ be a separable Hilbert space with Borel sigma-algebra
$\mathcal B(X)$, and let $\mathscr E$ be a separable Banach space equipped
with a Borel probability measure $\ell$. Put
\begin{align*}
 \Omega=\mathscr E^{\mathbb Z},\qquad
 \Prob=\ell^{\mathbb Z},\qquad
 \Omega^+=\mathscr E^{\mathbb N_0},\qquad
 \Prob^+=\ell^{\mathbb N_0}, \qquad \Omega^-=\mathscr E^{\mathbb Z_{<0}}, 
\end{align*}
with the product topologies and Borel sigma-algebras, and let
$\mathfrak p^+:\Omega\to\Omega^+$ be the future projection,
$\mathfrak p^+\omega=(\omega_j)_{j\ge0}$. We equip $\Omega$ with the product metric
\begin{align*}
 d_\Omega(\omega,\widetilde\omega)
 =\sum_{j\in\mathbb Z}2^{-|j|-1}
   \frac{\|\omega_j-\widetilde\omega_j\|_{\mathscr E}}
        {1+\|\omega_j-\widetilde\omega_j\|_{\mathscr E}}.
\end{align*}
If $\omega_j=\widetilde\omega_j$ for all $j\ge -n$, then
\begin{align}\label{eq:omega-distance}
 d_\Omega(\omega,\widetilde\omega)
 \le \sum_{j<-n}2^{-|j|-1}
 =2^{-n-1}=:\varepsilon_n,\qquad n\ge0.
\end{align}
We write $\theta$ for the left shift on either sequence space: $(\theta\omega)_j=\omega_{j+1}$, 
where $j\in\mathbb Z$ on $\Omega$ and $j\in\mathbb N_0$ on
$\Omega^+$. Both shifts preserve their respective product measures,
and the shift on $\Omega$ is invertible.

A jointly Borel measurable map $S:X\times\mathscr E\to X$
defines the Markov kernel
\begin{align}\label{eq:markov-kernel}
 P(x,A)=\int_{\mathscr E}\1_A(S(x,\eta))\,\ell(\dd\eta),
 \qquad A\in\mathcal B(X).
\end{align}
Its action on the space $\mathcal P(X)$ of Borel probability
measures is given by
\begin{align*}
 (\rho P)(A)=\int_X P(x,A)\,\rho(\dd x),
 \qquad \rho\in\mathcal P(X),\quad A\in\mathcal B(X).
\end{align*}
A probability measure $\rho$ is stationary if $\rho P=\rho$.

For $\omega\in\Omega$ or $\omega\in\Omega^+$, set
$f_\omega x=S(x,\omega_0)$.
On $Y=\Omega\times X$ and $Y^+=\Omega^+\times X$, define
\begin{align*}
 \Phi(\omega,x)=(\theta\omega,f_\omega x),\quad 
 \Phi^+(\omega^+,x)=(\theta\omega^+,f_{\omega^+}x).
\end{align*}
The projection $p^+:Y\to Y^+$ given by
$p^+(\omega,x)=(\mathfrak p^+\omega,x)$ satisfies
\begin{align*}
 p^+\circ\Phi=\Phi^+\circ p^+.
\end{align*}
For $\omega\in\Omega$, set $f_\omega^0=\operatorname{Id}_X$ and
\begin{align}\label{eq:forward-iteration}
 f_\omega^n=f_{\theta^{n-1}\omega}\circ\cdots\circ f_\omega,
 \qquad n\ge1.
\end{align}
Then the cocycle identity holds:
\begin{align*}
 f_\omega^{m+n}=f_{\theta^m\omega}^n\circ f_\omega^m,
 \qquad m,n\in\mathbb N_0.
\end{align*}
The same notation is used on $\Omega^+$.

\begin{definition}\label{def:RDS}
The cocycle $f:\mathbb N_0\times\Omega\times X\to X$,
$f(n,\omega,x)=f_\omega^n x$, is called a Markovian random
dynamical system (RDS). Its associated skew product is $\Phi$,
and $\Phi^+$ is its one-sided factor under $p^+$. The system is of class $C^2$ if each $f_\omega$ is twice continuously Fr\'echet differentiable, the
state and derivative evaluation maps
\begin{align*}
 (\omega,x)\mapsto f_\omega(x),\qquad
 (\omega,x,h)\mapsto Df_\omega(x)h,\qquad
 (\omega,x,h,k)\mapsto D^2f_\omega(x)[h,k]
\end{align*}
are jointly Borel, and the corresponding local $C^2$ norms are
measurable in $\omega$.
\end{definition}

We refer to \cite{Arnold} for the general theory of RDS.
In the applications below, we use noise blocks of unit length.
For Brownian forcing \eqref{eq:finite-rank-ns}, $\mathscr E$ is the space of Brownian
increment paths on $[0,1]$; for decomposable coloured forcing 
\eqref{eq:KS-Haar-block} in \eqref{eq:KS-NS},
it is the space of forcing blocks on $[0,1]$.
The map $S$ is the time-one solution map, and $f$ is the
corresponding discrete-time solution cocycle.

Stationary measures of the Markov kernel $P$ in
\eqref{eq:markov-kernel} correspond one-to-one to invariant
Markov measures of the associated RDS $f$; see \cite{Arnold}. For any $\mu\in\mathcal P(\Omega\times X)$ with marginal $\Prob$, the disintegration theorem gives the decomposition 
\begin{align*}
 \mu(\dd\omega,\dd x)=\mu_\omega(\dd x)\Prob(\dd\omega),
\end{align*}
where $\mu_\omega$ are called the sample measures of $\mu$. 
\begin{definition}
A probability measure $\mu$ on $\Omega\times X$ is called an
invariant Markov measure for the RDS $f$ if it has marginal
$\Prob$, satisfies $\Phi_*\mu=\mu$, and the probability kernel $\omega\mapsto\mu_\omega$ formed by the sample measures is measurable
with respect to the past sigma-algebra
$\mathcal F^-=\sigma(\omega_j:j<0)$.
\end{definition}
A measure-preserving system $(Z,m,T)$ on a probability
space $Z$ with probability measure $m$ invariant under the transformation $T$ is called ergodic if $m(B)\in\{0,1\}$ for every
measurable $B\subset Z$ with
$m(T^{-1}B\mathbin{\triangle} B)=0$.
We call an invariant Markov measure $\mu$ ergodic if
$(Y,\mu,\Phi)$ is ergodic, and a stationary measure $\rho$
ergodic if $(Y^+,\Prob^+\otimes\rho,\Phi^+)$ is ergodic.

The following correspondence relates stationary laws of the Markov
kernel to invariant Markov measures of the RDS; see  \cite[Theorem~1.7.2]{Arnold}.

\begin{proposition}\label{prop:correspondence-Markov-measures}
Stationary probability measures of $P$ are in one-to-one
correspondence with invariant Markov measures of the associated RDS.
For a stationary probability measure $\rho$, the corresponding Markov 
sample measures are given by
\begin{align*}
 \mu_\omega=\lim_{n\to\infty}
 (f_{\theta^{-n}\omega}^{\,n})_*\rho,
\end{align*}
where the limit exists weakly for $\Prob$-almost every $\omega$.
They satisfy $(f_\omega)_*\mu_\omega=\mu_{\theta\omega}$ almost
surely and  
$\rho=\int_\Omega\mu_\omega\,\Prob(\dd\omega)$.
\end{proposition}

Given an RDS $f$ with invariant measure $\mu$, under mild conditions, the derivative
cocycle admits a Lyapunov splitting, and Pesin theory provides
finite-dimensional unstable manifolds; see
\Cref{thm:imported-random-pesin}.
When $\mu$ is ergodic, the distinct Lyapunov exponents and their
multiplicities are constant $\mu$-almost everywhere and are denoted
by $\lambda_i$ and $m_i$, respectively. In this case, the notion of random Sinai--Ruelle--Bowen (SRB) measures is defined as follows. 

\begin{definition}\label{def:SRB}
The sample family $\{\mu_\omega\}$ is called
a random SRB family if
\begin{enumerate}
  \item $\lambda_1>0$  and 
  \item for $\mathbb P$-almost every $\omega\in \Omega$, the sample measure $\mu_\omega$ has absolutely continuous conditional measures  with respect to the
  induced Hilbert volume on the unstable manifolds. 
\end{enumerate}
We also call the associated invariant measure $\mu$ a random
SRB measure and the second property the SRB property. 
\end{definition}
More precisely, $\mu$ has the SRB property if, for every countably generated measurable partition $\zeta$ of a $\mu$-conull Borel subset of $\Omega\times X$ subordinate to unstable manifolds in the sense of \Cref{def:subordinate-partition}, the conditional probability of $\mu$ on $\zeta(z)$ is absolutely continuous with respect to the induced Hilbert volume on $\zeta(z)$ for $\mu$-almost every $z$.
It suffices to verify this condition for one such partition; see \cite[Lemma~5.1]{LuoZhao2024}.

\subsection{Main results}
In this section, we first state the necessary assumptions and then state the main results. 
In what follows, a strictly invariant random compact set $K$
carrying the sample measures $\mu_{\omega}$ for the RDS $f$ is a map $K:\Omega\to 2^X$ with nonempty compact
values such that $\omega\mapsto\operatorname{dist}(x,K(\omega))$
is Borel measurable for every $x\in X$ and 
\begin{align*}
  f_\omega K(\omega)=K(\theta\omega), \, \text{ and }
  \mu_\omega(K(\omega))=1
 \end{align*}
for every $\omega$ in a $\theta$-invariant Borel subset of
$\Omega$ of full $\Prob$-measure.

\begin{assumption}
\label{ass:regular-markov-pesin}
We impose the following Markov--Pesin assumptions on the
Markovian RDS $f$ and its stationary probability measure $\rho$.
\begin{enumerate}[label=\textup{(P\arabic*)},leftmargin=3.2em]
\item \label{P:ergodic}
The one-sided  system
$(Y^+,\Prob^+\otimes\rho,\Phi^+)$ is ergodic. 

\item \label{P:pesin}
The cocycle has the $C^2$ regularity specified in \Cref{def:RDS}. On an invariant full-measure subset 
$\Omega_0\subset\Omega$, $f_\omega$ and $Df_\omega(x)$ are injective for
every $x\in X$. Besides, there is a strictly invariant random compact set $K$
carrying the sample measures such that
\begin{align}\label{eq:geometric-regularity}
 \int_\Omega\log^+\|f_\omega\|_{C^2(B(K(\omega),1),X)}
 \,\Prob(\dd\omega)<\infty.
\end{align}
Furthermore, 
\begin{align}\label{eq:geometric-essential-exponent}
 \ell_\alpha(\omega,x)=\lim_{n\to\infty}\frac1n
 \log|Df_\omega^n(x)|_\alpha<0
 \quad\text{for }\mu\text{-almost every } (\omega,x), 
\end{align}
where $|T|_\alpha$ denotes the Kuratowski measure of
noncompactness of $T(\overline B_X(0,1))$ for a bounded linear
operator $T:X\to X$. 

\item \label{P:positive}
The top Lyapunov exponent satisfies $\lambda_1>0$.
\end{enumerate}
\end{assumption}

\begin{remark}
Hypothesis~\ref{P:pesin} does not require compact one-step
derivatives. This allows the abstract criterion to cover
damped hyperbolic or dispersive systems when its remaining
hypotheses are satisfied.
The negative index of compactness expresses exponential decay
of the noncompact part of the derivative cocycle.
Together with Hypothesis~\ref{P:positive}, it yields a
finite-dimensional unstable bundle separated from the
center-stable spectrum.
In the Navier--Stokes applications below, the one-step
derivatives are compact, and hence $\ell_\alpha=-\infty$.
\end{remark}

The RDS generated by an SPDE need not be invertible on the
state space: our assumptions require injectivity of the state
maps $f_{\omega}$ but not surjectivity.
To study unstable manifolds, we therefore pass from the
one-sided stationary system
$(Y^+,\Prob^+\otimes\rho,\Phi^+)$ to its natural extension that records complete stationary histories.
By \Cref{prop:sample-martingale}, this extension is realized,
modulo null sets, by the canonical invariant Markov lift
$(Y,\mu,\Phi)$, with $(p^+)_*\mu=\Prob^+\otimes\rho$.
In particular, \ref{P:ergodic} implies its ergodicity.
The noise hypotheses below concern the one-step map $S$,
while the SRB property is formulated on this stationary extension.

Let $\mathcal U$ be a separable Hilbert space  continuously and injectively embedded in $\mathscr E$ by $\iota$. Denote by $\tau_h(\xi)=\xi+\iota h, \, h\in \mathcal U, \xi\in \mathscr E$ the shift along $h$ on $\mathscr E$, and let 
\begin{align}\label{eq:subsapce-continuity}
\mathsf C(\ell)=\left\{h\in \mathcal U: \lim _{t \rightarrow 0}\left\|\left(\tau_{t h}\right)_* \ell-\ell\right\|_{\mathrm{TV}}=0\right\} 
\end{align}
be the subspace of continuity of the measure $\ell$ as in \cite{Bogachev2010}.  The \emph{noise derivative}, when it exists, is the bounded linear
operator $\mathbb D S(x,\xi):\mathcal U\to X$ characterized by
\begin{align}\label{eq:noise-derivative-definition}
 \mathbb D S(x,\xi)h
 =\left.\frac{\mathrm d}{\mathrm dt}
 S(x,\xi+t\iota h)\right|_{t=0}.
\end{align}
In the Gaussian application, $\mathcal U$ is the Cameron--Martin
space, and $\mathbb D S$ is differentiation along Cameron--Martin
directions, which is identified with the endpoint Malliavin derivative
in the Brownian example below.
For decomposable noise, it is the derivative of the solution with
respect to the forcing.

\begin{assumption}
\label{ass:regular-noise-coordinates}
The RDS satisfies the regular noise coordinates assumption if the following conditions hold. 
\begin{enumerate}[label=\textup{(N\arabic*)},leftmargin=3.2em]
\item\label{N:coordinates}
The subspace of continuity of $\ell$ is dense in $\mathcal U$: $\overline{\mathsf C(\ell)}^{\mathcal U}=\mathcal U$. 

\item\label{N:regularity}
For every $(x,\xi)\in X\times\mathscr E$, the noise derivative
$\mathbb D S(x,\xi):\mathcal U\to X$ in
\eqref{eq:noise-derivative-definition} exists as a bounded linear
operator, and  for every finite-dimensional subspace
$F\subset\mathsf C(\ell)$, the  map $F\ni h\longmapsto S(x,\xi+\iota h)$ is  $C^2$. 
\end{enumerate}
\end{assumption}

Condition~\ref{N:coordinates} supplies finite-dimensional volume, while
\ref{N:regularity} allows its image under the endpoint map to be studied
geometrically.

We are now ready to state our main result. 

\begin{theorem}[Noise-induced volume transport criterion]
\label{thm:noise-induced-volume-transport}
Let a Markovian RDS $f$ and its stationary probability measure $\rho$ be given. 
Under \Cref{ass:regular-markov-pesin} and  \Cref{ass:regular-noise-coordinates}, assume 
\begin{align}\label{eq:main-dense-noise-range}
 (\rho\otimes\ell)
 \bigl\{(x,\xi):
 \overline{\operatorname{Ran}\mathbb D S(x,\xi)}^{\,X}=X
 \bigr\}>0.
\end{align}
Then the sample family $\{\mu_\omega\}$ is a random SRB family, and the
associated stationary skew product satisfies the Pesin entropy formula 
\begin{align*}
 h_\mu(\Phi\mid\Prob)=\sum_{\lambda_i>0}m_i\lambda_i<\infty.
\end{align*}
Here $\lambda_i$ and $m_i$ are the distinct Lyapunov exponents
and their multiplicities. 
\end{theorem}

Section~\ref{sec:noise-criterion-proof} proves Theorem~\ref{thm:noise-induced-volume-transport}.  We then apply \Cref{thm:noise-induced-volume-transport} to the two-dimensional stochastic Navier--Stokes equations and obtain the following result in \Cref{sec:ns-applications}. 
\begin{theorem}\label{thm:main-application-NS}
Consider the Navier--Stokes equations on $\mathbb T^2$ in the vorticity form,
\begin{align*}
  \dd w+\bigl[\nu Aw+B(\mathcal Kw,w)\bigr]\dd t
  =F\,\dd t+\sum_{j=1}^d g_j\,\dd W_j(t),
\end{align*}
Assume the Brownian forcing is saturating in the sense of \eqref{eq:brownian-hormander}. Then the system has a unique stationary measure $\rho$ such that, provided the top Lyapunov exponent satisfies $\lambda_1>0$, the corresponding sample measure $\mu_{\omega}$ is SRB for $\mathbb P$-almost every $\omega$,  and the stationary skew product satisfies the Pesin entropy formula 
\begin{align}
 h_{\mu}(\Phi\mid\mathbb P)
 =\sum_{\lambda_i>0}m_i\lambda_i,
\end{align}
where $\Phi$ is the time-one skew product generated by the solution map, $\mu=\mu_{\omega}\mathbb{P}(\dd\omega)$ is the skew invariant measure, $h_{\mu}(\Phi\mid\mathbb P)$ is the relative metric entropy,  $\lambda_i$ are the distinct Lyapunov exponents  and
$m_i$ are their multiplicities.   The same conclusions also hold for saturating bounded degenerate noise as described in \Cref{sec:bounded-noise-NS}. 
\end{theorem}

\section{Random Pesin geometry}

In this section, we collect auxiliary facts on random Pesin theory that will be used in the next section.  Let an RDS $f$ and its stationary measure $\rho$ be given. The forward iteration \eqref{eq:forward-iteration} generates the one-sided dynamical system  $\Phi^+$ on  $Y^+=\Omega^+\times X$ with invariant measure $\mu^+=\Prob^+\otimes\rho$. 
Let $\mu$ be the canonical invariant Markov measure associated
with $\rho$ given by \Cref{prop:correspondence-Markov-measures}.
Past measurability of the sample measure kernel
$\omega\mapsto\mu_\omega$ and the barycenter identity from
\Cref{prop:correspondence-Markov-measures}, together with
the product structure of $\Prob$, give $(p^+)_*\mu=\mu^+$. Note that on the two-sided noise space $\Omega$, the forward skew product
$\Phi(\omega,x)=(\theta\omega,S(x,\omega_0))$ is already
defined, with 
\begin{align*}
 \Phi^n(\omega,x)=(\theta^n\omega,f_\omega^n x),
 \qquad n\ge0.
\end{align*}

As the time-one map of a parabolic SPDE, $f_{\omega}$ is in general not invertible, whereas the unstable geometry underlying
the SRB property involves complete orbit histories and
backward iteration. We therefore construct the stationary extension described in
Section~\ref{sec:settings-main}. Stationarity provides the canonical invariant Markov lift,
and the state-injectivity assumption in \ref{P:pesin} of
\Cref{ass:regular-markov-pesin} allows us to identify this lift,
modulo null sets, with the natural extension of the one-sided
stationary system.

\begin{proposition}
\label{prop:sample-martingale}

Under \Cref{ass:regular-markov-pesin}--\ref{P:pesin},  set
$Y_0=\Omega_0\times X$ where $\Omega_0$ is the conull subset from \Cref{ass:regular-markov-pesin}--\ref{P:pesin}. Then
\begin{align*}
 Y_* =Y_0\cap\bigcap_{n\ge1}\Phi^nY_0
\end{align*}
is a conull Borel set, $\Phi|_{Y_*}$ is a Borel bijection with Borel
inverse, and $(Y_*,\mu,\Phi)$ is the natural extension of
$(Y^+,\mu^+,\Phi^+)$. In particular, it is ergodic under
\ref{P:ergodic}.
\end{proposition}

\begin{proof}
Since $\Omega_0$ is $\theta$-invariant, $\Phi Y_0\subset Y_0$.
The invertibility of $\theta$ and the state-injectivity assumption
imply that $\Phi|_{Y_0}$ is injective. Thus, for every $n\ge1$,
$\Phi^n|_{Y_0}$ is a Borel injection between standard Borel spaces.
By the Lusin--Souslin theorem, $\Phi^nY_0$ is Borel.
Since $\mu(Y_0)=1$ and $\Phi_*\mu=\mu$,
\begin{align*}
 \mu(\Phi^nY_0)
 =\mu\bigl((\Phi^n)^{-1}(\Phi^nY_0)\bigr)
 \ge\mu(Y_0)=1.
\end{align*}
Consequently, $Y_*$ is a conull Borel set.

The inclusion $\Phi Y_0\subset Y_0$ implies
$\Phi Y_*\subset Y_*$.
Conversely, let $z\in Y_*$. Since $z\in\Phi Y_0$, there is
a unique $y\in Y_0$ such that $\Phi y=z$.
For every $n\ge1$, the inclusion $z\in\Phi^{n+1}Y_0$
and injectivity of $\Phi|_{Y_0}$ imply $y\in\Phi^nY_0$.
Hence $y\in Y_*$, proving $\Phi Y_*=Y_*$.
The restriction $\Phi|_{Y_*}$ is therefore a Borel bijection,
and its inverse is Borel by the Lusin--Souslin theorem.
We retain the notation $\mu$ and $\Phi$ for their restrictions
to $Y_*$.

The identities $(p^+)_*\mu=\mu^+$ and
$p^+\circ\Phi=\Phi^+\circ p^+$ show that
$(Y_*,\mu,\Phi)$ is an invertible measure-preserving extension
of $(Y^+,\mu^+,\Phi^+)$.
To verify that this extension is natural, observe that the
noise component of $p^+\circ\Phi^{-n}(\omega,x)$ is
$(\omega_{j-n})_{j\ge0}$.
As $n$ ranges over $\mathbb N_0$, these maps recover every
noise coordinate $\omega_j$, while $p^+$ itself also recovers
the state $x$. Since these coordinates generate the trace
Borel sigma-algebra on $Y_*$, we obtain
\begin{align*}
 \mathcal B(Y_*)
 =\sigma\bigl(p^+\circ\Phi^{-n}:n\ge0\bigr).
\end{align*}
This is the generating property of a natural extension;
see \cite[Appendix~A]{Arnold}.
Finally, ergodicity is preserved by natural extensions, so
\ref{P:ergodic} implies that $(Y_*,\mu,\Phi)$ is ergodic.
\end{proof}
\begin{remark}
On the common invariant conull base set $\Omega_0$, strict invariance of $K$
and injectivity of the state maps imply that every $x\in K(\omega)$
determines a unique complete orbit $x_n\in K(\theta^n\omega)$,
$n\in\mathbb Z$.
The graph of $K$ is therefore an invariant subset of $Y_*$ carrying
$\mu$. Its restriction realizes the same natural extension modulo
null sets and is identified with the system of complete trajectories
in $K$, with the noise coordinate retained.
\end{remark}

The carrier $Y_*$ where unstable plaques and their induced volumes live is kept distinct from the invariant conull set
$\mathcal R\subset Y_*$ of Pesin-regular centers introduced below.

\subsection{The multiplicative ergodic theorem and Pesin blocks}

We collect the spectral and geometric consequences of the multiplicative
ergodic theorem and the random unstable manifold theorem needed below.
These are established inputs; see \cite{Ruelle,LianLu,LiShu2013} and the
formulation in \cite[Theorems~3.1 and~4.1]{LuoZhao2024}.
Write $A(z)=Df_\omega(x)$ for $z=(\omega,x)$ and $A^0(z)=\Id_X$, while for $n\geq 1$, set 
\begin{align}\label{eq:iteration-linearization}
 A^n(z)=A(\Phi^{n-1}z)\cdots A(z).
\end{align}
We first recall the notion of tempered random variables and related slowly varying random variables as in \cite{Arnold}. 

\begin{definition}
For $\varepsilon>0$, a measurable function $c:Y_*\to(0,\infty)$ is called $\varepsilon$-slowly varying with respect to $\Phi$ if, on a $\Phi$-invariant set of full $\mu$-measure,
\begin{align}
 e^{-\varepsilon|j|}c(z)
 \le c(\Phi^jz)
 \le e^{\varepsilon|j|}c(z),
 \qquad j\in\mathbb Z.
\end{align}
A measurable function $c:Y_*\to[1,\infty)$ is called
\emph{bilaterally tempered}, or simply \emph{tempered}, if
\begin{align*}
 \lim_{|n|\to\infty}\frac{\log c(\Phi^nz)}{|n|}=0
 \quad\text{for $\mu$-almost every $z$}.
\end{align*}
The same conventions apply to functions on the noise base, with
$(\Phi,\mu)$ replaced by $(\theta,\Prob)$.
\end{definition}

\begin{remark}\label{rem:tempered-property}
For every tempered $c\ge1$ and every $\varepsilon>0$, the random variable
\begin{align*}
 c_\varepsilon(z)=\sup_{n\in\mathbb Z}e^{-\varepsilon|n|}c(\Phi^nz)
\end{align*}
is finite almost everywhere and is
$\varepsilon$-slowly varying; see \cite{Arnold}.
Moreover, every measurable $c\ge1$ with $\log c\in L^1(\mu)$ is tempered. 
\end{remark}

The following result on the multiplicative ergodic theorem (MET) and unstable manifolds is well-known \cite{Ruelle,LianLu,LiShu2013}. 
\begin{theorem}
\label{thm:imported-random-pesin}
Under \Cref{ass:regular-markov-pesin}, the following conclusions hold on
an invariant conull Borel set $\mathcal R\subset \left\{(\omega, x) \in Y_*: x \in K(\omega)\right\}$.
\begin{enumerate}[label=\textup{(C\arabic*)},leftmargin=3em]
\item
For any $\lambda_\alpha\in(\ell_\alpha,0)$, there are finitely many
deterministic exceptional exponents
$\lambda_1>\cdots>\lambda_r>\lambda_\alpha$, with finite multiplicities
$m_i=\dim E_i(z)$, and a measurable splitting
\begin{align*}
 X=\bigoplus_{i=1}^r E_i(z)\oplus F_\alpha(z),\qquad
 A(z)E_i(z)=E_i(\Phi z),\qquad
 A(z)F_\alpha(z)\subset F_\alpha(\Phi z).
\end{align*}
The remainder $F_\alpha(z)$ is closed and finite-codimensional, and
\begin{align*}
\limsup_{n\to\infty}\frac1n\log\|A^n(z)|_{F_\alpha(z)}\|&\le\lambda_\alpha, \text{ while }\\
 \lim_{n\to\pm\infty}\frac1n\log\|A^n(z)v\|_X&=\lambda_i
 \quad \text{ for } \quad  0\ne v\in E_i(z).
\end{align*}
Here, for $n\ge1$, $A^{-n}(z)$ on $E_i(z)$ denotes the inverse of
$A^n(\Phi^{-n}z)|_{E_i(\Phi^{-n}z)}$.
The splitting projections are measurable and their norms are 
tempered. Put
\begin{align*}
 E^u(z)=\bigoplus_{\lambda_i>0}E_i(z),\qquad
 E^{cs}(z)=F_\alpha(z)\oplus\bigoplus_{\lambda_i\le0}E_i(z).
\end{align*}
Then $k=\dim E^u$ is deterministic and $1\le k<\infty$.

\item
There is a measurable family of $k$-dimensional local $C^{1,1}$
unstable manifolds $W^u_{\loc}(z)\subset X$. For $z=(\omega,x)$,
\begin{align*}
 x\in W^u_{\loc}(z),\qquad T_xW^u_{\loc}(z)=E^u(z),\qquad
 W^u_{\loc}(\Phi z)\subset f_\omega W^u_{\loc}(z).
\end{align*}
There are a deterministic $a>0$ and a measurable $C:\mathcal R\to[1,\infty)$
such that every $y\in W^u_{\loc}(z)$ has unique predecessors
\begin{align*}
 y_{-n}\in W^u_{\loc}(\Phi^{-n}z),\qquad
 f_{\theta^{-n}\omega}^{\,n}y_{-n}=y,\qquad n\ge0,
\end{align*}
and, for $y,\widetilde y\in W^u_{\loc}(z)$,
\begin{align*}
 \|y_{-n}-\widetilde y_{-n}\|_X
 \le C(z)e^{-an}\|y-\widetilde y\|_X,\qquad n\ge0.
\end{align*}
The global unstable manifold is the increasing union
\begin{align*}
 W^u(z)=\bigcup_{n\ge0}f_{\theta^{-n}\omega}^{\,n}
 W^u_{\loc}(\Phi^{-n}z).
\end{align*}
It satisfies $f_\omega W^u(z)=W^u(\Phi z)$.
Every $y\in W^u(z)$ has a unique complete orbit over the noise history
$\omega$; in particular, $(\omega,y)\in Y_*$.
\end{enumerate}
\end{theorem}

\begin{proof}
Proposition~\ref{prop:sample-martingale} provides the ergodic invertible
stationary realization. Hypothesis \ref{P:pesin} implies
\textup{(H1)--(H3)} of \cite{LuoZhao2024}, including the required
integrability of the local $C^2$ norm.
The spectral assertions follow from the multiplicative ergodic theorem
of \cite{LianLu}, in the form of
\cite[Theorem~3.1]{LuoZhao2024}. Ergodicity makes the spectral data
deterministic. The local manifolds and backward contraction follow from
\cite[Theorem~4.1 and Remarks~4.1--4.2]{LuoZhao2024}, after comparison
of the Lyapunov and Hilbert norms. The displayed increasing union gives
the global manifolds and their complete histories.
\end{proof}

We next build uniform Pesin charts and compact Pesin blocks needed for transport. 
Let $\lambda_*^u>0$ be the smallest positive Lyapunov exponent. If there is a
nonpositive Lyapunov exponent, let $\lambda_*^{cs}$ be the largest
one; otherwise choose $\lambda_*^{cs}\in(\lambda_\alpha,0)$. For $z\in\mathcal R$ and $n\ge0$, denote the inverse
along the unstable subspace by
\begin{align*}
 A_u^{-n}(z)
 :=\bigl(A^n(\Phi^{-n}z)|_{E^u(\Phi^{-n}z)}\bigr)^{-1}
 \colon E^u(z)\longrightarrow E^u(\Phi^{-n}z).
\end{align*}
The MET gives
\begin{align}\label{eq:MET-operator-growth}
 \lim_{n\to\infty}\frac1n\log\|A_u^{-n}(z)\|
 =-\lambda_*^u,\qquad
 \limsup_{n\to\infty}\frac1n
 \log\|A^n(z)|_{E^{cs}(z)}\|\le\lambda_*^{cs}.
\end{align}
 Put
$g_*=\lambda_*^u-\max\{\lambda_*^{cs},0\}>0$ and fix, in this order,
\begin{align}\label{eq:parameters}
 q_*=20,\quad
 p_*=500(k+1),\quad 0<\varepsilon<g_*/40,\quad p_{\#}=\frac{\varepsilon}{500},\quad \delta_* = \frac{p_{\#}}{p_*}.
\end{align}

These parameters remain fixed throughout the subsequent
chart and distortion estimates. We first recall the standard Lyapunov-norm construction with the
normalization needed below. Let $\pi_z^u$ and $\pi_z^{cs}$ denote the projections associated with
the splitting $X=E^u(z)\oplus E^{cs}(z)$. 
\begin{proposition}
\label{prop:pesin-block-package}
There exist a measurable family
of adapted norms $|\cdot|_z$ and a measurable function $L\ge1$
on the Pesin regular set $\mathcal R$ 
such that
\begin{align}\label{eq:tempered-L-sharp}
 e^{-p_{\#}|j|}L(z)\le L(\Phi^jz)\le e^{p_{\#}|j|}L(z),
 \qquad j\in\mathbb Z.
\end{align}
For $z=(\omega,x)\in\mathcal R$ and $w\in X$, one has $\|w\|_X\le |w|_z\le L(z)\|w\|_X$, 
\begin{align*}
 \|\pi_z^u\|+\|\pi_z^{cs}\|\le L(z),\, \text{ and }
 \|f_\omega\|_{C^2(B(K(\omega),1),X)}\le L(z).
\end{align*}
The splitting projections are contractions in the adapted norms, and
\begin{align}
 |A(z)u|_{\Phi z}
 &\ge e^{\lambda_*^u-2\varepsilon}|u|_z,
 \qquad u\in E^u(z),
 \label{eq:exact-u-one-step}\\
 |A(z)v|_{\Phi z}
 &\le e^{\lambda_*^{cs}+2\varepsilon}|v|_z,
 \qquad v\in E^{cs}(z).
 \label{eq:exact-cs-one-step}
\end{align}
Moreover, for every $n\ge0$,
\begin{align}
 \|A^n(z)u\|_X
 &\ge L(z)^{-1}e^{(\lambda_*^u-3\varepsilon)n}\|u\|_X,
 \qquad u\in E^u(z),
 \label{eq:unstable-L}\\
 \|A^n(z)|_{E^{cs}(z)}\|
 &\le L(z)e^{(\lambda_*^{cs}+3\varepsilon)n}.
 \label{eq:cs-L}
\end{align}

\end{proposition}

\begin{proof}
We use the Lyapunov-norm construction of
\cite[Section~3.2]{LuoZhao2024}, with the spectral weights
specified below. 
For $u\in E^u(z)$ and $v\in E^{cs}(z)$, define
\begin{align*}
\begin{split}
  |u|_{z,u}
  &=\sum_{n\ge0}e^{(\lambda_*^u-2\varepsilon)n}
    \|A_u^{-n}(z)u\|_X,
  \\
  |v|_{z,cs}
  &=\sum_{n\ge0}e^{-(\lambda_*^{cs}+2\varepsilon)n}
    \|A^n(z)v\|_X,
  \\
  |u+v|_z&=|u|_{z,u}+|v|_{z,cs}.
\end{split}
\end{align*}
The operator growth bounds \eqref{eq:MET-operator-growth}
ensure convergence, and measurability follows from that of the
cocycle and the splitting. The sum norm makes the splitting
projections contractions. Shifting the summation indices gives
\eqref{eq:exact-u-one-step}--\eqref{eq:exact-cs-one-step}.

The tempered comparison argument in
\cite[Section~3.2, the construction preceding Lemma~3.4]{LuoZhao2024},
applied with these weights, gives a measurable tempered function
$C_{\rm Ly}\ge2$ such that
\begin{align*}
 |v|_{z,\tau}
 &\le C_{\rm Ly}(z)\|v\|_X
 \quad
 \bigl(v\in E^\tau(z),\ \tau\in\{u,cs\}\bigr),\\
 \|\pi_z^u\|+\|\pi_z^{cs}\|
 &\le C_{\rm Ly}(z).
\end{align*}
Consequently, the $n=0$ terms in the defining series and the
decomposition $w=\pi_z^uw+\pi_z^{cs}w$ give
\begin{align*}
 \|w\|_X\le |w|_z\le C_{\rm Ly}(z)^2\|w\|_X.
\end{align*}
By \cite[Theorem~4.1]{LuoZhao2024} and tempered norm comparison,
the reciprocal radii and derivative Lipschitz constants of
the local unstable graphs, expressed in these adapted norms,
admit tempered bounds. We enlarge $C_{\rm Ly}$ to dominate
these bounds as well.

By \ref{P:pesin}, the function
\begin{align*}
 g_2(z)
 =1+\|f_\omega\|_{C^2(B(K(\omega),1),X)}
\end{align*}
has an integrable logarithm and is therefore tempered. Set
\begin{align*}
 R(z)
 =\sup_{j\in\mathbb Z}e^{-\delta_*|j|}
   \max\{2,C_{\rm Ly}(\Phi^jz),g_2(\Phi^jz)\},\, \text{ and }
 L(z)=R(z)^{p_*}.
\end{align*}
It follows from \Cref{rem:tempered-property} that $R$ is finite almost everywhere and
$\delta_*$-slowly varying. Since
$p_*\delta_*=p_{\#}$, the function $L$ satisfies
\eqref{eq:tempered-L-sharp}. Since $p_*\ge2$, it also dominates
$C_{\rm Ly}^2$ and $g_2$, proving all the asserted
comparison and regularity bounds.

Iteration of \eqref{eq:exact-u-one-step}, followed
by norm comparison at $\Phi^nz$, gives
\begin{align*}
 \|A^n(z)u\|_X
 \ge L(\Phi^nz)^{-1}|A^n(z)u|_{\Phi^nz,u}
 \ge L(z)^{-1}
   e^{(\lambda_*^u-2\varepsilon-p_{\#})n}\|u\|_X
\end{align*}
for $u\in E^u(z)$. Since $p_{\#}<\varepsilon$, this implies
\eqref{eq:unstable-L}. Similarly, for $v\in E^{cs}(z)$,
\begin{align*}
 \|A^n(z)v\|_X\le |A^n(z)v|_{\Phi^nz,cs}
 \le e^{(\lambda_*^{cs}+2\varepsilon)n}|v|_{z,cs}
 \le L(z)e^{(\lambda_*^{cs}+2\varepsilon)n}\|v\|_X,
\end{align*}
which implies \eqref{eq:cs-L}.

\end{proof}

To apply the same $C^1$ graph-transform estimate at each point
of an orbit, we rescale each Lyapunov chart by its radius. Use the adapted norms and the function $L$ from
Proposition~\ref{prop:pesin-block-package} and set
\begin{align}\label{eq:mathbbL}
  \mathbb L(z)=r_*L(z)^{-q_*},
  \qquad 0<r_*\le1/4.
 \end{align}
For $z=(\omega,x)\in\mathcal R$, use the affine coordinates
$w\mapsto x+\mathbb L(z)w$ and define, for $|w|_z<2$,
\begin{align*}
 \overline f_z(w)
 =\frac{f_\omega(x+\mathbb L(z)w)-f_\omega(x)}
         {\mathbb L(\Phi z)}
 =\overline A(z) w+\overline N_z(w),\text{ where }
 \overline A(z)
 =\frac{\mathbb L(z)}{\mathbb L(\Phi z)}A(z).
\end{align*}
Then $\overline N_z(0)=0$ and $D\overline N_z(0)=0$. Put
\begin{align*}
 a_0=e^{\lambda_*^u-3\varepsilon},
 \qquad
 b_0=e^{\max\{\lambda_*^{cs},0\}+3\varepsilon},
 \qquad
 \overline A^\tau(z)=\overline A(z)|_{E^\tau(z)}
 \quad(\tau=u,cs).
\end{align*}
Note that $1<b_0<a_0$ by \eqref{eq:parameters}.  
\begin{lemma}
\label{lem:ambient-lyapunov-interface}
We have 
\begin{align}\label{eq:normalized-linear-block-bounds}
 \|(\overline A^u(z))^{-1}\|
 \le a_0^{-1},\quad 
 \|\overline A^{cs}(z)\|
 \le b_0,
\end{align}
and  on the ball $\{|w|_z<2\}$,
\begin{align}\label{eq:scaled-C2-smallness}
 \sup\|D\overline N_z\|_{\rm ad}
 +\operatorname{Lip}_{\rm ad}(D\overline N_z)
 \le C e^{(q_*+1)p_{\#}}r_*,
\end{align}
where 
\begin{align*}
  \left\|D \overline{N}_z(w)\right\|_{\rm ad}=\sup _{|v|_z \leq 1}\left|D \overline{N}_z(w) v\right|_{\Phi z}, \quad \text{ and }  \operatorname{Lip}\left(D \overline{N}_z\right)=\sup _{ w \neq w^{\prime}} \frac{\left\|D \overline{N}_z(w)-D \overline{N}_z\left(w^{\prime}\right)\right\|_{\rm ad}}{\left|w-w^{\prime}\right|_z}. 
\end{align*}
\end{lemma}

\begin{proof}
The slow variation of $L$  in \eqref{eq:tempered-L-sharp}  and \eqref{eq:mathbbL} give
\begin{align*}
 e^{-q_*p_{\#}}
 \le\frac{\mathbb L(z)}{\mathbb L(\Phi z)}  =\left(\frac{L(\Phi z)}{L(z)}\right)^{q_*}
 \le e^{q_*p_{\#}}.
\end{align*}
Combining this with
\eqref{eq:exact-u-one-step}--\eqref{eq:exact-cs-one-step}
and $q_*p_{\#}<\varepsilon$ proves
\eqref{eq:normalized-linear-block-bounds}. For $|w|_z<2$, the norm comparison in
Proposition~\ref{prop:pesin-block-package} gives
\begin{align*}
 \|\mathbb L(z)w\|_X<2\mathbb L(z)\le1/2,
\end{align*}
so that the derivative bounds from Proposition~\ref{prop:pesin-block-package} apply at
$x+\mathbb L(z)w$. By the chain rule and the adapted-norm comparison,
\begin{align*}
 \|D^2\overline N_z(w)\|
 \le
 \frac{\mathbb L(z)^2}{\mathbb L(\Phi z)}L(\Phi z)L(z)\le e^{(q_*+1)p_{\#}}r_*L(z)^{2-q_*}.
\end{align*}
Since $D\overline N_z(0)=0$, the mean-value estimate on the convex ball $\{|w|_z<2\}$ proves \eqref{eq:scaled-C2-smallness} with $C=3$.
Finally, $q_*>2$ and $L(z)\ge1$ give the uniform bound.
\end{proof}

We next choose compact subsets of the Pesin regular set on which the
local unstable plaques vary continuously.  Let $B_z^u(0,r)$ denote
the radius-$r$ ball in $E^u(z)$ for the adapted norm $|\cdot|_z$. 
Fix a Borel orthonormal frame $\mathscr F_z:\mathbb R^k\to E^u(z)$.
For $z=(\omega,x)$, the local unstable manifold is given near $x$ by
\begin{align}\label{eq:unstable-parametrization}
  u\mapsto x+u+h_z(u), \text{ where } h_z(u)\in E^{cs}(z), \, h_z(0)=0,  \text{ and } Dh_z(0)=0.
\end{align}
 In the chosen frame its parametrization is
\begin{align*}
 H_z(a)=x+\mathscr F_za+h_z(\mathscr F_za).
\end{align*}
By the choice of $C_{\rm Ly}$ in the proof of
Proposition~\ref{prop:pesin-block-package} and $L\ge C_{\rm Ly}$,
the graph function $h_z$ is defined on $B_z^u(0,L(z)^{-1})$,
with
\begin{align}\label{eq:unstable-graph-control}
 \operatorname{Lip}_{\rm ad}
 \bigl(Dh_z|_{B_z^u(0,L(z)^{-1})}\bigr)\le L(z).
\end{align}

\begin{lemma}
\label{lem:compact-lusin-blocks}
For every $\ell\ge1$ and $\delta>0$, there is a compact set
$\Gamma\subset\mathcal R_\ell=\{z\in\mathcal R:L(z)\le\ell\}$ with
$\mu(\mathcal R_\ell\setminus\Gamma)<\delta$ on which
$\mathscr F_z$, $\pi_z^u$, and $\pi_z^{cs}$ depend continuously on $z$
in operator norm. Moreover, there is a closed ball
$D\subset\mathbb R^k$ of positive radius centered at the origin
such that $H_z$ is defined on $D$ for every $z\in\Gamma$ and
$z\mapsto H_z|_D$ is continuous from $\Gamma$ into $C^1(D;X)$.
\end{lemma}
\begin{proof}
The frame map $\mathscr F_z$ and the finite-rank projection $\pi_z^u$ are Borel in operator norm, since their evaluations are Borel and their ranges lie in separable operator spaces. By \cite[Theorem~4.1 and Remark~4.1]{LuoZhao2024} and norm comparison, the plaque maps $H_z$ have Borel evaluations on coordinate balls of positive measurable radius $r(z)$.

Choose $d>0$ such that $\mathcal R_0=\{z\in\mathcal R_\ell:r(z)>2d\}$ satisfies $\mu(\mathcal R_\ell\setminus \mathcal R_0)<\delta/2$, and put $D=\overline B_{\mathbb R^k}(0,d)$. Difference quotients and evaluation on a countable dense subset of $D$ show that $z\mapsto H_z|_D$ is Borel with values in the separable space $C^1(D;X)$. Inner regularity and Lusin's theorem give a compact $\Gamma\subset \mathcal R_0$ with $\mu(\mathcal R_0\setminus\Gamma)<\delta/2$ on which $\mathscr F_z$, $\pi_z^u$, and $H_z|_D$ are continuous. The continuity of $\pi_z^{cs}=\operatorname{Id}_X-\pi_z^u$ follows as well.
\end{proof}

\begin{definition}\label{def:uniformity-Pesin}
For $\ell\ge1$, we call
$\mathcal R_\ell=\{z\in\mathcal R:L(z)\le\ell\}$ a
\emph{uniformity set} and any compact
subset $\Gamma\subset\mathcal R_\ell$ with the continuity properties in \Cref{lem:compact-lusin-blocks} 
above a \emph{compact Pesin block}.
\end{definition}

\subsection{Return geometry for admissible disks}

The disks supplied by the noise need not be unstable manifolds. We show that, along a return to a compact Pesin block, an admissible disk covers a full terminal core and approaches the local unstable manifold there in $C^1$, with the distortion of Hilbert volume bounded independently of the return time.

For $z=(\omega,x)$ write $x_j=f_\omega^{j}(x)$, $z_j=\Phi^jz=(\theta^j\omega,x_j)$ and $r_j=c_*\mathbb L(z_j)$, where $0<c_*<1/10$ will be fixed below. 

\begin{definition}\label{def:admissible-graph}
A graph $\mathscr G_j(u)=x_j+u+\psi_j(u)$ with $\psi_j(u)\in E_{z_j}^{cs}$ on the unstable ball $ B^u_{z_j}(0,r_j)\subset E_{z_j}^u$  is \emph{admissible} if, in the adapted norms, its rescaling $\bar\psi_j(v)=r_j^{-1}\psi_j(r_jv)$ satisfies
\begin{align}\label{eq:admissibility}
 \bar\psi_j(0)=0,\qquad \|D\bar\psi_j\|_\infty\le\vartheta_\Gamma<1,
 \qquad \operatorname{Lip}(D\bar\psi_j)\le H_\Gamma 
\end{align}
for some nonrandom constants $\vartheta_\Gamma, H_\Gamma$ independent of the orbit segments under consideration.
\end{definition}
We write 
$\Jac_{\mathcal D} g(y)$ for the $k$-dimensional Jacobian of $Dg(y)|_{T_y\mathcal D}$ on a disk $\mathcal D$ in the original Hilbert metric.

\begin{proposition}
\label{prop:graph-transform}
Fix a compact Pesin block $\Gamma$. One can choose the constants in \eqref{eq:admissibility} and $c_*$  so that the following holds. Let $z_0=(\omega,x)\in\Gamma$ and let $n\ge1$ be such
that $z_n=\Phi^n z_0\in\Gamma$.
Let $\mathscr G_0(u)=x+u+\psi_0(u)$ be any admissible
graph on $B^u_{z_0}(0,r_0)$ in the sense of
Definition~\ref{def:admissible-graph}, and set
$\mathcal D=\mathscr G_0(B^u_{z_0}(0,r_0))$.

\begin{enumerate}[label=\textup{(\roman*)},leftmargin=3em]
\item \emph{Coverage.} At each time $j$ the graph transform gives a unique admissible graph $\mathscr G_j$ on $B^u_{z_j}(0,r_j)$ with 
\begin{align*}
\mathscr{G}_{j+1}\left(\overline{B}_{z_{j+1}}^u\left(0, r_{j+1}\right)\right) \subset f_{\theta^j \omega}\left(\mathscr{G}_j\left(B_{z_j}^u\left(0, r_j\right)\right)\right), \quad 0 \leq j<n.
\end{align*}
For every $0<R<r_n$, there is a unique $\mathcal D_0(R)\subset \mathcal D$ such that the restriction of $f_{\omega}^n$ is a $C^{1,1}$ diffeomorphism from $\mathcal D_0(R)$ onto $\mathscr{G}_n\left(B_{z_n}^u(0, R)\right)$, and  
\begin{align}\label{eq:finite-core-source-diameter}
 \operatorname{diam}\mathcal D_0(R)\le C_\Gamma\mathfrak a^{-n}R
\end{align}
for some $C_{\Gamma}<\infty$ and $\mathfrak{a} = e^{\lambda_*^u-4 \varepsilon}>1$. 

\item \emph{Inclination.}
Let $h_{z_n}$ be the graph function of the local unstable manifold at $z_n$. Its graph on $B_{z_n}^u(0,r_n)$ is admissible with the same constants $\vartheta_\Gamma,H_\Gamma$. In particular,
\begin{align*}
 \operatorname{Lip}_{\rm ad}\bigl(Dh_{z_n}|_{B_{z_n}^u(0,r_n)}\bigr)
 \le \frac{H_\Gamma}{r_n}.
\end{align*}
Moreover, there is $\chi_\Gamma>0$ such that
\begin{align}\label{eq:inclination-return}
 \|\psi_n-h_{z_n}\|_{C^1(\overline B^u_{z_n}(0,R))}
 \le C_\Gamma e^{-\chi_\Gamma n},
 \qquad 0<R<r_n.
\end{align}

\item \emph{Distortion.}  There exists $D_\Gamma<\infty$, independent of $n$, such that for every $0<R<r_n$ and $y,y'\in\mathcal D_0(R)$,
\begin{align}\label{eq:bounded-distortion-main}
 \left|\log\frac{\Jac_{\mathcal D}f_\omega^n(y)}{\Jac_{\mathcal D}f_\omega^n(y')}\right|
 \le D_\Gamma\|f_\omega^n(y)-f_\omega^n(y')\|_{X}.
\end{align}
\end{enumerate}
Since $\inf_{z\in\Gamma}\mathbb L(z)>0$, any fixed radius
\begin{align}\label{eq:r_Gamma}
  0<R<r_{\Gamma}:=c_*\inf_{z\in\Gamma}\mathbb L(z)
\end{align}
may be used
simultaneously for all returns to $\Gamma$, where $\mathbb L$ is the function from \Cref{lem:ambient-lyapunov-interface}.
\end{proposition}

We first prove a  one-step contraction of the graph transform with the help of the following elementary fact. 
\begin{lemma}
\label{lem:colipschitz-covering}
Let $E$ and $V$ be finite-dimensional normed spaces
of the same dimension. Let $r>0$ and let
$P\colon\overline B_E(0,r)\to V$ be $C^1$ up to
the boundary. Suppose that $P(0)=0$ and that,
for some $m>0$,
\begin{align*}
 \|P(u)-P(v)\|_V\ge m\|u-v\|_E,
 \qquad u,v\in\overline B_E(0,r).
\end{align*}
Then $P$ maps $B_E(0,r)$ diffeomorphically onto
its image, $B_V(0,mr)\subset P(B_E(0,r))$, and
the inverse is $m^{-1}$-Lipschitz.
\end{lemma}

\begin{proof}
Differentiating the lower bound gives
$\|DP(u)v\|\ge m\|v\|$. The inverse function theorem therefore makes
$P(B(0,r))$ open, and the original lower bound gives injectivity.
By compactness, every boundary point of this image is the image of a
point of $\partial B(0,r)$, so its norm is at least $mr$. A segment from
$0$ to a point of $B(0,mr)$ cannot leave the image, so  $B(0,mr)\subset P(B(0,r))$. The original
inequality also gives the inverse Lipschitz bound.
\end{proof}

Let $X=E^u\oplus E^{cs}$ with $\dim E^u=k$. 

\begin{lemma}
\label{lem:anchored-C1-graph-contraction}
For $u\in E^u$ and $v\in E^{cs}$ with
$\|u\|,\|v\|<1$, consider the map
\begin{align*}
 (u,v)\longmapsto(Au+F(u,v),Bv+G(u,v)),
\end{align*}
where $A:E^u\to E^u$ is an isomorphism,
$\|A^{-1}\|\le a^{-1}<1$, $\|B\|\le b<a$, $F(0,0)=G(0,0)=0$,
and $\sup\|D(F,G)\|+\operatorname{Lip}(D(F,G))\le\beta$.

Fix $0<\vartheta<1$ and $H>0$. Let $\psi$ map the unit ball of
$E^u$ into $E^{cs}$, with $\psi(0)=0$, $\|D\psi\|_\infty\le\vartheta$
and $\operatorname{Lip}(D\psi)\le H$. For sufficiently small $\beta$, 
the graph transform $\mathcal T$ given by
\begin{align*}
 (\mathcal T\psi)(w)=B\psi(u)+G(u,\psi(u)),
 \qquad w=Au+F(u,\psi(u)),
\end{align*}
is defined on the unit ball in $E^u$, and $\mathcal T\psi$
vanishes at the origin and satisfies the same derivative bounds as $\psi$.
Moreover, for any two such graphs $\psi,\phi$,
\begin{align}\label{eq:abstract-C1-graph-contraction}
 \|D(\mathcal T\psi)-D(\mathcal T\phi)\|_\infty
 \le q\|D\psi-D\phi\|_\infty,
\end{align}
where $0<q<1$ depends only on $a,b,\vartheta,H,\beta$.
\end{lemma}

\begin{proof}
Write $P_\psi(u)=Au+F(u,\psi(u))$, $Q_\psi(u)=B\psi(u)+G(u,\psi(u))$, and put $c=1+\vartheta$, $m=a-\beta c$ and $e=b\vartheta+\beta c$. Using the sum norm on $E^u\oplus E^{cs}$, we have
\begin{align*}
 \|P_\psi(u)-P_\psi(v)\|\ge m\|u-v\|,
 \qquad \|DQ_\psi\|_\infty\le e.
\end{align*}
For $\beta$ sufficiently small, $m>1$. Applying Lemma~\ref{lem:colipschitz-covering} on a closed ball of radius $s\in(m^{-1},1)$ gives $P_\psi^{-1}$ on a neighborhood of the closed target unit ball, with Lipschitz constant at most $m^{-1}$. Hence $\mathcal T\psi=Q_\psi\circ P_\psi^{-1}$ is well defined and $(\mathcal T\psi)(0)=0$. The chain rule gives
\begin{align*}
 D(\mathcal T\psi)(w)=DQ_\psi(u)(DP_\psi(u))^{-1},
 \qquad u=P_\psi^{-1}(w),
\end{align*}
so $\|D(\mathcal T\psi)\|_\infty\le e/m$. The derivatives of $F(u,\psi(u))$ and $G(u,\psi(u))$ have Lipschitz constant at most $\beta(c^2+H)$. Thus the inverse-operator identity yields
\begin{align*}
 \operatorname{Lip}(D\mathcal T\psi)
 \le \frac{bH+\beta(c^2+H)}{m^2}
      +\frac{e\beta(c^2+H)}{m^3}.
\end{align*}
As $\beta\to0$, these bounds tend to $b\vartheta/a<\vartheta$ and $bH/a^2<H$, respectively. 

To prove contraction, put $d=\|D\psi-D\phi\|_\infty$. Since $\psi(0)=\phi(0)=0$, we have $\|\psi-\phi\|_\infty\le d$. At a common target point, let $u=P_\psi^{-1}(w)$ and $v=P_\phi^{-1}(w)$. Then
\begin{align*}
 m\|u-v\|\le\|P_\psi(v)-P_\phi(v)\|\le\beta d.
\end{align*}
Together with
\begin{align*}
 \|\psi(u)-\phi(v)\|&\le d+\vartheta\|u-v\|,\\
 \|D\psi(u)-D\phi(v)\|&\le d+H\|u-v\|,
\end{align*}
the chain rule gives
\begin{align*}
 \|DP_\psi(u)-DP_\phi(v)\|&\le C\beta d,\\
 \|DQ_\psi(u)-DQ_\phi(v)\|&\le(b+C\beta)d,
\end{align*}
where $C$ depends only on $a,b,\vartheta,H$ for $\beta$ small. Applying the inverse-operator identity once more,
\begin{align*}
 \|D(\mathcal T\psi)-D(\mathcal T\phi)\|_\infty
 \le\left(\frac{b+C\beta}{m}+\frac{eC\beta}{m^2}\right)d.
\end{align*}
Fix $q\in(b/a,1)$. Taking $\beta$ sufficiently small makes the last coefficient at most $q$, while ensuring $m>1$ and the preceding derivative bounds are at most $\vartheta$ and $H$. Thus $\mathcal T$ preserves the stated class and satisfies \eqref{eq:abstract-C1-graph-contraction}.
\end{proof}

\begin{proof}[Proof of Proposition~\ref{prop:graph-transform}]
\emph{(i) Coverage.}
We first choose the scale so that
Lemma~\ref{lem:anchored-C1-graph-contraction} applies at every step with the adapted Lyapunov norms.
Since $r_j=c_*\mathbb L(z_j)$,
\begin{align*}
 \frac{f_{\theta^j\omega}(x_j+r_jw)-x_{j+1}}{r_{j+1}}
 =\overline A(z_j)w+c_*^{-1}\overline N_{z_j}(c_*w).
\end{align*}
The linear bounds hold with $a=a_0=e^{\lambda_*^u-3\varepsilon}$, $b=b_0=e^{\max\{\lambda_*^{cs},0\}+3\varepsilon}$ by
\eqref{eq:normalized-linear-block-bounds}.
By \eqref{eq:scaled-C2-smallness} and
$D\overline N_{z_j}(0)=0$, the rescaled nonlinear bound satisfies
$\beta\le Cc_*$ uniformly in $j$.
Fix $0<\vartheta_\Gamma<1$ and $H_\Gamma>0$, and set
$\mathfrak a=e^{\lambda_*^u-4\varepsilon}$.
Choose $c_*$ sufficiently small that
Lemma~\ref{lem:anchored-C1-graph-contraction} applies between
consecutive splittings equipped with their adapted norms.
Put $m=a_0-\beta(1+\vartheta_\Gamma)$.
Since $\beta\le Cc_*$ and
\begin{align*}
 a_0e^{-q_*p_{\#}}
 =\mathfrak a e^{\varepsilon-q_*p_{\#}}>\mathfrak a>1
\end{align*}
by \eqref{eq:parameters}, we may further decrease $c_*$
so that $me^{-q_*p_{\#}}\ge\mathfrak a$, which also implies $m>1$. 

We now construct the successive graphs.
Starting from $\mathscr G_0$, suppose that the admissible graph
$\mathscr G_j(u)=x_j+u+\psi_j(u)$ has been constructed, and set
\begin{align*}
 P_j(u)&=\pi^u_{z_{j+1}}
 \bigl(f_{\theta^j\omega}(\mathscr G_j(u))-x_{j+1}\bigr),
 &\bar P_j(v)&=r_{j+1}^{-1}P_j(r_jv).
\end{align*}
By \eqref{eq:normalized-linear-block-bounds}, the rescaled
nonlinear bound from \eqref{eq:scaled-C2-smallness}, and admissibility  
\eqref{eq:admissibility},
\begin{align*}
 |\bar P_j(v)-\bar P_j(v')|_{z_{j+1}}
 \ge\bigl(a_0-\beta(1+\vartheta_\Gamma)\bigr)|v-v'|_{z_j}
 =m|v-v'|_{z_j}.
\end{align*}
Since $m>1$, Lemma~\ref{lem:colipschitz-covering} gives
$P_j^{-1}$ on a neighborhood of
$\overline B^u_{z_{j+1}}(0,r_{j+1})$.
This inverse is $C^{1,1}$ because $P_j$ is $C^{1,1}$ with
invertible derivative. Rescaling gives
\begin{align}\label{eq:graph-inverse-contraction}
 \operatorname{Lip}_{\rm ad}(\bar P_j^{-1})\le m^{-1},
 \qquad
 \operatorname{Lip}_{\rm ad}(P_j^{-1})
 \le\frac{r_j}{r_{j+1}}m^{-1}
 \le e^{q_*p_{\#}}m^{-1}\le\mathfrak a^{-1},
\end{align}
where the radius ratio is bounded by \eqref{eq:mathbbL} and
\eqref{eq:tempered-L-sharp} as $r_j=c_*\mathbb L(z_j)$, and the last inequality follows
from the choice of $c_*$.
Define on $|u'|_{z_{j+1}}\le r_{j+1}$, 
\begin{align}\label{eq:admissible-graph-iteration}
 \mathscr G_{j+1}(u')
 =f_{\theta^j\omega}\bigl(\mathscr G_j(P_j^{-1}(u'))\bigr),\quad \text{ and } \psi_{j+1}(u')=\pi^{cs}_{z_{j+1}}
 (\mathscr G_{j+1}(u')-x_{j+1}). 
\end{align}
By the definition of $P_j$, we can write
$\mathscr G_{j+1}(u')=x_{j+1}+u'+\psi_{j+1}(u')$.
For $v'=u'/r_{j+1}$ and $v=\bar P_j^{-1}(v')$, the normalized
chart formula gives
\begin{align}\label{eq:graph-Tj}
 \bar\psi_{j+1}(v'):=r_{j+1}^{-1}\psi_{j+1}(r_{j+1}v')
 =\overline A^{cs}(z_j)\bar\psi_j(v)
 +c_*^{-1}\pi^{cs}_{z_{j+1}}\overline N_{z_j}
 \bigl(c_*(v+\bar\psi_j(v))\bigr)
 =(\mathcal T_j\bar\psi_j)(v').
\end{align}
Lemma~\ref{lem:anchored-C1-graph-contraction} therefore gives
admissibility \eqref{eq:admissibility} for $\mathscr G_{j+1}$.
Moreover, \eqref{eq:graph-inverse-contraction} gives
$|P_j^{-1}(u')|_{z_j}\le r_j/m<r_j$ on the closed target ball.
The defining formula for $\mathscr G_{j+1}$ therefore gives
the required inclusion, and injectivity of $P_j$ gives uniqueness.

For $0<R<r_n$, define $\mathcal D_0(R)$ as the image of
\begin{align}\label{eq:terminal-core-recursion}
 w\longmapsto
 \mathscr G_0\bigl((P_0^{-1}\circ\cdots\circ P_{n-1}^{-1})(w)\bigr),
 \qquad w\in B^u_{z_n}(0,R).
\end{align}
By construction, $f_\omega^n$ maps this disk $C^{1,1}$
diffeomorphically onto $\mathscr G_n(B^u_{z_n}(0,R))$.
The source disk is unique because $f_\omega^n$ is injective.
Iterating \eqref{eq:graph-inverse-contraction} in
\eqref{eq:terminal-core-recursion}, and using
\eqref{eq:admissibility} and $\|\cdot\|_X\le|\cdot|_{z_0}$, gives
\begin{align*}
 \operatorname{diam}\mathcal D_0(R)
 \le2(1+\vartheta_\Gamma)\mathfrak a^{-n}R,
\end{align*}
proving \eqref{eq:finite-core-source-diameter}.

\emph{(ii) Inclination.}
Decrease $c_*$ further so that
$c_*r_*\le\min\{\vartheta_\Gamma,H_\Gamma\}$; the conclusions
of \textup{(i)} remain valid.
For $0\le j\le n$, put
$\bar h_j(v)=r_j^{-1}h_{z_j}(r_jv)$.
By \eqref{eq:unstable-parametrization},
\eqref{eq:unstable-graph-control}, and \eqref{eq:mathbbL},
these graphs are defined on the adapted unit balls, vanish
at zero, and satisfy
\begin{align*}
 \max\{\|D\bar h_j\|_{\infty,\rm ad},
          \operatorname{Lip}_{\rm ad}(D\bar h_j)\}
 \le r_jL(z_j)
 =c_*r_*L(z_j)^{1-q_*}
 \le c_*r_*.
\end{align*}
Thus they satisfy \eqref{eq:admissibility}. In particular,
\begin{align*}
 \operatorname{Lip}_{\rm ad}
 \bigl(Dh_{z_n}|_{B^u_{z_n}(0,r_n)}\bigr)
 \le H_\Gamma/r_n.
\end{align*}

Let $\mathcal T_j$ denote the normalized graph transform in \eqref{eq:graph-Tj} from
$z_j$ to $z_{j+1}$.
Local invariance from Theorem~\ref{thm:imported-random-pesin}
implies that $\mathcal T_j\bar h_j$ and $\bar h_{j+1}$ agree
near zero.
Their coincidence set is closed and also open in the target
unit ball: both parametrizations are continuous in the same
intrinsic unstable leaf, and the unstable projection is locally
invertible at each point of coincidence.
Connectedness of the ball therefore gives
$\mathcal T_j\bar h_j=\bar h_{j+1}$.

Let $q\in(0,1)$ be the uniform contraction constant in
\eqref{eq:abstract-C1-graph-contraction}.
Since $\bar\psi_{j+1}=\mathcal T_j\bar\psi_j$ by \textup{(i)},
iteration of that estimate yields
\begin{align*}
 \|D\bar\psi_n-D\bar h_n\|_{\infty,\rm ad}
 \le q^n\|D\bar\psi_0-D\bar h_0\|_{\infty,\rm ad}
 \le2\vartheta_\Gamma q^n.
\end{align*}
Both graph functions vanish at zero. Rescaling and the norm
comparison in Proposition~\ref{prop:pesin-block-package},
with $z_n\in\Gamma$, therefore give
\begin{align*}
 \|\psi_n-h_{z_n}\|_{C^1(\overline B^u_{z_n}(0,R))}
 \le C_\Gamma q^n,\qquad 0<R<r_n.
\end{align*}
This proves \eqref{eq:inclination-return} with
$\chi_\Gamma=-\log q$.

\emph{(iii) Distortion.}
Write $y_j=f_\omega^j(y)=\mathscr G_j(u_j)$ and use primes for $y'$.
By \eqref{eq:graph-inverse-contraction} and the norm comparison
in Proposition~\ref{prop:pesin-block-package},
\begin{align}\label{eq:normalized-core-separation}
 s_j:=\frac{|u_j-u'_j|_{z_j}}{r_j}
 \le m^{-(n-j)}s_n,
 \qquad
 s_n\le\frac{L(z_n)}{r_n}\|y_n-y'_n\|_X,
\end{align}
where we used 
$u_n-u'_n=\pi^u_{z_n}(y_n-y'_n)$ and contractivity of the
projection. For an injective linear map from a $k$-dimensional Hilbert space,
put $J(V)=\sqrt{\det(V^*V)}$. Since $f_\omega^n \circ \mathscr{G}_0=\mathscr{G}_n \circ P_{n-1} \circ \cdots \circ P_0$ by \eqref{eq:admissible-graph-iteration}, the chain rule in graph coordinates and rescaling gives
\begin{align}\label{eq:graph-jacobian-factorization}
 \Jac_{\mathcal D}f_\omega^n(y)
 =\frac{J(D\mathscr G_n(u_n))}{J(D\mathscr G_0(u_0))}
 \left(\frac{r_n}{r_0}\right)^k
 \prod_{j=0}^{n-1}\bigl|\det D\bar P_j(u_j/r_j)\bigr|.
\end{align}
All determinants and area factors here use the original Hilbert metric.

We first estimate the determinant factors.
Set $M=D\bar P_j(u_j/r_j)$ and $M'=D\bar P_j(u'_j/r_j)$.
By \eqref{eq:graph-inverse-contraction},
$\|M^{-1}\|_{\rm ad},\|(M')^{-1}\|_{\rm ad}\le m^{-1}$.
Moreover, the rescaled bound from \eqref{eq:scaled-C2-smallness}
and admissibility \eqref{eq:admissibility} give
\begin{align*}
 \operatorname{Lip}_{\rm ad}(D\bar P_j)
 \le\beta\bigl((1+\vartheta_\Gamma)^2+H_\Gamma\bigr),
 \qquad \|M-M'\|_{\rm ad}\le Cs_j.
\end{align*}
Thus $(M')^{-1}M$ and its inverse have adapted operator norm
at most $1+Cs_j/m$. Since $|\det T|\le\|T\|^k$ for an
endomorphism of any $k$-dimensional normed space,
\begin{align*}
 \bigl|\log|\det M|-\log|\det M'|\bigr|
 \le k\log(1+Cs_j/m)\le Cs_j.
\end{align*}

For the endpoint area factors, let $i=0,n$.
The identity
$\pi^u_{z_i}D\mathscr G_i(u)=\operatorname{Id}_{E^u(z_i)}$
and Proposition~\ref{prop:pesin-block-package} bound the smallest
Hilbert singular value of $D\mathscr G_i(u)$ below by
$(\sup_\Gamma L)^{-1}$.
By \eqref{eq:admissibility} and norm comparison on $\Gamma$,
$\|D\mathscr G_i(u_i)-D\mathscr G_i(u'_i)\|\le C_\Gamma s_i$.
The Lipschitz continuity of singular values therefore yields
\begin{align*}
 \bigl|\log J(D\mathscr G_i(u_i))
       -\log J(D\mathscr G_i(u'_i))\bigr|
 \le C_\Gamma s_i.
\end{align*}

The radius factor in \eqref{eq:graph-jacobian-factorization}
cancels in the Jacobian ratio. Combining the preceding estimates
with \eqref{eq:normalized-core-separation}, we obtain the desired \eqref{eq:bounded-distortion-main} 
\begin{align*}
 \left|\log\frac{\Jac_{\mathcal D}f_\omega^n(y)}
                       {\Jac_{\mathcal D}f_\omega^n(y')}\right|
 \le C_\Gamma\left(s_0+s_n+\sum_{j=0}^{n-1}s_j\right)\le C_\Gamma s_n
 \le D_\Gamma\|y_n-y'_n\|_X,
\end{align*}
because $L(z_n)/r_n$ is uniformly bounded on $\Gamma$ as $\Gamma\subset\mathcal R_\ell$. 
Finally, \eqref{eq:mathbbL} and $\Gamma\subset\mathcal R_\ell$
give $\inf_\Gamma\mathbb L\ge r_*\ell^{-q_*}>0$,
which proves the common-radius assertion \eqref{eq:r_Gamma} since $r_j=c_*\mathbb L(z_j)$.
\end{proof}

\subsection{Subordinate partitions and reference volumes}

This subsection provides a local unstable partition for comparing
the transported disks and a subordinate partition on a conull set.
It also supplies the leaf-volume kernels and a uniform interior
margin on a compact Pesin block. We first give the definition of a partition subordinate to unstable manifolds. 

\begin{definition}\label{def:subordinate-partition}

A countably generated measurable partition $\zeta$ of a Borel set
$\mathbb S\subset Y_*$ is subordinate to unstable manifolds if,
for $\mu|_{\mathbb S}$-almost every $z=(\omega,x)$, one has  $\zeta(z)\subset\{\omega\}\times W^u(z)$ 
and there is $r_z>0$ such that
\begin{align*}
 \{\omega\}\times B_{W^u(z)}(x,r_z)\subset\zeta(z),
\end{align*}
where the ball is taken in the intrinsic metric of $W^u(z)$.
\end{definition}

\begin{proposition}
\label{prop:subordinate-partitions}
There is a positive-measure Borel unstable stack
$\mathcal S\subset Y_*$ with a countably generated measurable partition
$\mathscr P$ into local unstable manifold pieces such that the following
conclusions hold.
\begin{enumerate}
\item
The forward saturation
\begin{align*}
 \widetilde{\mathcal S}=\bigcup_{n\ge0}\Phi^n\mathcal S
\end{align*}
is conull and carries a countably generated measurable partition
$\widetilde{\mathscr P}$ subordinate to unstable manifolds.
There is an invariant conull Borel set
$\mathcal S_*\subset\widetilde{\mathcal S}$ such that
$\widetilde{\mathscr P}(z)$ contains an unstable neighborhood of $z$
for every $z\in\mathcal S_*$, and
\begin{align*}
 \widetilde{\mathscr P}(z)\subset\mathscr P(z),
 \qquad z\in\mathcal S_*\cap\mathcal S.
\end{align*}

\item
There are a positive-measure compact Pesin block
$\Gamma\subset\mathcal S_*\cap\mathcal S$ and a deterministic
$R_{\mathscr P}>0$ such that
\begin{align}\label{eq:uniform-plaque-margin}
 \{\omega\}\times B_{W^u(z)}(x,R_{\mathscr P})
 \subset\mathscr P(z),
 \qquad z=(\omega,x)\in\Gamma.
\end{align}

\item
For
$(\mathbb S,\zeta)\in
\{(\mathcal S,\mathscr P),(\widetilde{\mathcal S},\widetilde{\mathscr P})\}$, write the quotient map and quotient measure as 
\begin{align}\label{eq:quotient}
 \mathcal Q_\zeta:\mathbb S\longrightarrow\mathbb S/\zeta,
 \qquad
 \mathcal Q_\zeta(z)=\zeta(z),
 \qquad
 \bar\mu_\zeta=(\mathcal Q_\zeta)_*(\mu|_{\mathbb S}).
\end{align}
There is a Borel kernel $s\mapsto\nu_s^\zeta$ of finite measures on
$Y_*$ such that, for $\bar\mu_\zeta$-almost every $s\in\mathbb S/\zeta$, we have 
\begin{align}\label{eq:leaf-volume-kernel}
 \nu_s^\zeta(B)
 &=\operatorname{vol}^{u}
   \bigl(B\cap\mathcal Q_\zeta^{-1}\{s\}\bigr),
 \qquad B\in\mathcal B(Y_*),\notag\\
 0&<\nu_s^\zeta\bigl(\mathcal Q_\zeta^{-1}\{s\}\bigr)<\infty,
\end{align}
where $\operatorname{vol}^{u}$ is induced by the Hilbert metric on
the corresponding unstable manifold.
\end{enumerate}
\end{proposition}

\begin{proof}
We use the standard theory of measurable partitions and
conditional measures on Lebesgue spaces, with quotient spaces
and conditional measures understood modulo null sets;
see \cite[Section~1]{Rokhlin1967}.
The partition atoms and their leaf volumes are those of the
geometric construction below.

\emph{Step 1: the subordinate partitions.}
Use the unstable stack $\mathcal S$ of positive $\mu$-measure,
its partition $\mathscr P$ into unstable plaques, and the subordinate
partition $\widetilde{\mathscr P}$ constructed in
\cite[Section~4.4 and Proposition~5.1]{LuoZhao2024}, where both partitions are countably generated, and
$\widetilde{\mathscr P}(z)\subset\mathscr P(z)$ for $z\in\mathcal S$.  By \cite[Section~17.A]{Kechris}, we may take 
a Borel version of $\mathcal S$ after discarding a null set
of base points and its shifts. 
Ergodicity and $\mu(\mathcal S)>0$ give
\begin{align*}
 \mu\left(\widetilde{\mathcal S}\right)=1, \quad \widetilde{\mathcal S}=\bigcup_{n\ge0}\Phi^n\mathcal S.
\end{align*}
By Theorem~\ref{thm:imported-random-pesin},
$\{\omega\}\times W^u(z)\subset Y_*$ for every regular
$z=(\omega,x)$, so all these partition atoms lie in $Y_*$.
Choose a conull Borel set $A\subset\widetilde{\mathcal S}$
on which $\widetilde{\mathscr P}(z)$ contains an unstable
neighborhood of $z$, and set
\begin{align*}
 \mathcal S_*=\bigcap_{j\in\mathbb Z}\Phi^jA.
\end{align*}
Since $\Phi$ is an invertible measure-preserving Borel map on
$Y_*$, the set $\mathcal S_*$ is invariant, Borel and conull.
As $\mathcal S_*\subset A$, all the required properties hold
at every point of $\mathcal S_*$, with the original partition
atoms unchanged. This proves item~(1).

\emph{Step 2: the uniform unstable neighborhood.}
Choose $\ell\ge1$ such that
$\mu(\mathcal S_*\cap\mathcal S\cap\mathcal R_\ell)>0$.
By Lemma~\ref{lem:compact-lusin-blocks} and inner regularity we may 
choose a positive-measure compact Pesin block
$\Gamma'\subset\mathcal S_*\cap\mathcal S\cap\mathcal R_\ell$ and the parametrizations
\begin{align*}
 H_z(a)=x+\mathscr F_z a+h_z(\mathscr F_z a),
 \qquad z=(\omega,x)\in\Gamma',
\end{align*}
are defined on a common coordinate ball $D$, with 
$\|\pi_z^u\|\le\ell$ by
Proposition~\ref{prop:pesin-block-package}.

For integers $m$ sufficiently large that $\overline B(0,1/m)$
lies in the interior of this common domain $D$, set
\begin{align*}
 E_m=\left\{z=(\omega,x)\in\Gamma':
 (\omega,H_z(a))\in\mathscr P(z)
 \text{ for every }|a|\le1/m\right\}.
\end{align*}
The compact leaves form a measurable family by
\cite[Section~4.4]{LuoZhao2024}. Since they are closed and
$H_z$ is continuous in its parameter, the condition defining
$E_m$ can be tested on a countable dense subset of
$\overline B(0,1/m)$. Thus $E_m$ is measurable in the
$\mu$-completion. By item~(1), these sets exhaust $\Gamma'$,
so some $E_m$ has positive measure. Taking a Borel subset of
the same measure and applying inner regularity gives a
positive-measure compact Pesin block $\Gamma\subset E_m$.

Fix $z=(\omega,x)\in\Gamma$. Any path in $W^u(z)$ starting at
$x$ and leaving $H_z(B(0,1/m))$ must meet a point $y=H_z(a)$
with $|a|=1/m$. Since $\mathscr F_z$ is orthonormal,
\begin{align*}
 \frac1m
 =\|\mathscr F_z a\|_X
 =\|\pi_z^u(y-x)\|_X
 \le\ell\|y-x\|_X
 \le\ell l
\end{align*}
where $l$ is the length of the path. 
Consequently, setting $R_{\mathscr P}=1/(2m\ell)$ gives
\begin{align*}
 \{\omega\}\times B_{W^u(z)}(x,R_{\mathscr P})
 \subset\{(\omega,H_z(a)):|a|<1/m\}
 \subset\mathscr P(z).
\end{align*}
This proves \eqref{eq:uniform-plaque-margin}.

\emph{Step 3: the leaf-volume kernels.}
For either pair $(\mathbb S,\zeta)$ in item~(3), define
\begin{align*}
 V_z(B)=\operatorname{vol}^{u}(B\cap\zeta(z)),
 \qquad z\in\mathbb S,\quad B\in\mathcal B(Y_*).
\end{align*}
For $\mathscr P$, measurability follows from the leaf
parametrizations and the area formula; for
$\widetilde{\mathscr P}$, it follows from
\cite[Proposition~5.1(c)]{LuoZhao2024}.
These measures have finite mass almost everywhere by the
local leaf construction and the same proposition.
Their mass is positive almost everywhere by item~(1),
since the atoms contain unstable neighborhoods.
We fix a finite-measure-valued Borel version of $z\mapsto V_z$,
setting it to zero on the exceptional null set.
Disintegrate $\mu|_{\mathbb S}$ over $\mathcal Q_\zeta$:
\begin{align*}
 \mu|_{\mathbb S}
 =\int_{\mathbb S/\zeta}\mu_s^\zeta\,\bar\mu_\zeta(\dd s),
\end{align*}
where $\mu_s^\zeta$ are conditional probabilities, and set
\begin{align*}
 \nu_s^\zeta(B)
 =\int_{\mathbb S}V_z(B)\,\mu_s^\zeta(\dd z).
\end{align*}
For $\bar\mu_\zeta$-almost every $s$, the measure
$\mu_s^\zeta$ is concentrated on $\mathcal Q_\zeta^{-1}\{s\}$,
and $V_z$ agrees $\mu_s^\zeta$-almost everywhere with the
volume measure of this same geometric atom. Hence
\begin{align*}
 \nu_s^\zeta(B)
 =\operatorname{vol}^{u}
   \bigl(B\cap\mathcal Q_\zeta^{-1}\{s\}\bigr),
 \qquad B\in\mathcal B(Y_*),
\end{align*}
simultaneously for all Borel $B$, with finite positive total mass.
Setting $\nu_s^\zeta=0$ on a Borel quotient-null set containing
the exceptional labels gives the required Borel kernel of
finite measures and proves \eqref{eq:leaf-volume-kernel}.
\end{proof}

\section{Proof of the noise-induced volume transport criterion}
\label{sec:noise-criterion-proof}
In this section, we prove Theorem~\ref{thm:noise-induced-volume-transport} under its stated hypotheses and write $k=\dim E^u$. Our starting point is a single stationary transition: the initial state has law $\rho$, the preparation noise block has law $\ell$, and the noise after that block is independent of both. We select $k$ coordinates in the preparation noise block, lift their physical endpoints to the actual stationary histories, and align the resulting disks with an unstable cone. The rest of the proof transports a positive part of their volume from the remote past so that the limit contains a submeasure with absolute conditional measures on unstable leaves. Ergodicity then upgrades it to the SRB property of the Markov sample measures.

We retain the convention $\omega^-=(\omega_i)_{i<0}$ and
$\omega^+=(\omega_i)_{i\ge0}$. The preparation noise uses the block
$\omega_0$, so its endpoint is followed by the future
$\theta\omega^+=(\omega_1,\omega_2,\ldots)$.
In the preparation integrals, $\omega_0$ and $\theta\omega^+$
are separate coordinates with laws $\ell$ and $\Prob^+$,
respectively. We use the notation
\begin{align*}
 \Prob_1^+(\dd\omega^+):=\prod_{i\ge1}\ell(\dd\omega_i)
\end{align*}
for integration over the noise blocks after preparation; the zeroth
block is integrated separately.  The hypotheses of Theorem~\ref{thm:noise-induced-volume-transport} are assumed throughout this section. 

\subsection{Transverse endpoint disks from one noise block}

Fixing the initial state $x$ and a complementary noise coordinate $\zeta$ gives a family of time-one endpoints $a\mapsto S(x,\zeta+\iota Ga)$, where $Ga=\sum_{i=1}^k a_i g_i$. We shall choose one tuple $g$ and one coordinate ball $B(c,R)$ on which these maps are embedded disks carrying positive stationary mass. The noise after the preparation block is used to test their tangents, not to define their weights.

The following observation allows us to check transversality using
only the future noise and the current state, before choosing a
compatible two-sided history.

\begin{lemma}
\label{lem:forward-center-stable-filtration}
Let $k=\dim E^u$ and $\mu^+=\mathbb P^+\otimes\rho$.
There is a Borel family of closed codimension-$k$ subspaces
$E^{cs,+}(\omega^+,x)$, defined on a $\mu^+$-conull Borel subset
of $\Omega^+\times X$, such that
\begin{align*}
 E^{cs,+}(\omega^+,x)
 =\left\{v\in X:
   \limsup_{n\to\infty}\frac1n
   \log\|Df_{\omega^+}^n(x)v\|\le0\right\}
\end{align*}
throughout this subset. Moreover,
\begin{align*}
 E^{cs}(z)=E^{cs,+}(p^+z)
 \qquad\text{for $\mu$-almost every $z$}.
\end{align*}
\end{lemma}

\begin{proof}
At a two-sided regular point $z=(\omega,x)$, decompose
$v=v_u+v_{cs}$ according to $X=E^u(z)\oplus E^{cs}(z)$.
The center-stable component has upper exponential growth rate
at most zero. If $v_u\ne0$, its lower exponential growth rate
is positive and dominates that of the center-stable component.
Thus $v$ has upper exponential growth rate at most zero if and
only if $v\in E^{cs}(z)$.

The derivative products in this characterization depend only
on $p^+z=(\omega^+,x)$. Hence all compatible regular histories
over the same future--state pair give the same center-stable
subspace.

To obtain a Borel version, disintegrate $\mu$ over $p^+$.
For $\mu^+$-almost every factor point, the conditional measure
is concentrated on compatible regular histories. By the preceding
observation, the conditional law of $(E^{cs})^\perp$ on the Polish
Grassmannian $\operatorname{Gr}_k(X)$ is a Dirac mass.
The Dirac embedding has a Borel inverse on its image, so these
conditional laws determine a Borel family of $k$-planes on a
$\mu^+$-conull Borel subset. Taking orthogonal complements defines
$E^{cs,+}$ and gives the asserted agreement with $E^{cs}$.
The growth characterization holds simultaneously for all $v\in X$
at each retained factor point, since it holds at every compatible
regular history.
\end{proof}

Recall that $\mathsf C(\ell)$ is the subspace of continuity, and $\iota: \mathcal U\to \mathscr E$ is the embedding as defined in \eqref{eq:subsapce-continuity}. For linearly independent $g_1,\ldots,g_m\in\mathsf C(\ell)$, define the linear operator $G:\mathbb R^m\to \mathsf C(\ell)$ by $Ga=\sum_{i=1}^m a_i g_i$. The next lemma characterizes $\mathsf C(\ell)$ by conditional densities, which follows directly from \cite[Theorem 3.5.2 and Proposition 3.4.3]{Bogachev2010}. 
\begin{lemma}

Let $\mathscr E_g^c$ be any closed complement of $\iota G\mathbb R^m$
in $\mathscr E$, and let $\ell_g^c$ be the image of $\ell$ under the
projection onto $\mathscr E_g^c$ along $\iota G\mathbb R^m$.
There is a nonnegative Borel function
$r_g:\mathscr E_g^c\times\mathbb R^m\to[0,\infty)$ such that
\begin{align}\label{eq:noise-coordinate-density}
 \int_{\mathscr E} F(\xi)\,\ell(\dd\xi)
 &=\int_{\mathscr E_g^c}\int_{\mathbb R^m}
 F(\zeta+\iota Ga)\,r_g(\zeta,a)\,\dd a\,\ell_g^c(\dd\zeta)
\end{align}
for every nonnegative Borel function $F$ on $\mathscr E$.
Moreover, $\int_{\mathbb R^m}r_g(\zeta,a)\,\dd a=1$
for $\ell_g^c$-almost every $\zeta$.
\end{lemma}

We now use the dense range of the noise derivative given by \eqref{eq:main-dense-noise-range} to select $k$ fixed
noise directions along which the time-one map produces disks transverse
to the centre-stable space on a set of positive measure. Proposition~\ref{prop:aligned-endpoint-disks}
then shows that a fixed number of forward iterates brings their
tangent spaces into an unstable cone.  We write $\omega_0(\zeta, u)=\zeta+\iota Gu$. 

\begin{proposition}
\label{prop:noise-transverse-source}
There exist linearly independent
$g_1,\ldots,g_k\in\mathsf C(\ell)$, a ball $U\subset\mathbb R^k$,
and a Borel set $\Lambda\subset X\times\mathscr E_g^c$ of positive
$\rho\otimes\ell_g^c$-measure, with the following
properties.
\begin{enumerate}
  \item For each $b=(x,\zeta)\in\Lambda$, the map
  \begin{align}\label{eq:endpoint-source-disk}
   I_b(u)=S(x,\omega_0(\zeta, u)),\qquad u\in U,
  \end{align}
  is a $C^2$ embedding with injective differential, and $(b,u)\mapsto I_b(u)$
  is Borel. 
  \item With 
  \begin{align}\label{eq:betae-qe}
    \beta_{\rm e}=\frac{\rho\otimes\ell_g^c|_\Lambda}{\rho\otimes\ell_g^c(\Lambda)}, \, \text{ and  }  q_{\rm e}(b,u)=\rho\otimes\ell_g^c(\Lambda)\,r_g(\zeta,u), 
  \end{align}
  the induced measure on the surfaces $I_b(U), \, b\in \Lambda$ is a submeasure of $\rho$:  
  \begin{align}\label{eq:restricted-endpoint-disks}
    0\ne\rho_{\rm e}
    :=\int_\Lambda (I_b)_*\bigl(q_{\rm e}(b,u)\,\dd u\bigr)\,
    \beta_{\rm e}(\dd b)
    \le\rho,
   \end{align}
   where $\dd u$ is the restriction of Lebesgue measure to $U$. 
  \item The surfaces are transversal to the center-stable direction, i.e., 
  \begin{align}\label{eq:transversality-3}
    DI_b(u)\mathbb R^k\oplus E^{cs,+}(\theta\omega^+,I_b(u))=X
   \end{align}
   on a set of positive
   $\Prob_1^+(\dd\omega^+)\beta_{\rm e}(\dd b)q_{\rm e}(b,u)\,\dd u$ measure.
\end{enumerate}
\end{proposition}

\begin{proof}
\emph{Selection of the noise directions.}
Take an initial state $x$, a preparation block $\omega_0$, and its subsequent future $\theta\omega^+$ independently, with laws $\rho,\ell,\Prob^+$,
respectively. Since $S_*(\rho\otimes\ell)=\rho$ by stationarity,
$(\theta\omega^+,S(x,\omega_0))$ has law $\Prob^+\otimes\rho$. Hence $E^{cs,+}(\theta\omega^+,S(x,\omega_0))$ is defined
and has codimension $k$ almost surely by
Lemma~\ref{lem:forward-center-stable-filtration}. By \ref{N:coordinates}, choose a countable set
$\mathcal U^0\subset\mathsf C(\ell)$ dense in $\mathcal U$.
Whenever $\mathbb D S(x,\omega_0)$ has dense range, its boundedness by \ref{N:regularity}  implies
that $\mathbb D S(x,\omega_0)\mathcal U^0$ is dense in $X$. The orthogonal
projections of these vectors onto $E^{cs,+}(\theta\omega^+,S(x,\omega_0))^\perp$
are therefore dense in this $k$-dimensional space. In particular,
one can choose $g_1,\ldots,g_k\in\mathcal U^0$ whose projected images
form a basis, but the choice may depend on $(x,\omega_0,\theta\omega^+)$.

For each fixed choice of $g_1,\ldots,g_k$, the event that their
projected images form a basis is Borel: it is the event on which
the Gram determinant of those images is positive. There are only
countably many such choices, and the union of their events contains,
up to a null set, the positive-probability event in
\eqref{eq:main-dense-noise-range}. We may therefore fix linearly independent 
$g_1,\ldots,g_k\in\mathcal U^0$ for which
\begin{align}\label{eq:transversal-1}
 \operatorname{span}\{\mathbb D S(x,\omega_0)g_1,\ldots,
 \mathbb D S(x,\omega_0)g_k\}\oplus E^{cs,+}(\theta\omega^+,S(x,\omega_0))=X
\end{align}
on a set of positive $\rho\otimes\ell\otimes\Prob^+$ measure.

\emph{Selection of a common ball.}
Write $\gamma=\rho\otimes\ell_g^c$. For the moment use
\eqref{eq:endpoint-source-disk} to define $I_b(u)$ for every
$b=(x,\zeta)$ and $u\in\mathbb R^k$. By \ref{N:regularity}, $I_b$ is
$C^2$ and $DI_b(u)=\mathbb D S(x,\omega_0(\zeta, u))G$; the map and its
first derivative are jointly Borel in $(b,u)$. By
\eqref{eq:noise-coordinate-density} and stationarity,
\begin{align}\label{eq:noise-slice-stationarity}
 \int (I_b)_*\bigl(r_g(\zeta,u)\,\dd u\bigr)\,\gamma(\dd b)=\rho.
\end{align}
For $\omega_0(\zeta,u)=\zeta+\iota Gu$ we have $I_b(u)=S(x,\omega_0)$ and
$DI_b(u)e_i=\mathbb D S(x,\omega_0)g_i$ for $1\le i\le k$.
Thus the transverse event for the fixed directions $g_1,\ldots,g_k$ from \eqref{eq:transversal-1} 
takes the form
\begin{align*}
 DI_b(u)\mathbb R^k\oplus E^{cs,+}(\theta\omega^+,I_b(u))=X.
\end{align*}
Applying \eqref{eq:noise-coordinate-density} to its indicator for
fixed $x$ and $\theta\omega^+$ and then integrating 
shows that its measure under
$\Prob_1^+(\dd\omega^+)\gamma(\dd b)r_g(\zeta,u)\,\dd u$
equals the positive probability obtained in \eqref{eq:transversal-1}. 

For each ball $B(c,R)$ with rational centre and radius, let $\mathfrak B_{c,R}$ be the set of 
labels $b$ for which
\begin{align*}
 s_b(c):=\inf_{|v|=1}\|DI_b(c)v\|_X>0,\qquad
 \sup_{u\in\overline B(c,R)}\|DI_b(u)-DI_b(c)\|\le s_b(c)/2.
\end{align*}
For each label  $b\in \mathfrak B_{c,R}$,
integration along the segment joining $u,v\in B(c,R)$ gives
\begin{align*}
 \|I_b(u)-I_b(v)\|_X\ge \tfrac12 s_b(c)|u-v|.
\end{align*}
Hence $I_b$ is an embedding on $B(c,R)$ with injective differential.
Conversely, if $DI_b(u_0)$ is injective, then
$\inf_{|v|=1}\|DI_b(u_0)v\|_X>0$. By continuity of $DI_b$, there is
a rational ball containing $u_0$ for which $b$ is retained.
Thus, for every transverse point $(\theta\omega^+,b,u_0)$, there is a rational
ball containing $u_0$ for which the label $b$ is retained. Since there
are only countably many rational balls and the transverse event has
positive measure, one such ball still contains a positive measure of
transverse points with retained labels. Fix this ball as $U$ and
denote its set of retained labels by $\Lambda$. In particular,
$\gamma(\Lambda)>0$.

By \eqref{eq:betae-qe}, on $\Lambda\times U$ we have
\begin{align*}
 q_{\rm e}(b,u)\,\dd u\,\beta_{\rm e}(\dd b)
 =r_g(\zeta,u)\,\dd u\,\gamma(\dd b).
\end{align*}
Thus, for every Borel set $A\subset X$,
\begin{align*}
 \rho_{\rm e}(A)
 =\int_\Lambda\int_U \mathbf 1_A(I_b(u))r_g(\zeta,u)\,\dd u\,\gamma(\dd b)
 \le \rho(A)
\end{align*}
by \eqref{eq:noise-slice-stationarity}. The same identity shows that
the positive transverse mass retained on $\Omega^+\times\Lambda\times U$
is unchanged when expressed in terms of $\beta_{\rm e}$ and $q_{\rm e}$.
Since this mass is at most $\rho_{\rm e}(X)$, the measure $\rho_{\rm e}$
is nonzero.
\end{proof}

\subsection{Alignment of the endpoint disks within an unstable cone}

The transverse endpoint disks need not lie in an unstable cone.
We advance them by a fixed number of steps and retain a positive
part whose tangents enter such a cone. We then obtain uniform
control on neighborhoods of the retained points, while preserving
domination by the stationary measure.

Let $I_b:U\to X$, $\beta_{\rm e}$ and $q_{\rm e}$ be as in
Proposition~\ref{prop:noise-transverse-source}, with $b=(x,\zeta)$.
The endpoint $I_b(u)=S(x,\omega_0(\zeta, u))$ is obtained using the
preparation block $\omega_0(\zeta, u)$.
Write $\omega=[\omega^-;\omega_0,\theta\omega^+]$ for the two-sided noise
sequence with past $\omega^-$, zeroth block $\omega_0$, and future block
$(\theta\omega^+)_i$ at index $i+1$, for $i\ge0$.

For integration, write $a=(b,\omega^-,\theta\omega^+)$ and
$\omega(\zeta,u)=[\omega^-;\omega_0(\zeta, u),\theta\omega^+]$.
For fixed $a$, only the preparation block varies with $u$; all other
noise blocks remain fixed. The pair $(a,u)$ therefore determines the initial
state and the complete noise sequence $(x,\omega(\zeta, u))$.

\begin{proposition}
\label{prop:aligned-endpoint-disks}
Fix $0<\vartheta_*<1$.
There exist a deterministic integer $j_*\ge0$, a probability
measure $\beta_0$ on $\Lambda\times\Omega^-\times\Omega^+$,
and a Borel density
$0\le \mathsf r(a,u)\le q_{\rm e}(b,u)$ with the following properties.
\begin{enumerate}
\item
Under $\beta_0$, the coordinate $\theta\omega^+$ has law $\Prob^+$,
and hence so does $\theta^{j_*+1}\omega^+$.
For $\mathsf r(a,u)>0$, one has
\begin{align*}
 \mathcal Z(a,u)=\Phi^{j_*+1}(\omega(\zeta, u),x)\in Y_*
\end{align*}
where $Y_*$ is the
invariant conull set from
Proposition~\ref{prop:sample-martingale} on which
$\Phi$ is invertible, 
and
\begin{align}\label{eq:transverse-delayed-domination}
 0\ne\mathcal Z_*
 \bigl(\mathsf r(a,u)\,\beta_0(\dd a)\,\dd u\bigr)
 \le\mu.
\end{align}

\item
There are a compact Pesin block $\Gamma_0$, a Borel set
$\mathsf B_0\subset\{\mathsf r>0\}$ of positive
$\mathsf r(a,u)\,\beta_0(\dd a)\,\dd u$ measure, and a deterministic constant $M_{\mathsf r}<\infty$
such that $\mathcal Z(\mathsf B_0)\subset\Gamma_0$ and $\mathsf r\le M_{\mathsf r}$ on $\mathsf B_0$.

\item
There are constants $r_0,c_0,M>0$ such that, for every
$(a,v_0)\in \mathsf B_0$, one has $B(v_0,r_0)\subset U$ from Proposition~\ref{prop:noise-transverse-source} and, with
$z=\mathcal Z(a,v_0)$,
\begin{align}\label{eq:transverse-uniform-tube}
\begin{split}
  &\left\|\pi_z^u
  \left(f_{\theta\omega^+}^{j_*}(I_b(v))
       -f_{\theta\omega^+}^{j_*}(I_b(v'))\right)\right\|_X
\ge c_0|v-v'|,
\qquad v,v'\in B(v_0,r_0),\\
&\left\|f_{\theta\omega^+}^{j_*}\circ I_b
  \right\|_{C^2(B(v_0,r_0);X)}
\le M.
\end{split}
\end{align}
Throughout $B(v_0,r_0)$, the tangent spaces $D(f_{\theta\omega^+}^{j_*}\circ I_b)(v)\mathbb R^k$ 
are graphs over $E^u(z)$ with values in $E^{cs}(z)$,
of adapted slope at most $\vartheta_*$.
\end{enumerate}

\end{proposition}
\begin{proof}
\emph{Step 1: stationary histories and domination.}
Disintegrating $\mu$ with respect to the stationary measure $\rho$,
and using the independence of the future noise from the past
noise and the current state, we obtain a Borel probability kernel
$x\mapsto K_x$ on $\Omega^-$ such that
\begin{align*}
 \mu(\dd\omega,\dd x)
 =\rho(\dd x)K_x(\dd\omega^-)
   \ell(\dd\omega_0)\Prob_1^+(\dd\omega^+).
\end{align*}
Here $K_x$ is the past-noise marginal of the conditional law
of $\omega$ given $x$. Define
\begin{align*}
 \beta_0(\dd a)
 &=\beta_{\rm e}(\dd b)K_x(\dd\omega^-)\Prob_1^+(\dd\omega^+),\\
 Z_0(a,u)&=\Phi(\omega(\zeta,u),x).
\end{align*}
Then $p^+Z_0(a,u)=(\theta\omega^+,I_b(u))$ and the coordinate $\theta\omega^+$ has law $\Prob^+$ under $\beta_0$; shift invariance gives the same law for $\theta^{j_*+1}\omega^+$ for any $j_*\geq 0$.  For every nonnegative Borel function $F$ on $Y$, the identity
$q_{\rm e}(b,u)\,\beta_{\rm e}(\dd b)=r_g(\zeta,u)\,\rho\otimes\ell_g^c(\dd b)$ on $\Lambda\times U$ and invariance of $\mu$ give
\begin{align}\label{eq:transverse-exact-history-lift}
 &\int\int_U F(Z_0(a,u))q_{\rm e}(b,u)\,\dd u\,\beta_0(\dd a)\notag\\
 &\quad=\int_\Lambda\int_U\int_{\Omega^-\times\Omega^+}
 F\bigl(\Phi([\omega^-;\zeta+\iota Gu,\theta\omega^+],x)\bigr)
 K_x(\dd\omega^-)\Prob_1^+(\dd\omega^+)
 r_g(\zeta,u)\,\dd u\,\rho\otimes\ell_g^c(\dd b)\notag\\
 &\quad\le\int_Y F\,\dd\mu.
\end{align}
Indeed, extending the last integral to all $b\in X\times\mathscr E_g^c$ and $u\in\mathbb R^k$ recovers the unrestricted stationary law by \eqref{eq:noise-coordinate-density}.  Moreover, since $K_x$ and $\Prob_1^+$ are probability measures, by \eqref{eq:restricted-endpoint-disks} we have 
\begin{align*}
 \bigl[(Z_0)_*(q_{\rm e}\,\dd u\,\beta_0)\bigr](Y)
 =\int\int_U q_{\rm e}(b,u)\,\dd u\,\beta_0(\dd a)=\int_\Lambda\int_U q_{\rm e}(b,u)\,\dd u\,\beta_{\rm e}(\dd b)
 =\rho_{\rm e}(X)>0.
\end{align*}

By Pesin regularity and Lemma~\ref{lem:forward-center-stable-filtration}, there is a $\mu$-null Borel set $N\subset Y$ outside which $z\in\mathcal R$ and $E^{cs}(z)=E^{cs,+}(p^+z)$. Domination in \eqref{eq:transverse-exact-history-lift} gives
\begin{align*}
 \int\int_U \mathbf1_N(Z_0(a,u))q_{\rm e}(b,u)\,\dd u\,\beta_0(\dd a)
 \le\mu(N)=0.
\end{align*} 
Thus $Z_0^{-1}(N)$ has zero $q_{\rm e}(b,u)\,\dd u\,\beta_0(\dd a)$ mass, and outside this set, $Z_0(a,u)\in\mathcal R$ and 
$E^{cs}(Z_0(a,u))=E^{cs,+}(p^+Z_0(a,u))$.  As the transversality in \eqref{eq:transversality-3} holds on a  set $\mathsf T_0$ of positive
measure that does not depend on $\omega^-$, and $p^+Z_0(a,u)=(\theta\omega^+,I_b(u))$, we have 
\begin{align}\label{eq:transversal-2}
 DI_b(u)\mathbb R^k\oplus E^{cs}(Z_0(a,u))=X
\end{align}
for  $(a,u)\in \mathsf T=\mathsf T_0\setminus Z_0^{-1}(N)$ with positive $q_{\rm e}(b,u)\,\beta_0(\dd a)\,\dd u$ measure,
and $Z_0(a,u)\in\mathcal R$ throughout this set. Here we regard $\mathsf T_0$ as a subset of the full parameter space by allowing all past histories $\omega^-$.

\emph{Step 2: finite-time alignment.} Put $z=Z_0(a,u)$ for $(a,u)\in \mathsf T$. The transversality \eqref{eq:transversal-2}  implies that  $\pi_z^uDI_b(u):\mathbb R^k\to E^u(z)$ is invertible. Consequently, the tangent space of the endpoint disk  $I_b(U)\subset X$ is 
\begin{align*}
 T_{I_b(u)}I_b(U)
 =\{v+L_0v:v\in E^u(z)\}, \text { where } L_0=\pi_z^{cs}DI_b(u)\bigl(\pi_z^uDI_b(u)\bigr)^{-1}.
\end{align*}
The norm equivalence in Proposition~\ref{prop:pesin-block-package} gives $\|L_0\|_{\rm ad}<\infty$, where  
\begin{align*}
  \|L_0\|_{\rm ad}:=\sup_{v\in E^u(z)\setminus\{0\}}
  |L_0v|_z/|v|_z
\end{align*}
is the operator norm induced by the adapted norm
$|\cdot|_z$. By \eqref{eq:transversal-2}, we may choose $M_0>0$ such that for $\mathsf L:=\mathsf T\cap \{\|L_0\|_{\rm ad}\le M_0\}$, one has
\begin{align}\label{eq:mass-lower-bound}
 \int_{\mathsf L}q_{\rm e}(b,u)\,\beta_0(\dd a)\,\dd u>0.
\end{align}
Then we set 
\begin{align*}
 \mathsf r(a,u):=\mathbf1_{\mathsf L}(a,u)\,q_{\rm e}(b,u).
\end{align*}
It follows that  $0\le\mathsf r\le q_{\rm e}$, its total mass is positive, and every point with $\mathsf r(a,u)>0$ satisfies $Z_0(a,u)\in\mathcal R$ and $\|L_0\|_{\rm ad}\le M_0$.

The chain rule, \eqref{eq:iteration-linearization} and invariance of the Oseledets splitting give
\begin{align*}
 \pi_{\Phi^jz}^uD(f_{\theta\omega^+}^j\circ I_b)(u)
 =A^j(z)|_{E^u(z)}\,\pi_z^uDI_b(u).
\end{align*}
Therefore the image tangent space is the graph over $E^u(\Phi^jz)$ of
\begin{align*}
 L_j=A^j(z)|_{E^{cs}(z)}\,L_0
 \bigl(A^j(z)|_{E^u(z)}\bigr)^{-1}.
\end{align*}
Iterating \eqref{eq:exact-u-one-step}--\eqref{eq:exact-cs-one-step}, with the adapted norms at $z$ and $\Phi^jz$, gives
\begin{align*}
 \|L_j\|_{\rm ad}
 \le e^{(\lambda_*^{cs}+2\varepsilon)j}
 M_0e^{-(\lambda_*^u-2\varepsilon)j}=M_0e^{-(\lambda_*^u-\lambda_*^{cs}-4\varepsilon)j}.
\end{align*}
As $\lambda_*^u-\lambda_*^{cs}-4\varepsilon>0$, there exists a deterministic integer $j_*\ge0$ such that 
\begin{align}\label{eq:L_j}
  \|L_j\|_{\rm ad}\le \vartheta_*/2 \quad \text{ for } j\geq j_*. 
\end{align}
 Set
\begin{align*}
 \mathcal Z(a,u)=\Phi^{j_*}Z_0(a,u)
 =\Phi^{j_*+1}(\omega(\zeta,u),x).
\end{align*}
For $\mathsf r(a,u)>0$, invariance of $\mathcal R$ gives $\mathcal Z(a,u)\in\mathcal R\subset Y_*$.  By \eqref{eq:transverse-exact-history-lift}, \eqref{eq:mass-lower-bound} and  invariance,
\begin{align*}
 0\ne\mathcal Z_*\bigl(\mathsf r\,\beta_0\,\dd u\bigr)
 =(\Phi^{j_*})_*(Z_0)_*
  \bigl(\mathsf r\,\beta_0\,\dd u\bigr)\le(\Phi^{j_*})_*\mu=\mu, 
\end{align*}
proving \eqref{eq:transverse-delayed-domination}.

\emph{Step 3: uniform control on full neighborhoods.}
The uniformity sets $\mathcal R_\ell$ as defined in \Cref{def:uniformity-Pesin} exhaust $\mathcal R$. Since $\mathcal Z(a,u)\in\mathcal R$ whenever $\mathsf r(a,u)>0$, choose $\ell_0\ge1$ such that
\begin{align*}
 l_0:=\int\int_U
 \mathbf1_{\mathcal R_{\ell_0}}(\mathcal Z(a,u))
 \mathsf r(a,u)\,\dd u\,\beta_0(\dd a)>0.
\end{align*}
By Lemma~\ref{lem:compact-lusin-blocks}, choose a compact Pesin block $\Gamma_0\subset\mathcal R_{\ell_0}$ such that 
$\mu(\mathcal R_{\ell_0}\setminus\Gamma_0)<l_0/2$.  Domination in \eqref{eq:transverse-delayed-domination} then gives
\begin{align*}
 \int\int_U
 \mathbf1_{\Gamma_0}(\mathcal Z(a,u))
 \mathsf r(a,u)\,\dd u\,\beta_0(\dd a)\geq l_0-\mu(\mathcal R_{\ell_0}\setminus\Gamma_0)>0,
\end{align*}
showing that the set $\left\{(a, u): u \in U, \mathcal{Z}(a, u) \in \Gamma_0, \mathsf r(a, u)>0\right\}$ has  positive $\mathsf r(a,u)\,\beta_0(\dd a)\,\dd u$ measure. 
Writing $U=B(c,R)$, we may, by monotone convergence, choose $0<R_0<R$ and a deterministic $M_{\mathsf r}<\infty$ such that
\begin{align*}
 B_0:=\left\{(a,v)\in \Lambda\times\Omega^-\times\Omega^+\times U:
 \mathcal Z(a,v)\in\Gamma_0,\quad
 |v-c|\le R_0,\quad
 0<\mathsf r(a,v)\le M_{\mathsf r}\right\}
\end{align*}
has positive $\mathsf r(a,u)\,\beta_0(\dd a)\,\dd u$ measure. Fix $R_1$ with $R_0<R_1<R$. At $(a,v)\in B_0$, put $z=\mathcal Z(a,v)$. Since $I_b$ is $C^2$ over $U$ by \Cref{prop:noise-transverse-source}, it follows from \Cref{ass:regular-markov-pesin} and transversality that  
\begin{align*}
 \mathsf M(a,v):=\left\|f_{\theta\omega^+}^{j_*}\circ I_b
   \right\|_{C^2(\overline B(c,R_1);X)}+\left\|
   \bigl(\pi_z^uD(f_{\theta\omega^+}^{j_*}\circ I_b)(v)\bigr)^{-1}
   \right\|<\infty. 
\end{align*}
Set 
\begin{align}\label{eq:mathsf-B_0}
  \mathsf B_0 : = \left\{(a,v)\in B_0: \mathsf M(a,v)\leq M\right\}
\end{align}
where $M$ is sufficiently large that 
\begin{align*}
 \int_{\mathsf B_0}\mathsf r(a,u)\,\beta_0(\dd a)\,\dd u>0.
\end{align*}
By construction, $\mathsf B_0$ is Borel, $\mathcal Z(\mathsf B_0)\subset\Gamma_0$, and $\mathsf r\le M_{\mathsf r}$ on $\mathsf B_0$. This proves item (2) of the proposition. 

We now extend the tangent-cone estimate at each retained center to a coordinate neighborhood of uniform radius, and establish a uniform lower Lipschitz bound for its unstable projection. Fix $(a,v_0)\in\mathsf B_0$ and freeze $z=\mathcal Z(a,v_0)$. For $v\in B(c,R_1)$, put
\begin{align*}
 L_v^u=\pi_z^uD(f_{\theta\omega^+}^{j_*}\circ I_b)(v), \qquad L_v^{cs}&=\pi_z^{cs}D(f_{\theta\omega^+}^{j_*}\circ I_b)(v).
\end{align*}
These are the unstable and centre-stable components of the coordinate derivative, taken with respect to the fixed splitting at $z$. The choice of $\mathsf B_0$ in \eqref{eq:mathsf-B_0} and the alignment estimate \eqref{eq:L_j}  give
\begin{align}\label{eq:L_v0}
 \|(L_{v_0}^u)^{-1}\|\le M,\qquad
 \|L_{v_0}^{cs}(L_{v_0}^u)^{-1}\|_{\rm ad}\le\vartheta_*/2.
\end{align}
Since $\Gamma_0\subset\mathcal R_{\ell_0}$, Proposition~\ref{prop:pesin-block-package} gives
$\|\pi_z^u\|+\|\pi_z^{cs}\|\le\ell_0$.
Combining this with the selected $C^2$ bound in \eqref{eq:mathsf-B_0} yields
\begin{align}
 \|L_v^u-L_{v_0}^u\|+\|L_v^{cs}-L_{v_0}^{cs}\|
 \le\ell_0M|v-v_0|.
\end{align}
Choose a deterministic $r_0>0$ such that
\begin{align}\label{eq:r_0}
 r_0<R_1-R_0,\qquad
 2\ell_0M^2r_0\le1,\qquad
 4\ell_0^2M^2(1+\ell_0)r_0\le\vartheta_*.
\end{align}
The first inequality and $|v_0-c|\le R_0$ imply
$B(v_0,r_0)\subset B(c,R_1)\subset U$. Note that for $v\in B(v_0,r_0)$,
\begin{align*}
 \|(L_{v_0}^u)^{-1}(L_v^u-L_{v_0}^u)\|
 \le\ell_0M^2r_0\le\tfrac12,
\end{align*}
which shows that 
\begin{align*}
 L_v^u\text{ is invertible},\qquad \text{ and }
 \|(L_v^u)^{-1}\|\le2M.
\end{align*}
It follows from the norm comparison in \Cref{prop:pesin-block-package} and \eqref{eq:L_v0}-\eqref{eq:r_0} that 
\begin{align*}
  \|L_v^{cs}(L_v^u)^{-1}\|_{\rm ad}&\leq \|L_{v_0}^{cs}(L_{v_0}^u)^{-1}\|_{\rm ad} + \|L_v^{cs}(L_v^u)^{-1}
  -L_{v_0}^{cs}(L_{v_0}^u)^{-1}\|_{\rm ad}\\
  &\leq \vartheta_*/2 + \left\|\bigl[L_v^{cs}-L_{v_0}^{cs}
  +L_{v_0}^{cs}(L_{v_0}^u)^{-1}(L_{v_0}^u-L_v^u)\bigr]
  (L_v^u)^{-1}\right\|_{\rm ad}\\
  &\leq \vartheta_*/2 + \left\|\bigl[L_v^{cs}-L_{v_0}^{cs}
  +L_{v_0}^{cs}(L_{v_0}^u)^{-1}(L_{v_0}^u-L_v^u)\bigr]
  \right\|_{\rm ad}2\ell_0 M\\
  &\leq \vartheta_*/2+2\ell_0^2M^2|v-v_0|+\vartheta_*\ell_0^3M^2|v-v_0|\leq \vartheta_*. 
\end{align*}
Consequently, the tangent space of the iterated surfaces 
\begin{align}\label{eq:slopetheta_*}
 D(f_{\theta\omega^+}^{j_*}\circ I_b)(v)\mathbb R^k
 =\{w+L_v^{cs}(L_v^u)^{-1}w:w\in E^u(z)\}
\end{align}
has the required slope $\vartheta_*$ throughout $B(v_0,r_0)$.

Finally, we pass from derivative control to a lower Lipschitz bound for the unstable projection. For $v,v'\in B(v_0,r_0)$, their joining segment remains in this ball, and
\begin{align*}
 \pi_z^u\left(
 f_{\theta\omega^+}^{j_*}(I_b(v))
 -f_{\theta\omega^+}^{j_*}(I_b(v'))\right)
 -L_{v_0}^u(v-v')=\int_0^1
 \bigl(L_{v'+s(v-v')}^u-L_{v_0}^u\bigr)(v-v')\,\dd s.
\end{align*}
Hence, by \eqref{eq:r_0}, 
\begin{align*}
 \left\|\pi_z^u\left(
 f_{\theta\omega^+}^{j_*}(I_b(v))
 -f_{\theta\omega^+}^{j_*}(I_b(v'))\right)
 -L_{v_0}^u(v-v')\right\|_X\le\ell_0Mr_0|v-v'|
 \le\frac1{2M}|v-v'|.
\end{align*}
Since $\|(L_{v_0}^u)^{-1}\|\le M$, we also have
$\|L_{v_0}^u(v-v')\|_X\ge M^{-1}|v-v'|$. The triangle inequality therefore yields
\begin{align*}
 \left\|\pi_z^u\left(
 f_{\theta\omega^+}^{j_*}(I_b(v))
 -f_{\theta\omega^+}^{j_*}(I_b(v'))\right)\right\|_X
 \ge\frac1{2M}|v-v'|.
\end{align*}
This proves the first estimate in \eqref{eq:transverse-uniform-tube} with $c_0=(2M)^{-1}$. The second follows by restricting the selected $C^2$ bound in \eqref{eq:mathsf-B_0} to $B(v_0,r_0)$. 
\end{proof}

We now restrict the aligned disks from
Proposition~\ref{prop:aligned-endpoint-disks} to fixed parameter
cubes while retaining positive mass. The resulting disks contain,
at every positive-density point, a complete admissible graph with
uniform extension margins.  In what follows, we apply
Proposition~\ref{prop:aligned-endpoint-disks} with
$0<\vartheta_*\le\vartheta_\Gamma$ for $\vartheta_\Gamma$ from  Definition~\ref{def:admissible-graph}.

\begin{proposition}
\label{prop:uniform-endpoint-source}
There exist bounded cubes
\begin{align*}
 U^{\rm in}\Subset U^{\rm mid}\Subset U
\end{align*}
and a Borel density $p_a(u)$ such that the following hold.
\begin{enumerate}
\item
$p_a(u)=0$ outside $U^{\rm in}$, and $\mathcal Z(a,u)\in\Gamma_0$ whenever $p_a(u)>0$. Moreover,
\begin{align*}
 &0\le p_a(u)\le\1_{\mathsf B_0}(a,u)\mathsf r(a,u),\\
 &0\ne\mathcal Z_*\left(p_a(u)\,\beta_0(\dd a)\,\dd u\right)\le\mu.
\end{align*}

\item
For every label $a=(b,\omega^-,\theta\omega^+)$ with $\int_{U^{\rm in}}p_a(u)\,\dd u>0$, the restriction of $f_{\theta\omega^+}^{j_*}\circ I_b$ to $U^{\rm mid}$ is a $C^2$ embedding. There are deterministic constants $0<c_s<C_s<\infty$, independent of the label, such that for every $u\in U^{\rm mid}$,
\begin{align}
 &0\le p_a(u)\le C_s,\notag\\
 &c_s|e|\le\bigl\|D(f_{\theta\omega^+}^{j_*}\circ I_b)(u)e\bigr\|_X
 \le C_s|e|,\qquad e\in\mathbb R^k.
 \label{eq:curved-source-uniform-bounds}
\end{align}

\item
After decreasing $c_*$ from Proposition~\ref{prop:graph-transform} if necessary, the following holds for every $(a,u)$ with $p_a(u)>0$. Put $z=\mathcal Z(a,u)$ and $r=c_*\mathbb L(z)$. The set 
\begin{align*}
  \Delta_a:= f_{\theta\omega^+}^{j_*}(I_b(U^{\rm mid}))
\end{align*} 
contains a $C^2$ graph
\begin{align*}
 e\longmapsto \mathscr{G}^{a,u}(e):=\pi_Xz+e+\psi_{a,u}(e),
 \qquad e\in\overline B_z^u(0,r),\qquad
 \psi_{a,u}(e)\in E^{cs}(z),
\end{align*}
which is admissible in the sense of Definition~\ref{def:admissible-graph}, with the fixed constants $\vartheta_\Gamma,H_\Gamma$. The inverse coordinate maps from these unstable balls to $U^{\rm mid}$, and their first derivatives, are jointly Borel.
\end{enumerate}
\end{proposition}

\begin{proof}
\emph{Step 1: proof of item (1).}
By Proposition~\ref{prop:aligned-endpoint-disks}, every $(a,u)\in\mathsf B_0$ satisfies $B(u,r_0)\subset U$. Since $U$ is bounded, the set
\begin{align*}
 U_c:=\{u\in U:\text{ there is }a\text{ such that }(a,u)\in\mathsf B_0\}
\end{align*}
can be covered by finitely many sufficiently small grid cubes. Moreover, as the coordinate measure has a density with respect to $\dd u$, the grid boundaries have zero $\mathsf r(a,u)\,\beta_0(\dd a)\,\dd u$ measure by Fubini. Since $B(u,r_0)\subset U$ for every $u\in U_c$, we have $\operatorname{dist}(U_c,\partial U)\ge r_0$. Choose the grid mesh sufficiently small relative to $r_0$ and then select a cube $U^{\rm in}$ for which
\begin{align}\label{eq:ca}
 \int c(a)\,\beta_0(\dd a)>0,\qquad
 \text{where }c(a):=\int\1_{\mathsf B_0}(a,u)\1_{U^{\rm in}}(u)\mathsf r(a,u)\,\dd u.
\end{align}
Choose a concentric larger cube $U^{\rm mid}$ such that $U^{\rm in}\Subset U^{\rm mid}\Subset U$ and $\operatorname{diam}U^{\rm mid}<r_0$. Make the restriction in the density by putting
\begin{align*}
 p_a(u)=\1_{\{c(a)>0\}}\1_{\mathsf B_0}(a,u)\1_{U^{\rm in}}(u)\mathsf r(a,u).
\end{align*}
It follows that $p_a\le\1_{\mathsf B_0}\mathsf r$, so \eqref{eq:transverse-delayed-domination} gives $\mathcal Z_*(p_a(u)\,\beta_0(\dd a)\,\dd u)\le\mu$. Also, $\mathcal Z(a,u)\in\Gamma_0$ whenever $p_a(u)>0$. Moreover,
\begin{align*}
 \int p_a(u)\,\beta_0(\dd a)\,\dd u
 =\int c(a)\,\beta_0(\dd a)>0.
\end{align*}
This proves item (1).

\emph{Step 2: proof of item (2).}
If $c(a)>0$, there is a center $u_0\in U^{\rm in}$ with $(a,u_0)\in\mathsf B_0$. The whole cube $U^{\rm mid}$ then lies in $B(u_0,r_0)$. Proposition~\ref{prop:aligned-endpoint-disks} gives a $C^2$ bound and a lower Lipschitz bound for the unstable projection of $f_{\theta\omega^+}^{j_*}\circ I_b$ on this cube, so its restriction to $U^{\rm mid}$ is a $C^2$ embedding. Differentiating the lower Lipschitz bound \eqref{eq:transverse-uniform-tube} and using the uniform projection bounds on $\Gamma_0$ from Proposition~\ref{prop:pesin-block-package} gives the lower derivative bound in \eqref{eq:curved-source-uniform-bounds}. The remaining bounds follow from the selected $C^2$ bound and $\mathsf r\le M_{\mathsf r}$ on $\mathsf B_0$ in \eqref{eq:mathsf-B_0}, where we take $c_s=c_0/\ell_0$ and $C_s=1+\max\{M,M_{\mathsf r},c_s\}$. This proves item (2).

\emph{Step 3: proof of item (3).}
Since $U^{\rm in}\Subset U^{\rm mid}$, choose $d_1>0$ such that
\begin{align*}
 \overline B(u,2d_1)\subset U^{\rm mid},
 \qquad u\in U^{\rm in}.
\end{align*}
Fix $(a,u)$ with $p_a(u)>0$, put $z=\mathcal Z(a,u)$, and define
\begin{align*}
 P_{a,u}(v)
 =\pi_z^u\bigl(f_{\theta\omega^+}^{j_*}(I_b(v))
              -f_{\theta\omega^+}^{j_*}(I_b(u))\bigr),
 \qquad v\in U^{\rm mid}.
\end{align*}
Since $(a,u)\in\mathsf B_0$ and $U^{\rm mid}\subset B(u,r_0)$, \eqref{eq:transverse-uniform-tube} and Proposition~\ref{prop:pesin-block-package} imply
\begin{align*}
 |P_{a,u}(v)-P_{a,u}(v')|_z
 \ge\|P_{a,u}(v)-P_{a,u}(v')\|_X
 \ge c_0|v-v'|,
 \qquad v,v'\in U^{\rm mid}.
\end{align*}
Thus $P_{a,u}$ is injective and its derivative is invertible. By the inverse function theorem, $P_{a,u}(B(u,2d_1))$ is open and contains zero. Compactness of $\overline B(u,2d_1)$ implies that every boundary point of this image comes from $\partial B(u,2d_1)$ and therefore has adapted distance at least $2c_0d_1$ from zero. Consequently,
\begin{align}\label{eq:domain-of-inverse}
 B_z^u(0,2c_0d_1)\subset P_{a,u}(B(u,2d_1)).
\end{align}
The inverse is $C^2$ on this unstable ball and satisfies, for $e\in B_z^u(0,2c_0d_1)$ and $h\in E^u(z)$,
\begin{align}\label{eq:inverse-coordinate-estimate}
 |P_{a,u}^{-1}(e)-u|\le c_0^{-1}|e|_z,\qquad
 |D(P_{a,u}^{-1})(e)h|\le c_0^{-1}|h|_z.
\end{align}

On $B_z^u(0,2c_0d_1)$, define
\begin{align*}
 \psi_{a,u}(e)
 =\pi_z^{cs}\bigl(f_{\theta\omega^+}^{j_*}(I_b(P_{a,u}^{-1}(e)))-\pi_Xz\bigr).
\end{align*}
Since $P_{a,u}(u)=0$ and $\pi_Xz=f_{\theta\omega^+}^{j_*}(I_b(u))$, we have $\psi_{a,u}(0)=0$ and
\begin{align}\label{eq:graph-identity-cs}
  f_{\theta\omega^+}^{j_*}(I_b(P_{a,u}^{-1}(e)))
 =\pi_Xz+e+\psi_{a,u}(e)=: \mathscr{G}^{a,u}(e).
\end{align}
For $v=P_{a,u}^{-1}(e)$, the chain rule and the slope estimate \eqref{eq:slopetheta_*} from Proposition~\ref{prop:aligned-endpoint-disks} give
\begin{align}\label{eq:Dpsi_au}
 \|D\psi_{a,u}(e)\|_{\rm ad}
 =\bigl\|\pi_z^{cs}D(f_{\theta\omega^+}^{j_*}\circ I_b)(v)
 [DP_{a,u}(v)]^{-1}\bigr\|_{\rm ad}
 \le\vartheta_*.
\end{align}
Differentiating \eqref{eq:graph-identity-cs} twice and projecting onto the two invariant subspaces yields
\begin{align*}
 D^2\psi_{a,u}(e)
 =
 \bigl[\pi_z^{cs}-D\psi_{a,u}(e)\pi_z^u\bigr]
 D^2(f_{\theta\omega^+}^{j_*}\circ I_b)(v)\circ
 \bigl(D(P_{a,u}^{-1})(e),D(P_{a,u}^{-1})(e)\bigr).
\end{align*}
The projections are contractions in the adapted norm, and $|w|_z\le\ell_0\|w\|_X$ on $\Gamma_0$ by Proposition~\ref{prop:pesin-block-package}. Therefore \eqref{eq:inverse-coordinate-estimate}, \eqref{eq:Dpsi_au} and the $C^2$ bound in \eqref{eq:transverse-uniform-tube} imply
\begin{align}
 \|D^2\psi_{a,u}(e)\|_{\rm ad}
 \le(1+\vartheta_*)\ell_0M c_0^{-2}.
\end{align}

Decrease, if necessary, the coefficient $c_*$ from Proposition~\ref{prop:graph-transform} so that
\begin{align}\label{eq:rechoose-c*}
 c_*r_*\le c_0d_1,\qquad
 c_*r_*(1+\vartheta_*)\ell_0M c_0^{-2}\le H_\Gamma.
\end{align}
By Lemma~\ref{lem:ambient-lyapunov-interface}, $\mathbb L(z)=r_*L(z)^{-q_*}\le r_*$, so
\begin{align*}
 r:=c_*\mathbb L(z)\le c_*r_*\le c_0d_1.
\end{align*}
It follows from \eqref{eq:domain-of-inverse} that the inverse and graph function are defined on a neighborhood of $\overline B_z^u(0,r)$. Moreover, \eqref{eq:inverse-coordinate-estimate} gives
\begin{align*}
 P_{a,u}^{-1}(\overline B_z^u(0,r))
 \subset\overline B(u,d_1)\subset U^{\rm mid}.
\end{align*}
Thus \eqref{eq:graph-identity-cs} parametrizes a $C^2$ graph over $\overline B_z^u(0,r)$ contained in $f_{\theta\omega^+}^{j_*}(I_b(U^{\rm mid}))$.

For $\bar\psi(v)=r^{-1}\psi_{a,u}(rv)$ on the adapted unit ball, we have $\bar\psi(0)=0$, and \eqref{eq:Dpsi_au}--\eqref{eq:rechoose-c*} give
\begin{align*}
 \|D\bar\psi\|_\infty&\le\vartheta_*\le\vartheta_\Gamma,\\
 \operatorname{Lip}_{\rm ad}(D\bar\psi)
 &\le r(1+\vartheta_*)\ell_0M c_0^{-2}\le H_\Gamma.
\end{align*}
This proves admissibility with the same constants for all retained points.

Finally, using the Borel orthonormal frames from Lemma~\ref{lem:compact-lusin-blocks}, the map
\begin{align*}
 (a,u,v)\longmapsto
 \bigl(a,u,\mathscr F_{\mathcal Z(a,u)}^{-1}P_{a,u}(v)\bigr)
\end{align*}
is Borel and injective on $\{(a,u,v):p_a(u)>0,\ v\in U^{\rm mid}\}$. The Lusin--Souslin theorem gives a jointly Borel inverse on its image. Returning to the unstable coordinates, this proves the joint Borel measurability of $P_{a,u}^{-1}$. Its derivative
\begin{align*}
 D(P_{a,u}^{-1})(e)
 =\bigl[DP_{a,u}(P_{a,u}^{-1}(e))\bigr]^{-1}
\end{align*}
is Borel by continuity of matrix inversion in these frames. This proves item (3).
\end{proof}

We record the conditional source measures and their volume bounds that will be used later.
Disintegrating $\beta_0$ over the remaining future
$\theta^{j_*+1}\omega^+$ gives a probability kernel $\beta_{0,\eta}$ with
\begin{align}
 \beta_0(\dd a)
 &=\int_{\Omega^+}\beta_{0,\eta}(\dd a)\,\Prob^+(\dd\eta),\notag\\
 \beta_{0,\eta}\{a:\theta^{j_*+1}\omega^+=\eta\}&=1
 \quad\text{for $\Prob^+$-almost every $\eta$}.
 \label{eq:source-label-disintegration}
\end{align}
Here $\eta$ is a value of the remaining future; $\omega^+$ retains its
meaning in the preparation coordinates.

For $c(a)>0$ in \eqref{eq:ca} and 
$\Delta_a=f_{\theta\omega^+}^{j_*}(I_b(U^{\rm mid}))$, write
$m_{\Delta_a}$ for its induced Hilbert volume. Its parametrization has Jacobian
\begin{align*}
 J_a(u)
 =\det\!\left(
 D(f_{\theta\omega^+}^{j_*}\circ I_b)(u)^*
 D(f_{\theta\omega^+}^{j_*}\circ I_b)(u)\right)^{1/2},\text{ such that }
 c_s^k\le J_a(u)\le C_s^k,
\end{align*}
for $u\in U^{\rm mid}$ by \eqref{eq:curved-source-uniform-bounds}. The area formula therefore gives
\begin{align}\label{eq:q_a}
 (f_{\theta\omega^+}^{j_*}\circ I_b)_*(p_a(u)\,\dd u)
 =q_a\,m_{\Delta_a},\quad \text{ with }
 q_a\bigl(f_{\theta\omega^+}^{j_*}(I_b(u))\bigr)
 =\frac{p_a(u)}{J_a(u)}\leq c_s^{-k}C_s.
\end{align}
For $c(a)=0$, set $\Delta_a=\varnothing$ and take $m_{\Delta_a}=0$. Since $\beta_{0,\eta}$ is a probability
kernel,
\begin{align}\label{eq:Vs}
 0<V_s:=\operatorname*{ess\,sup}_{\eta\sim\Prob^+}
 \int m_{\Delta_a}(\Delta_a)\,\beta_{0,\eta}(\dd a)\le C_s^k\left|U^{\rm mid}\right|<\infty,
\end{align}
where the lower bound follows from 
\begin{align*}
  0&<\mathcal Z_*\left(p_a(u)\,\beta_0(\dd a)\,\dd u\right)(Y_*)
  =\int_{\Omega^+}\int
  \int_{\Delta_a}q_a(u)m_{\Delta_a}(\dd u)
  \beta_{0,\eta}(\dd a)\Prob^+(\dd\eta)\\
  &\le c_s^{-k}C_s
  \int_{\Omega^+}\int m_{\Delta_a}(\Delta_a)
  \beta_{0,\eta}(\dd a)\Prob^+(\dd\eta)
  \le c_s^{-k}C_sV_s.
\end{align*}

\subsection{Transport to unstable manifolds}
 We keep the labels $a=(b,\omega^-,\theta\omega^+)$, with $b=(x,\zeta)$,
and the probability measure $\beta_0$ from
Proposition~\ref{prop:aligned-endpoint-disks}. The source disk is $\Delta_a=f_{\theta\omega^+}^{j_*}(I_b(U^{\rm mid}))$ with induced Hilbert volume $m_{\Delta_a}$ and its remaining
future is $\theta^{j_*+1}\omega^+$. If $n$ denotes the number of iterates
after alignment, the cocycle identity gives
\begin{align}\label{eq:cocyclej_*+n}
 \pi_X\Phi^n\mathcal Z(a,u)
 =f_{\theta^{j_*+1}\omega^+}^{\,n}
   \bigl(f_{\theta\omega^+}^{j_*}(I_b(u))\bigr)=f_{\theta\omega^+}^{j_*+n}(I_b(u)).
\end{align}
The full orbit point is therefore
$\Phi^{n+j_*+1}(\omega(\zeta,u),x)$. Throughout this subsection,
$\bar\omega\in\Omega$ denotes the prescribed terminal noise sequence
and indexes the sample measure $\mu_{\bar\omega}$ in the pullback argument. Our aim is to obtain a nonzero component of the sample measure
$\mu_{\bar\omega}$ by comparison with the pullback measures
$(f_{\theta^{-n}\bar\omega}^{\,n})_*\rho$ in view of \Cref{prop:correspondence-Markov-measures}.
The symbols $\omega^-$, $\omega^+$ and $\omega(\zeta,u)$ retain their
meanings in the source construction. We write $\pi_\Omega$ and $\pi_X$
for the base and state projections; the terminal base to be compared
with $\bar\omega$ is
\begin{align*}
 \pi_\Omega\Phi^n\mathcal Z(a,u)
 =\theta^{n+j_*+1}\omega(\zeta,u).
\end{align*}

Choose the compact positive-measure block
$\Gamma\subset\mathcal S$ and $R_{\mathscr P}>0$ from
Proposition~\ref{prop:subordinate-partitions}. Apply all return estimates
on $\Gamma_0\cup\Gamma$, and denote their uniform constants by a
$\Gamma$ subscript.

The next proposition produces the absolutely continuous component needed
for the ergodic argument in the following subsection. 

\begin{proposition}
\label{prop:source-unstable-component}
There is a finite submeasure $0\ne\nu\le\mu$, supported on $\mathcal S$,
whose conditional measures on $\mathscr P$ are absolutely continuous with
respect to the volume kernels $\nu_s^\mathscr P$ in Proposition~\ref{prop:subordinate-partitions}.
\end{proposition}

The proof is given at the end of this subsection and has three parts: conditional returns, complete branches, and
a limit on genuine plaques. The first lemma below uses the stationary domination of the source to obtain
returns carrying a uniformly positive mass. Set
\begin{align}\label{eq:hatkappa}
 \widehat\kappa=\mathcal Z_*\bigl(p_a(u)\,\beta_0(\dd a)\,\dd u\bigr).
\end{align}
By Proposition~\ref{prop:uniform-endpoint-source},
$0\ne\widehat\kappa\le\mu$ and $\widehat\kappa$ is supported on $\Gamma_0$. Using \eqref{eq:source-label-disintegration}, define
\begin{align}\label{eq:kappa0eta}
 \kappa_{0,\eta}(\dd a,\dd u)
 =p_a(u)\,\dd u\,\beta_{0,\eta}(\dd a),\quad \text{ and }
 \kappa_{n,\eta}
 =\1_\Gamma(\Phi^n\mathcal Z(a,u))\kappa_{0,\eta},
 \qquad n\ge1.
\end{align}

\begin{lemma}\label{lem:returns-uniform-mass}
The following conclusions hold. 
\begin{enumerate}
  \item Outside a fixed
  $\Prob^+$-null set and for every $n\ge1$, we have 
  \begin{align}\label{eq:returned-state-kernel}
   0\le(\pi_X\circ\mathcal Z)_*\kappa_{n,\eta}
   \le(\pi_X\circ\mathcal Z)_*\kappa_{0,\eta}\le\rho.
  \end{align}
  \item There are $a_*>0$, a Borel set $\Omega_{\rm src}\subset\Omega$ of positive probability,
  and measurable increasing times $n_j(\bar\omega)\to\infty$ on
  $\Omega_{\rm src}$ such that the total mass satisfies
  \begin{align}\label{eq:uniform-latent-return-mass}
   \kappa_{n_j(\bar\omega),\eta_{\bar\omega,n_j(\bar\omega)}}(1)\ge a_*,
   \quad \text{ where }\eta_{\bar\omega,n}:=\mathfrak p^+\theta^{-n}\bar\omega.
  \end{align}
  \item For $\kappa_{n,\eta}$-almost every $(a,u)$, one has 
  $\mathcal Z(a,u)\in\Gamma_0$ and
  $\Phi^n\mathcal Z(a,u)\in\Gamma$.
  For every  $\bar\omega\in\Omega_{\rm src}$, put
  $\eta=\eta_{\bar\omega,n}$. Then, for
  $\kappa_{n,\eta}$-almost every $(a,u)$, the noise coordinate
  of the terminal point satisfies 
  \begin{align}\label{eq:latent-base-convergence}
   d_\Omega(\pi_\Omega\Phi^n\mathcal Z(a,u),\bar\omega)
   \le\varepsilon_n,
   \qquad \varepsilon_n\downarrow0.
  \end{align}
\end{enumerate}

\end{lemma}

\begin{proof}
\emph{Step 1: conditional domination.}
Compatibility of $\mathcal Z$ with the remaining future and
$\widehat\kappa\le\mu$ give
\begin{align*}
 \Prob^+(\dd\eta)\bigl[(\pi_X\circ\mathcal Z)_*\kappa_{0,\eta}\bigr](\dd x)
 =(p^+)_*\widehat\kappa(\dd\eta,\dd x)\le\Prob^+(\dd\eta)\rho(\dd x).
\end{align*}
Fix a countable algebra generating $\mathcal B(X)$. For each set $B$
in this algebra, testing the displayed order on $A\times B$ for all
Borel $A\subset\Omega^+$ gives
$\bigl[(\pi_X\circ\mathcal Z)_*\kappa_{0,\eta}\bigr](B)\le\rho(B)$ for almost every $\eta$. Remove the union
of these countably many null sets. For every remaining $\eta$, the
monotone-class theorem extends the inequality to all Borel $B$.
Since $\kappa_{n,\eta}\le\kappa_{0,\eta}$, this proves
\eqref{eq:returned-state-kernel} simultaneously for every $n$.

\emph{Step 2: positive return mass.}
Since each $\eta_{\bar\omega,n}=\mathfrak p^+\theta^{-n}\bar\omega$ has law $\Prob^+$, a countable
intersection gives a conull Borel set $\Omega_*$ of $\bar\omega$ on which
\eqref{eq:returned-state-kernel},
\eqref{eq:source-label-disintegration}, and the conditional
volume bound \eqref{eq:Vs} defining $V_s$ hold at $\eta=\eta_{\bar\omega,n}$
for every $n\ge1$.
Put
$M_n(\bar\omega)=\kappa_{n,\eta_{\bar\omega,n}}(1)$ on $\Omega_*$, and set $M_n=0$ on its complement. These functions are Borel
and lie in $[0,1]$. Shift invariance and disintegration, and \eqref{eq:hatkappa}-\eqref{eq:kappa0eta} give
\begin{align*}
 \int_{\Omega} M_n(\bar\omega)\,\Prob(\dd\bar\omega)
 = \int_{\Omega^+} \kappa_{n,\eta}(1)\,\Prob^+(\dd\eta)=\int_{Y_*} \frac{\dd\widehat\kappa}{\dd\mu}(z)\1_\Gamma(\Phi^nz)\,\dd\mu(z).
\end{align*}
The ergodic theorem gives
$N^{-1}\sum_{n=1}^N\1_\Gamma(\Phi^nz)\to\mu(\Gamma)$ for
$\mu$-almost every $z$, yielding 
\begin{align*}
  \int_\Omega\limsup_{N\to\infty}
  \frac1N\sum_{n=1}^N M_n(\bar\omega)\,\Prob(\dd\bar\omega)
  \ge\lim_{N\to\infty}\int_{\Omega}\frac1N\sum_{n=1}^N M_n(\bar\omega)\,\Prob(\dd\bar\omega)
 =\widehat\kappa(Y_*)\mu(\Gamma)>0
\end{align*}
by the reverse Fatou inequality. 
Consequently, there is a deterministic $a_*>0$ such that the
Borel set
\begin{align*}
 \Omega_{\rm src}
 :=\left\{\bar\omega\in \Omega_*:
 \limsup_{N\to\infty}\frac1N\sum_{n=1}^N M_n(\bar\omega)>2a_*\right\}
\end{align*}
has positive probability, on which the inequality
$M_n(\bar\omega)\ge a_*$ holds for infinitely many $n$. Enumerating these indices in
increasing order gives measurable times $\{n_j(\bar\omega)\}$ and proves
\eqref{eq:uniform-latent-return-mass}. 

\emph{Step 3: endpoint blocks and base matching.}
By Proposition~\ref{prop:uniform-endpoint-source} and \eqref{eq:hatkappa}, the 
source measure  $\widehat\kappa$ 
is supported on $\Gamma_0$ as 
$\mathcal Z(a,u)\in\Gamma_0$ whenever $p_a(u)>0$.
Therefore, by the definition of $\kappa_{n,\eta}(\dd a,\dd u)$ in \eqref{eq:kappa0eta}, one has 
\begin{align*}
 \mathcal Z(a,u)\in\Gamma_0,\qquad
 \Phi^n\mathcal Z(a,u)\in\Gamma
 \quad\text{for }\kappa_{n,\eta}\text{-almost every }(a,u).
\end{align*}
Fix $n\ge1$ and $\bar\omega\in\Omega_{\rm src}$, and put $\eta
=\eta_{\bar\omega,n}=\mathfrak p^+\theta^{-n}\bar\omega$. The support identity in
\eqref{eq:source-label-disintegration}, together with the
definition $\mathcal Z(a,u)=\Phi^{j_*+1}(\omega(\zeta, u),x)$ from 
Proposition~\ref{prop:aligned-endpoint-disks}, gives
\begin{align*}
 \mathfrak p^+\pi_\Omega\mathcal Z(a,u)
 =\eta
 =\mathfrak p^+\theta^{-n}\bar\omega
 \quad\text{for }\kappa_{n,\eta}\text{-almost every }(a,u).
\end{align*}
Equivalently, in the preparation coordinates,
\begin{align*}
 \bigl(\omega(\zeta,u)\bigr)_{j_*+1+m}
 =\bar\omega_{m-n},\qquad m\ge0.
\end{align*}
Thus, for $i\ge-n$, taking $m=i+n\ge0$ gives
\begin{align*}
 \bigl(\pi_\Omega\Phi^n\mathcal Z(a,u)\bigr)_i=\bigl(\omega(\zeta,u)\bigr)_{j_*+1+i+n}
 =\bar\omega_{(i+n)-n}=\bar\omega_i.
\end{align*}
Thus the terminal base and $\bar\omega$ can differ only at
coordinates $i<-n$. The desired estimate \eqref{eq:latent-base-convergence} then follows from \eqref{eq:omega-distance}. 
\end{proof}

By the preceding results, each source point returning to $\Gamma$
admits an admissible disk whose iterated image contains a graph
approximating the local unstable manifold at the terminal point
in $C^1$.
We now cover the returned source points
\begin{align}\label{eq:returned-points}
 G_{n,a}
 =\left\{f_{\theta\omega^+}^{j_*}(I_b(u)):
 p_a(u)>0,\ \Phi^n\mathcal Z(a,u)\in\Gamma\right\}
\end{align}
by source pieces whose $n$-step images are graphs over fixed
terminal coordinate cubes.
The grid of cubes controls the overlap of these pieces.
Since the source density may vanish on parts of a piece,
we also select pieces according to their average density.
This yields uniformly bounded normalized densities on the terminal
graphs while retaining positive mass along the selected return times.
Recall that $\Delta_a=f_{\theta\omega^+}^{j_*}(I_b(U^{\rm mid}))$ and  $q_a$ is the density defined in \eqref{eq:q_a} such that 
\begin{align*}
  (f_{\theta\omega^+}^{j_*}\circ I_b)_*(p_a(u)\,\dd u)
  =q_a\,m_{\Delta_a}. 
 \end{align*}

\begin{lemma}
\label{lem:curved-source-branch-transport}
There are $n_0\ge1$, $L_\Gamma\in\mathbb N$ and
$C_\Gamma^{\rm out}<\infty$, and a set $\mathbb G$ of finitely many cubes from a fixed grid in $\mathbb R^k$, such that for $\beta_0$-almost every
source label $a$ and every $n\ge n_0$, there are 
countably many open pieces $\Delta_{a,l}\subset\Delta_a, l\in\mathbb N$ with masses
\begin{align}\label{eq:Mal-positive-mass}
 M_{a,l}=\int_{\Delta_{a,l}}q_a\,\dd m_{\Delta_a}>0
\end{align}
satisfying the following properties.

\begin{enumerate}
\item
The restriction of $f_{\theta^{j_*+1}\omega^+}^{\,n}$ maps
$\Delta_{a,l}$ diffeomorphically onto a graph $D_{a,l}$ over
$Q_{a,l}^\circ$, where $Q_{a,l}\in \mathbb G$. 
It has a selected center
\begin{align*}
 z_{a,l}=\Phi^n\mathcal Z(a,u_{a,l})\in\Gamma,
 \qquad
 f_{\theta\omega^+}^{j_*}(I_b(u_{a,l}))
 \in \Delta_{a,l}\cap G_{n,a},
\end{align*}
while its parametrization extends to a neighborhood
of $\overline Q_{a,l}$ and differs by at most
$C_\Gamma e^{-\chi_\Gamma n}$ in $C^1(\overline Q_{a,l};X)$
from the local unstable manifold $W^u_{\loc}(z_{a,l})\subset\mathscr P(z_{a,l})$ parameterized over the same cube.

\item
For every future noise $\eta$ in a  common $\Prob^+$-conull set independent of $n\geq n_0$, the measure 
\begin{align*}
 \sigma_{n,\eta}
 =\frac1{L_\Gamma}\int\sum_l
 q_a\,m_{\Delta_{a,l}}\,\beta_{0,\eta}(\dd a)
\end{align*}
satisfies $\sigma_{n,\eta}\le(\pi_X\circ\mathcal Z)_*\kappa_{0,\eta}$ 
and
\begin{align}\label{eq:retained-branch-mass}
 \kappa_{n,\eta}(1)\ge a_*
 \quad\Longrightarrow\quad
 \sigma_{n,\eta}(X)\ge\frac{a_*}{2L_\Gamma}.
\end{align}
Here $a_*$ is from \eqref{eq:uniform-latent-return-mass}. 
\item
Each selected branch satisfies
\begin{align*}
 (f_{\theta^{j_*+1}\omega^+}^{\,n})_*
 \bigl(q_a\,m_{\Delta_{a,l}}\bigr)
 \le C_\Gamma^{\rm out}M_{a,l}\,m_{D_{a,l}}.
\end{align*}
\end{enumerate}
\end{lemma}

\begin{proof}
Restrict the labels to a common $\beta_0$-conull Borel set on which all finite future compositions are $C^2$ and injective, as follows from Assumption~\ref{ass:regular-markov-pesin} and the fact that $\theta^{j_*+1}\omega^+$ has law $\Prob^+$. 

\emph{Step 1: terminal graphs in fixed coordinates.}
For $\pi_X\mathcal Z(a,u)\in G_{n,a}$ as in \eqref{eq:returned-points}, Proposition~\ref{prop:uniform-endpoint-source} supplies an admissible graph $\mathscr{G}^{a,u}(B_{z_0}^u(0,r))\subset \Delta_a$ centered at $\pi_Xz_0$ for  $z_0=\mathcal Z(a,u)\in\Gamma_0$. By Proposition~\ref{prop:graph-transform}, the image of this admissible graph under $f_{\theta^{j_*+1}\omega^+}^{\,n}$ contains a terminal admissible graph 
\begin{align*}
  \mathscr G_{n}^{a,u}(e) = \pi_Xz_n + e + \psi_n^{a,u}(e)
\end{align*}
through $\pi_X\Phi^n\mathcal Z(a,u)$, and by choosing a common terminal radius $0<R<r_\Gamma$ as in \eqref{eq:r_Gamma}, there is a unique $\mathcal D_0(R)\subset \mathscr{G}^{a,u}(B_{z_0}^u(0,r))$ such that $f_{\theta^{j_*+1}\omega^+}^{\,n}$ is a diffeomorphism from $\mathcal D_0(R)$ onto $\mathscr G_{n}^{a,u}(B_{z_n}^u(0,R))$, where $z_n=\Phi^n\mathcal Z(a,u)$. 

At each $z_0\in\Gamma$, choose an orthogonal coordinate projection
$X\to\mathbb R^k$ that is isometric on $E^u(z_0)$.
By continuity of the unstable spaces on $\Gamma$, this projection
has lower bound $3/4$ on $E^u(z)$ for all $z$ in a sufficiently
small neighborhood of $z_0$.
Compactness therefore gives finitely many compact sets
$\Gamma_i\subset\Gamma$ with total number denoted by $L_\Gamma$ covering $\Gamma$ and corresponding
orthogonal coordinate projections $\mathbf K_i:X\to\mathbb R^k$
such that
\begin{align}\label{eq:kappa_i}
 |\mathbf K_i v|\ge\tfrac34\|v\|_X,
 \qquad v\in E^u(z),\quad z\in\Gamma_i,
 \qquad 1\le i\le L_\Gamma.
\end{align}
By the $C^1$ continuity of the local unstable manifolds on $\Gamma$ from \Cref{lem:compact-lusin-blocks} and \eqref{eq:unstable-parametrization}, their graph functions $h_z$ have  derivative norm at most $1/8$ on a common smaller ball $\overline B_z^u(0,R)$ after decreasing $R$ if necessary. After increasing $n_0$, \eqref{eq:inclination-return} gives the bound $1/4$ for $h_{z_n}$ and $\psi_{n}^{a,u}$ over $\overline B_{z_n}^u(0,R)$. Thus, for either graph $\mathscr G(v)=\pi_Xz+v+\psi(v)$ with height function $\psi\in \{\psi_{n}^{a,u},h_z\}$ at $z=(\omega,\pi_Xz)\in\Gamma_i$,  by \eqref{eq:kappa_i}, 
\begin{align}\label{eq:Ki-Lip}
\begin{split}
  &|\mathbf K_i(\mathscr G(v)-\mathscr G(w))|
  \geq \left|\mathbf K_i(v-w)\right|-\|D\psi\|_{\infty}\left|(v-w)\right|\ge\tfrac12\|v-w\|_X,\text{ and }\\
  &{\rm dist}_{\mathscr G}(\mathscr G(v),\mathscr G(w))
  \le \int_0^1 \left\|\frac{\dd}{\dd t}\mathscr G(v+t(w-v))\right\|dt \\
  &\leq \int_0^1\|(w-v)+D \psi(v+t(w-v))(w-v)\|_X d t
  \leq \tfrac54\|v-w\|_X
\end{split}
\end{align}
where ${\rm dist}_{\mathscr G}$ denotes the intrinsic distance on the graph $\mathscr G$. Therefore, there are deterministic constants $\mathrm k_\Gamma,r_c>0$ such that
\begin{align}\label{eq:fixed-terminal-projection-bilip}
\begin{split}
  |\mathbf K_i(y)-\mathbf K_i(y')|
  &\ge \mathrm k_\Gamma {\rm dist}_{\mathscr G}(y,y'), \text{ for } y,y'\in \mathscr G\left(B_z^u(0, R)\right), \\
  B(\mathbf K_i(\pi_Xz),4r_c)&\subset\mathbf K_i(\mathscr{G}\left(B_z^u(0, R)\right)).
\end{split}
\end{align}
To see the second inclusion, choose $\ell$ with $\Gamma\subset\mathcal R_\ell$.
The norm comparison gives
\begin{align*}
 \{v\in E^u(z):\|v\|_X\le R/(2\ell)\}
 \subset B_z^u(0,R).
\end{align*}
Apply Lemma~\ref{lem:colipschitz-covering} on this closed ball
to the map
$v\mapsto\mathbf K_i(\mathscr G(v))-\mathbf K_i(\pi_Xz)$.
By \eqref{eq:Ki-Lip}, its lower Lipschitz constant is $1/2$, so
\begin{align*}
 B(\mathbf K_i(\pi_Xz),R/(4\ell))
 \subset\mathbf K_i(\mathscr G(B_z^u(0,R))).
\end{align*}
Choosing $0<r_c<R/(16\ell)$ proves the second inclusion in
\eqref{eq:fixed-terminal-projection-bilip}.

We now cut the terminal graphs into pieces over fixed coordinate cubes. We choose the cubes so that both graph parametrizations extend beyond their boundaries and the corresponding local unstable pieces lie in their $\mathscr P$-atoms in Proposition~\ref{prop:subordinate-partitions}.
Choose a grid $\{Q_j\}$ of cubes  in $\mathbb R^k$ of side $s>0$ with
\begin{align*}
 \sqrt{k}s<\min\{r_c/4,\mathrm k_\Gamma R_{\mathscr P}/2\},
\end{align*}
where $R_{\mathscr P}$ is the constant in Proposition~\ref{prop:subordinate-partitions}, 
and retain the finitely many closed cubes meeting $\mathbf K_i(\pi_X\Gamma_i)$: 
\begin{align}\label{eq:mathbbG}
  \mathbb G = \left\{Q\in \{Q_j\}: Q\cap \mathbf K_i(\pi_X\Gamma_i)\neq \emptyset \text{ for some } 1\leq i\leq L_{\Gamma}\right\}
\end{align}
For each cube $Q\in \mathbb G$, let $Q^*$ be its closed $r_c$-neighborhood. Fix $z\in\Gamma_i$ with $\mathbf K_i(\pi_Xz)\in Q$. For every $q\in Q^*$,
\begin{align}\label{eq:graphsonQ*}
 |q-\mathbf K_i(\pi_Xz)|
 \le \operatorname{dist}(q,Q)+\operatorname{diam}Q\le r_c+\sqrt{k}s<2r_c.
\end{align}
Thus $Q^*\subset B(\mathbf K_i(\pi_Xz),2r_c)$ and therefore by \eqref{eq:fixed-terminal-projection-bilip}, the parametrizations of $\mathscr G_{n}^{a,u}$ and  $W_{\rm loc}^u(z)$ using $\mathbf K_i$ as the coordinate map are defined on a neighborhood of $Q^*$.

For a point $y$ in the corresponding piece of $W^u_{\loc}(z)$ over $Q$, both $\mathbf K_i(y)$ and $\mathbf K_i(\pi_Xz)$ belong to $Q$. The distance estimate in \eqref{eq:fixed-terminal-projection-bilip} gives
\begin{align}\label{eq:unstable-in-atoms}
 \operatorname{dist}_{W^u_{\loc}(z)}(y,\pi_Xz)
 \le \mathrm k_\Gamma^{-1}
      |\mathbf K_i(y)-\mathbf K_i(\pi_Xz)|\le \mathrm k_\Gamma^{-1}\sqrt{k}s
 <R_{\mathscr P}/2.
\end{align}
Hence this entire local unstable piece lies in $\mathscr P(z)$ by \eqref{eq:uniform-plaque-margin}.

We now express the inclination estimate in the fixed coordinates given by $\mathbf K_i$. For $z=\Phi^n\mathcal Z(a,u)\in\Gamma_i$, let $H(v)=\pi_Xz+v+h_z(v)$ be the unstable graph  on the same adapted unstable  ball $B_z^u(0, R)$ as $\mathscr G_n^{a,u}$, and put $P_{\mathscr G}=\mathbf K_i\circ\mathscr G_n^{a,u}$ and $P_H=\mathbf K_i\circ H$. For $q\in Q^*$, write $v=P_{\mathscr G}^{-1}(q)$ and $v'=P_H^{-1}(q)$. The preceding lower Lipschitz bound \eqref{eq:Ki-Lip} and \eqref{eq:inclination-return} give
\begin{align*}
 \|v-v'\|_X
 \le2|P_{\mathscr G}(v)-P_{\mathscr G}(v')|
 =2|P_H(v')-P_{\mathscr G}(v')|\le C_\Gamma e^{-\chi_\Gamma n}.
\end{align*}
Since $H$ and $DH$ are uniformly Lipschitz on $B_z^u(0, R)$ by Proposition~\ref{prop:graph-transform}, \eqref{eq:inclination-return} further gives
\begin{align*}
 &\|\mathscr G_n^{a,u}(v)-H(v')\|_X
 +\|D\mathscr G_n^{a,u}(v)-DH(v')\|\\
 &\le \left\|\mathscr{G}_n^{a, u}(v)-H(v)\right\|_X+\left\|H(v)-H\left(v^{\prime}\right)\right\|_X+\left\|D \mathscr{G}_n^{a, u}(v)-D H(v)\right\|+\left\|D H(v)-D H\left(v^{\prime}\right)\right\|\\
 &\le C_\Gamma e^{-\chi_\Gamma n}
\end{align*}
by enlarging $C_\Gamma$. The coordinate derivatives have uniformly bounded inverses by \eqref{eq:Ki-Lip}. Thus
\begin{align*}
 D(\mathscr G_n^{a,u}\circ P_{\mathscr G}^{-1})(q)
 &=D\mathscr G_n^{a,u}(v)
   [\mathbf K_iD\mathscr G_n^{a,u}(v)]^{-1},\\
 D(H\circ P_H^{-1})(q)
 &=DH(v')[\mathbf K_iDH(v')]^{-1}.
\end{align*}
These identities and the inverse-matrix identity give the required $C^1$ estimate over $\overline Q$:
\begin{align}\label{eq:inclination}
  \|\mathscr G_n^{a,u}\circ P_{\mathscr G}^{-1}
    -H\circ P_H^{-1}\|_{C^1(\overline Q;X)}
  \le C_\Gamma e^{-\chi_\Gamma n}.
 \end{align}

\emph{Step 2: proof of item (1).} Step 1 supplies a complete inverse branch through each returned point.
We now  construct the covering family $\Delta_{a,l}$ with the corresponding $Q_{a,l}$ to organize these branches into a countable family measurable in
the source label, so that their induced measures can be integrated
against $\beta_{0,\eta}$. 

Fix $i$ and $Q\in\mathbb G$. For each $n,a$, put
\begin{align*}
  \mathcal K(v)=\mathbf K_i(\pi_X\Phi^n\mathcal Z(a,v))=\mathbf K_i\bigl(f_{\theta\omega^+}^{j_*+n}(I_b(v))\bigr),
 \qquad v\in U^{\rm mid},
\end{align*}
where the second equality follows from \eqref{eq:cocyclej_*+n}. Consider the maps $\mathcal I\in C^1(Q^*;\mathbb R^k)$ satisfying
\begin{align}\label{eq:sheet-jet-identities}
 \mathcal I(Q^*)\subset U^{\rm mid},
 \qquad \mathcal K(\mathcal I(q))=q,
 \qquad q\in Q^*.
\end{align}
For each returned point $\pi_X\mathcal Z(a,u)\in G_{n,a}$ in \eqref{eq:returned-points}, with $z_n=\Phi^n\mathcal Z(a,u)\in\Gamma_i$ and $\mathbf K_i(\pi_Xz_n)\in Q$, Step 1 supplies an inverse core $\mathcal D_0(R)$ and the inverse branch
\begin{align}\label{eq:Iq}
 \mathcal I(q)
 =(f_{\theta\omega^+}^{j_*}\circ I_b)^{-1}
 \left[
 \left(\mathbf K_i\circ
 \bigl(f_{\theta^{j_*+1}\omega^+}^{\,n}|_{\mathcal D_0(R)}\bigr)
 \right)^{-1}(q)
 \right],
 \qquad q\in Q^*.
\end{align}
Here $\mathcal D_0(R)$ is associated with the chosen returned point $u$ and may vary with $u$, even when $n,a,i,Q$ are fixed. The inverse is unique on each such core, while different cores may determine the same or different inverse branches. We claim that two such inverses either have disjoint images or coincide. Indeed, an intersection of their images gives equality at the same coordinate, since $\mathcal K\circ \mathcal I=\operatorname{Id}$. The inverse function theorem makes their equality set relatively open in $Q^*$, while continuity makes it closed. Connectedness of $Q^*$ then gives equality everywhere and the claim follows. Distinct inverses consequently have disjoint nonempty open images of $\operatorname{int}Q^*$ in $\mathbb R^k$, so there are at most countably many.

On the other hand, the set of all triples satisfying the inverse branch condition 
\begin{align*}
 \left\{(n,a,\mathcal I):
 \mathcal I\in C^1(Q^*;\mathbb R^k),\
 \mathcal I(Q^*)\subset U^{\rm mid},\
 \mathcal K\circ\mathcal I=\operatorname{Id}_{Q^*}\right\}
\end{align*}
is Borel, where $\mathcal K$ depends on $n,a$ as above. Indeed, the range condition is open in the separable Banach space $C^1(Q^*;\mathbb R^k)$. For each fixed $q\in Q^*$, the map $(n,a,\mathcal I)\mapsto\mathcal K(\mathcal I(q))$ is Borel by joint measurability of $\mathcal K$ and continuity of evaluation on $C^1(Q^*;\mathbb R^k)$. Since $\mathcal K\circ\mathcal I$ is continuous, the inverse identity can be tested on a fixed countable dense subset of $Q^*$, giving a countable intersection of Borel conditions.  For each fixed $i,Q$, the Lusin--Novikov theorem
\cite[Theorem~18.10]{Kechris} gives a Borel enumeration of these
inverse branches without repetitions. 
Combining the enumerations over the finitely many pairs $(i,Q)$,
write the resulting inverses as $\mathcal I_{a,l}$, with each
index $l$ recording its associated pair $(i,Q)$, and put
$Q_{a,l}=Q$, suppressing the dependence on $n$.

Fix $n,l$, and let $i$ be the projection index recorded by $l$.
Define
\begin{align}\label{eq:center-condition}
\begin{split}
  C_l
  &=\bigl\{(a,u):
  u\in\mathcal I_{a,l}(Q_{a,l}^\circ),\
  p_a(u)>0,\
  \Phi^n\mathcal Z(a,u)\in\Gamma_i\bigr\},\\
  E_l
  &=\operatorname{proj}_a C_l
  =\bigl\{a:\text{there exists }u\in U^{\rm mid}
  \text{ with }(a,u)\in C_l\bigr\}.
\end{split}
\end{align}
Here the dependence on $n$ is suppressed. The set $C_l$ is Borel,
so $E_l$ is analytic. By the Jankov--von Neumann theorem and passage to
$\beta_0$-Borel versions, after restricting the labels to one
common $\beta_0$-conull Borel set for all $n,l$, each $E_l$
is Borel and admits a Borel selection $a\mapsto u_{a,l}$
with $(a,u_{a,l})\in C_l$.
We retain $\mathcal I_{a,l}$ exactly when $a\in E_l$.

For each retained inverse $\mathcal I_{a,l}$, keep its original index $l$ and define $ z_{a,l}
=\Phi^n\mathcal Z(a,u_{a,l})$ and 
\begin{align*}
 \Delta_{a,l}
 =f_{\theta\omega^+}^{j_*}
   \bigl(I_b(\mathcal I_{a,l}(Q_{a,l}^\circ))\bigr),\qquad 
 D_{a,l}
 =f_{\theta^{j_*+1}\omega^+}^{\,n}(\Delta_{a,l}). 
\end{align*}
Differentiating \eqref{eq:sheet-jet-identities} gives
\begin{align*}
 D\mathcal K(\mathcal I_{a,l}(q))D\mathcal I_{a,l}(q)
 =\operatorname{Id}_{\mathbb R^k},
 \qquad q\in Q_{a,l}^\circ.
\end{align*}
Thus $D\mathcal I_{a,l}(q)$ is invertible, so
$\mathcal I_{a,l}(Q_{a,l}^\circ)$ is open by the inverse function theorem. Consequently, $\Delta_{a,l}$ is open in $\Delta_a$. Moreover,
\begin{align*}
 q\longmapsto
 f_{\theta\omega^+}^{j_*+n}
 \bigl(I_b(\mathcal I_{a,l}(q))\bigr),
 \qquad q\in Q_{a,l}^\circ,
\end{align*}
parametrizes $D_{a,l}$, and its composition with $\mathbf K_i$ is the identity. Hence $D_{a,l}$ is a graph over $Q_{a,l}^\circ$, and
$f_{\theta^{j_*+1}\omega^+}^{\,n}|_{\Delta_{a,l}}$
is a diffeomorphism onto this graph.

At the selected center $u_{a,l}$, Step 1 supplies an inverse defined on a neighborhood of $Q_{a,l}^*$. This inverse and $\mathcal I_{a,l}$ both send $\mathbf K_i(\pi_Xz_{a,l})$ to $u_{a,l}$. By the uniqueness of inverse branches on the connected set $Q_{a,l}^*$, they agree throughout $Q_{a,l}^*$. The terminal parametrization therefore extends to a neighborhood of $Q_{a,l}$ and satisfies the required $C^1$ inclination estimate relative to the corresponding parametrization of $W^u_{\loc}(z_{a,l})$ by \eqref{eq:inclination}. The latter parametrizes a piece contained in $\mathscr P(z_{a,l})$ by \eqref{eq:unstable-in-atoms}. Moreover, $\Delta_{a,l}\subset\mathcal D_0(R)$, where $\mathcal D_0(R)$ is the source subdisk as in \eqref{eq:Iq} for the initial graph $\mathscr G^{a,u_{a,l}}$. Hence the Jacobian distortion estimate \eqref{eq:bounded-distortion-main} applies on $\Delta_{a,l}$. This finishes the proof of item (1) except for \eqref{eq:Mal-positive-mass}, which is proved in the next step.

\emph{Step 3: proof of item (2).}
We first establish the covering and overlap estimate needed for
the mass selection. Fix $n,a$. For $\pi_X\mathcal Z(a,u)\in G_{n,a}$, choose $i$ with
$\Phi^n\mathcal Z(a,u)\in\Gamma_i$, and put $q=\mathbf K_i\bigl(\pi_X\Phi^n\mathcal Z(a,u)\bigr)$. 
If $q\in Q^\circ$ for $Q\in\mathbb G$, Step 1 and the enumeration give an inverse
$\mathcal I_{a,l}$ associated with $(i,Q)$ such that
\begin{align*}
 \mathcal I_{a,l}(q)=u,\qquad
 p_a(u)>0,\qquad
 \Phi^n\mathcal Z(a,u)\in\Gamma_i.
\end{align*}
Thus this inverse satisfies the center condition \eqref{eq:center-condition} and is retained.
Since $u\in\mathcal I_{a,l}(Q^\circ)$,
\begin{align*}
 \pi_X\mathcal Z(a,u)
 =f_{\theta\omega^+}^{j_*}(I_b(u))
 \in\Delta_{a,l}.
\end{align*}
Consequently,
\begin{align*}
 G_{n,a}\setminus\bigcup_{l:\,\mathrm{retained}}\Delta_{a,l}
 \subset
 \bigcup_{l:\,\mathrm{all}}
 f_{\theta\omega^+}^{j_*}
 \bigl(I_b(\mathcal I_{a,l}(\partial Q_{a,l}))\bigr),
\end{align*}
where the union on the right uses all originally enumerated inverses.
Since the boundary $\partial Q_{a,l}$ has zero volume, the $C^1$
parametrizations and the area formula give
\begin{align*}
 m_{\Delta_a}\!\left(
 f_{\theta\omega^+}^{j_*}
 \bigl(I_b(\mathcal I_{a,l}(\partial Q_{a,l}))\bigr)
 \right)=0.
\end{align*}
The union is countable, so the retained pieces cover $G_{n,a}$
modulo $m_{\Delta_a}$. For each fixed $i$, distinct grid interiors are disjoint, and
distinct inverse branches over the same cube have disjoint images.
Hence
\begin{align*}
 \sum_{\substack{l:\,\mathrm{retained}\\
                 \text{associated with }\mathbf K_i}}
 \mathbf1_{\Delta_{a,l}}\le1.
\end{align*}
Summing over $1\le i\le L_\Gamma$ yields
\begin{align}\label{eq:curved-branch-overlap}
 \mathbf1_{G_{n,a}}
 \le\sum_{l:\,\mathrm{retained}}\mathbf1_{\Delta_{a,l}}
 \le L_\Gamma
 \quad\text{modulo }m_{\Delta_a}.
\end{align}

By disintegration, for $\Prob^+$-almost every $\eta$, the preceding
construction holds for $\beta_{0,\eta}$-almost every $a$,
simultaneously for all $n\ge n_0$.
We restrict to such futures for which
\eqref{eq:returned-state-kernel} and \eqref{eq:Vs} also hold.
Let $a_*$ be the constant in \eqref{eq:uniform-latent-return-mass} and put
\begin{align*}
 M_{a,l}=\int_{\Delta_{a,l}}q_a\,\dd m_{\Delta_a},
 \qquad
 V_{a,l}=m_{\Delta_a}(\Delta_{a,l}),
 \qquad
 \epsilon_*=\frac{a_*}{2L_\Gamma V_s}
\end{align*}
where $V_s$ is from \eqref{eq:Vs}. 
Each piece is nonempty and open in $\Delta_a$, so $0<V_{a,l}<\infty$. At this stage $M_{a,l}$ may be zero.

We will retain precisely the pieces satisfying
$M_{a,l}\ge\epsilon_*V_{a,l}$. We first estimate the total mass
and the discarded mass using the covering family from Step 2.
By \eqref{eq:returned-points}, \eqref{eq:kappa0eta},
\eqref{eq:q_a} and the lower bound in
\eqref{eq:curved-branch-overlap},
\begin{align}\label{eq:covering-source-mass}
 \frac{\kappa_{n,\eta}(1)}{L_\Gamma}
 =\frac1{L_\Gamma}\int\int_{G_{n,a}}
 q_a\,\dd m_{\Delta_a}\,\beta_{0,\eta}(\dd a)\le\frac1{L_\Gamma}\int\sum_l M_{a,l}\,
 \beta_{0,\eta}(\dd a).
\end{align}
The upper bound in \eqref{eq:curved-branch-overlap} gives
$\sum_l V_{a,l}\le L_\Gamma m_{\Delta_a}(\Delta_a)$.
Together with \eqref{eq:Vs} and the choice of $\epsilon_*$,
this yields
\begin{align}\label{eq:discarded-source-mass}
 \frac1{L_\Gamma}\int
 \sum_{l:\,M_{a,l}<\epsilon_*V_{a,l}}
 M_{a,l}\,\beta_{0,\eta}(\dd a)
 \le\frac{\epsilon_*}{L_\Gamma}
 \int\sum_l V_{a,l}\,\beta_{0,\eta}(\dd a)
 \le\epsilon_*V_s
 =\frac{a_*}{2L_\Gamma}.
\end{align}
Discard the pieces with $M_{a,l}<\epsilon_*V_{a,l}$ and
reindex the remaining pieces in their original order.
The selection is Borel because the masses and volumes are Borel.
The retained pieces preserve the geometric properties established
in Step 2 and satisfy $M_{a,l}\ge\epsilon_*V_{a,l}>0$.
From now on, $l$ ranges only over this retained family.
Define
\begin{align*}
 \sigma_{n,\eta}
 =\frac1{L_\Gamma}\int\sum_l
 q_a\,m_{\Delta_{a,l}}\,\beta_{0,\eta}(\dd a).
\end{align*}
The upper overlap bound in \eqref{eq:curved-branch-overlap}
remains valid after deleting pieces. Hence, by \eqref{eq:q_a}
and \eqref{eq:kappa0eta},
\begin{align*}
 \sigma_{n,\eta}
 =\int
 \left(\frac1{L_\Gamma}\sum_l\mathbf1_{\Delta_{a,l}}\right)
 q_a\,m_{\Delta_a}\,\beta_{0,\eta}(\dd a)\le\int q_a\,m_{\Delta_a}\,\beta_{0,\eta}(\dd a)
 =(\pi_X\circ\mathcal Z)_*\kappa_{0,\eta}.
\end{align*}
Subtracting the discarded mass bounded in
\eqref{eq:discarded-source-mass} from the original covering mass
in \eqref{eq:covering-source-mass} gives
\begin{align*}
 \sigma_{n,\eta}(X)=\frac{1}{L_{\Gamma}} \int \sum_{l:\,{ \rm  before \, selection}} M_{a, l} \beta_{0, \eta}(d a)-\frac{1}{L_{\Gamma}} \int \sum_{l: M_{a, l}<\epsilon_* V_{a, l}} M_{a, l} \beta_{0, \eta}(d a)
 \ge\frac{\kappa_{n,\eta}(1)}{L_\Gamma}
      -\frac{a_*}{2L_\Gamma}.
\end{align*}
Thus $\kappa_{n,\eta}(1)\ge a_*$ implies
\eqref{eq:retained-branch-mass}, proving item (2).

\emph{Step 4: proof of item (3).}
Fix a retained piece and write $F=f_{\theta^{j_*+1}\omega^+}^{\,n}$. Since $F|_{\Delta_{a,l}}$ is a diffeomorphism onto $D_{a,l}$, the area formula gives
\begin{align*}
 F_*(q_a\,m_{\Delta_{a,l}})
 =\left(
 \frac{q_a}{\Jac_{\Delta_a}F}
 \circ(F|_{\Delta_{a,l}})^{-1}
 \right)m_{D_{a,l}}.
\end{align*}
By \eqref{eq:fixed-terminal-projection-bilip},
\begin{align*}
 \operatorname{diam}_X D_{a,l}
 \le \mathrm k_\Gamma^{-1}\operatorname{diam}Q_{a,l}
 =\mathrm k_\Gamma^{-1}\sqrt{k}s.
\end{align*}
The distortion estimate \eqref{eq:bounded-distortion-main} therefore gives a deterministic $R_\Gamma<\infty$, independent of $n,a,l$, such that
\begin{align*}
 \Jac_{\Delta_a}F(y')
 \le R_\Gamma\Jac_{\Delta_a}F(y),
 \qquad y,y'\in\Delta_{a,l}.
\end{align*}
Integrating in $y'$ yields, for every $y\in\Delta_{a,l}$,
\begin{align*}
 m_{D_{a,l}}(D_{a,l})
 =\int_{\Delta_{a,l}}\Jac_{\Delta_a}F(y')\,
   m_{\Delta_a}(\dd y')\le R_\Gamma\Jac_{\Delta_a}F(y)V_{a,l}.
\end{align*}

The projection $\mathbf K_i$ maps $D_{a,l}$ diffeomorphically onto $Q_{a,l}^\circ$ and has operator norm one. Applying the area formula to this projection gives
\begin{align*}
 s^k={\rm vol}_{\mathbb R^k}(Q_{a,l}^\circ)
 =\int_{D_{a,l}}\Jac_{D_{a,l}}\mathbf K_i\,\dd m_{D_{a,l}}
 \le m_{D_{a,l}}(D_{a,l}).
\end{align*}
Using the source density bound $q_a\le c_s^{-k}C_s$ from \eqref{eq:q_a} and the selection $M_{a,l}\ge\epsilon_*V_{a,l}$, we obtain, for $m_{\Delta_a}$-almost every $y\in\Delta_{a,l}$,
\begin{align*}
 \frac{q_a(y)}{M_{a,l}\Jac_{\Delta_a}F(y)}
 \le
 \frac{c_s^{-k}C_sR_\Gamma V_{a,l}}
      {M_{a,l}m_{D_{a,l}}(D_{a,l})}\le
 \frac{c_s^{-k}C_sR_\Gamma}
      {\epsilon_*s^k}
 =:C_\Gamma^{\rm out}.
\end{align*}
Substituting this estimate into the density formula proves
\begin{align*}
 F_*(q_a\,m_{\Delta_{a,l}})
 \le C_\Gamma^{\rm out}M_{a,l}\,m_{D_{a,l}},
\end{align*}
as required.
\end{proof}

We are now ready to prove
Proposition~\ref{prop:source-unstable-component}. Note that 
projecting the transported measures onto the local unstable pieces
need not preserve their domination by $(f_\eta^n)_*\rho$.
We therefore take limits on a compact space of labelled local
unstable pieces while retaining the unprojected measures.

\begin{proof}[Proof of Proposition~\ref{prop:source-unstable-component}]
Restrict $\Omega_{\rm src}$ from Lemma~\ref{lem:returns-uniform-mass} to the common conull set on which the pullback convergence in Proposition~\ref{prop:correspondence-Markov-measures} holds and the conclusions of Lemma~\ref{lem:curved-source-branch-transport} apply at $\eta=\mathfrak p^+\theta^{-n}\bar\omega$ for every $n\ge n_0$. This restriction preserves its positive probability. For $\bar\omega\in\Omega_{\rm src}$, consider only the selected times (from \Cref{lem:returns-uniform-mass}) $n_j(\bar\omega)\ge n_0$ and put
\begin{align*}
 \eta_j=\mathfrak p^+\theta^{-n_j(\bar\omega)}\bar\omega.
\end{align*}

\emph{Step 1: transported measures and domination.}
All branch data below are taken from Lemma~\ref{lem:curved-source-branch-transport} at time $n=n_j(\bar\omega)$, and all sums are over its retained branches. For each such branch, define the probability measure
\begin{align*}
 \sigma_{\bar\omega,j,a,l}
 =\frac{1}{M_{a,l}}
 (f_{\eta_j}^{\,n_j(\bar\omega)})_*
 \bigl(q_a\,m_{\Delta_{a,l}}\bigr).
\end{align*}
It is supported on $D_{a,l}$, whose projection index, coordinate cube and selected center are denoted by $(i_{a,l},Q_{a,l},z_{a,l})$.
By \eqref{eq:source-label-disintegration}, $\theta^{j_*+1}\omega^+=\eta_j$ for $\beta_{0,\eta_j}$-almost every $a$. Thus the same map $f_{\eta_j}^{\,n_j(\bar\omega)}$ transports every branch in the following integral:
\begin{align*}
 \zeta_{\bar\omega,j}
 :=(f_{\eta_j}^{\,n_j(\bar\omega)})_*
       \sigma_{n_j(\bar\omega),\eta_j}
 =\frac1{L_\Gamma}\int\sum_l
 M_{a,l}\sigma_{\bar\omega,j,a,l}\,\beta_{0,\eta_j}(\dd a).
\end{align*}
Since $\eta_j=\mathfrak p^+\theta^{-n_j(\bar\omega)}\bar\omega$, we have $f_{\eta_j}^{\,n_j(\bar\omega)}
=f_{\theta^{-n_j(\bar\omega)}\bar\omega}^{\,n_j(\bar\omega)}$. 
Consequently, \eqref{eq:uniform-latent-return-mass}, \eqref{eq:retained-branch-mass} and \eqref{eq:returned-state-kernel} give
\begin{align}\label{eq:finite-noise-transport-order}
 \frac{a_*}{2L_\Gamma}\le\zeta_{\bar\omega,j}(X)\le1,
 \qquad
 \zeta_{\bar\omega,j}
 \le(f_{\theta^{-n_j(\bar\omega)}\bar\omega}^{\,n_j(\bar\omega)})_*\rho.
\end{align}

\emph{Step 2: a compact parameter space for local unstable manifolds.}
Using the compact sets $\Gamma_i$, projections $\mathbf K_i$ and finite grid $\mathbb G$ from  Lemma~\ref{lem:curved-source-branch-transport} in \eqref{eq:mathbbG}, define
\begin{align*}
 \mathcal J_\Gamma
 =\left\{(i,Q):1\le i\le L_\Gamma,\ Q\in\mathbb G,\
 Q\cap\mathbf K_i(\pi_X\Gamma_i)\ne\varnothing\right\}.
\end{align*}
For each $(i,Q)\in\mathcal J_\Gamma$, put
\begin{align*}
 \Gamma_{i,Q}
 =\{z\in\Gamma_i:\mathbf K_i(\pi_Xz)\in\overline Q\},
\end{align*}
which is compact. For $z\in\Gamma_{i,Q}$, let $\Psi_{i,Q}(z,\cdot)$ be the inverse of $\mathbf K_i$ restricted to the local unstable graph
\begin{align*}
 \{\pi_Xz+e+h_z(e):e\in B_z^u(0,R)\},
\end{align*}
evaluated on $\overline Q$, whose existence and uniqueness follow from \eqref{eq:fixed-terminal-projection-bilip} and \eqref{eq:graphsonQ*}. In particular,
\begin{align*}
 \mathbf K_i\Psi_{i,Q}(z,q)=q,\qquad q\in\overline Q.
\end{align*}
The local unstable parametrizations and frames vary continuously on $\Gamma$ in the fixed-coordinate $C^1$ topology by Lemma~\ref{lem:compact-lusin-blocks}. Moreover, \eqref{eq:fixed-terminal-projection-bilip} gives
\begin{align}\label{eq:unstable-derivative}
 \|\Psi_{i,Q}(z,q)-\Psi_{i,Q}(z,q')\|_X\le\mathrm k_\Gamma^{-1}|q-q'|, \quad \text{ and }
 \|D_q\Psi_{i,Q}(z,q)\|\le\mathrm k_\Gamma^{-1}.
\end{align}
The inverse-map calculation used in deriving \eqref{eq:inclination} therefore shows that
$z\mapsto\Psi_{i,Q}(z,\cdot)$ is continuous into $C^1(\overline Q;X)$.

Equip $\mathcal J_\Gamma$ with the discrete topology and define the compact metrizable spaces
\begin{align*}
 \mathcal Y_\Gamma
 =\bigsqcup_{(i,Q)\in\mathcal J_\Gamma}\Gamma_{i,Q},\quad \text{ and }
 \mathcal Z_\Gamma
 =\bigsqcup_{(i,Q)\in\mathcal J_\Gamma}
   (\Gamma_{i,Q}\times\overline Q),
\end{align*}
where the disjoint unions retain $(i,Q)$ as part of each point. The projection
$\operatorname{proj}_{\mathcal Y_{\Gamma}}(i,Q,z,q)=(i,Q,z)$ and the evaluation maps on $\mathcal Z_\Gamma$, 
\begin{align}\label{eq:evaluation-map}
 e_\Gamma(i,Q,z,q)=\Psi_{i,Q}(z,q),\quad \text{ and }
 \widehat e_\Gamma(i,Q,z,q)
 =\bigl(\pi_\Omega z,\Psi_{i,Q}(z,q)\bigr)
\end{align}
are continuous; the second map takes values in $Y_*$, and $e_\Gamma=\pi_X\widehat e_\Gamma$. Here $(i,Q,z)\in\mathcal Y_\Gamma$ labels a local unstable piece
parametrized over $\overline Q$ using $\mathbf K_i$, while
$(i,Q,z,q)\in\mathcal Z_\Gamma$ also records the coordinate $q$
of a point on that piece.
These spaces allow us to retain both the local unstable labels
and the coordinate distributions of the transported mass
when passing to weak limits.

Since $\mathbf K_iD_q\Psi_{i,Q}=\operatorname{Id}_{\mathbb R^k}$, the area elements
\begin{align}\label{eq:true-plaque-J-bounds}
 J_{i,Q}(z,q)
 :=\sqrt{\det\bigl(D_q\Psi_{i,Q}(z,q)^*D_q\Psi_{i,Q}(z,q)\bigr)}
\end{align}
are continuous and, by \eqref{eq:unstable-derivative}, satisfy
\begin{align*}
 0<J_\Gamma^-\le J_{i,Q}(z,q)\le J_\Gamma^+<\infty
\end{align*}
for deterministic constants $J_\Gamma^-,J_\Gamma^+$.
Define a finite measure $\mathbb A_{\bar\omega,j}$ on $\mathcal Z_\Gamma$ by
\begin{align}\label{eq:Aomegaj}
 \int_{\mathcal Z_\Gamma}H\,\dd\mathbb A_{\bar\omega,j}
 =\frac1{L_\Gamma}\int\sum_l M_{a,l}
 \int_{D_{a,l}}
 H\bigl(i_{a,l},Q_{a,l},z_{a,l},\mathbf K_{i_{a,l}}y\bigr)
 \,\sigma_{\bar\omega,j,a,l}(\dd y)\,\beta_{0,\eta_j}(\dd a)
\end{align}
for nonnegative Borel $H$. The branch measurability from Lemma~\ref{lem:curved-source-branch-transport} makes $\bar\omega\mapsto\mathbb A_{\bar\omega,j}$ a Borel measure kernel. Its total mass is $\zeta_{\bar\omega,j}(X)$, and its marginal on $\mathcal Y_\Gamma$ is
\begin{align*}
  \mathbb A_{\bar\omega,j}^{\mathcal Y_\Gamma}
 :=(\operatorname{proj}_{\mathcal Y_\Gamma})_*\mathbb A_{\bar\omega,j}=\frac1{L_\Gamma}\int\sum_l M_{a,l}
 \delta_{(i_{a,l},Q_{a,l},z_{a,l})}\,\beta_{0,\eta_j}(\dd a).
\end{align*}
By item (3) of Lemma~\ref{lem:curved-source-branch-transport},
$\sigma_{\bar\omega,j,a,l}\le C_\Gamma^{\rm out}m_{D_{a,l}}$.
The inverse of $\mathbf K_{i_{a,l}}|_{D_{a,l}}$ has derivative norm at most $\mathrm k_\Gamma^{-1}$ by \eqref{eq:fixed-terminal-projection-bilip}. The area formula therefore gives
\begin{align*}
 (\mathbf K_{i_{a,l}})_*\sigma_{\bar\omega,j,a,l}
 \le C_0\,{\rm vol}|_{\overline Q_{a,l}},
 \qquad C_0:=C_\Gamma^{\rm out}\mathrm k_\Gamma^{-k}.
\end{align*}
Hence, for every nonnegative Borel $H$ on $\mathcal Z_\Gamma$,
\begin{align*}
 \int H\,\dd\mathbb A_{\bar\omega,j}
 &\le\frac{C_0}{L_\Gamma}\int\sum_l M_{a,l}
 \int_{\overline Q_{a,l}}
 H(i_{a,l},Q_{a,l},z_{a,l},q)\,\dd q\,
 \beta_{0,\eta_j}(\dd a)\\
 &=C_0\int_{\mathcal Y_\Gamma}
 \left(\int_{\overline Q}H(i,Q,z,q)\,\dd q\right)
 \mathbb A_{\bar\omega,j}^{\mathcal Y_\Gamma}(\dd(i,Q,z)).
\end{align*}
Equivalently,
\begin{align}\label{eq:bundle-domination}
 \mathbb A_{\bar\omega,j}
 \le C_0\sum_{(i,Q)\in\mathcal J_\Gamma}
 \left(
 \mathbb A_{\bar\omega,j}^{\mathcal Y_\Gamma}|_{\{(i,Q)\}\times\Gamma_{i,Q}}
 \otimes{\rm vol}|_{\overline Q}
 \right).
\end{align}

For $y\in D_{a,l}$, put $q=\mathbf K_{i_{a,l}}y$.
The fixed-coordinate inclination estimate \eqref{eq:inclination} compares $y$ with the point of the local unstable manifold having the same coordinate $q$. It gives
\begin{align*}
 \|y-\Psi_{i_{a,l},Q_{a,l}}(z_{a,l},\mathbf K_{i_{a,l}}y)\|_X
 \le C_\Gamma e^{-\chi_\Gamma n_j(\bar\omega)}.
\end{align*}
Thus, for every bounded Lipschitz function $\phi:X\to\mathbb R$,
\begin{align}\label{eq:finite-noise-projection-error}
 \left|
 \int_X\phi\,\dd\zeta_{\bar\omega,j}
 -\int_{\mathcal Z_\Gamma}\phi\circ e_\Gamma\,\dd\mathbb A_{\bar\omega,j}
 \right|
 \le C_\Gamma\operatorname{Lip}(\phi)
 e^{-\chi_\Gamma n_j(\bar\omega)},
\end{align}
where we used $\zeta_{\bar\omega,j}(X)\le1$.
Each $z_{a,l}$ is a returned center with remaining source future $\eta_j$. The support identity in \eqref{eq:source-label-disintegration} and the base-coordinate estimate \eqref{eq:latent-base-convergence} therefore imply
\begin{align}\label{eq:extraction-base-match}
 \mathbb A_{\bar\omega,j}^{\mathcal Y_\Gamma}
 \left\{(i,Q,z):
 d_\Omega(\pi_\Omega z,\bar\omega)>
 \varepsilon_{n_j(\bar\omega)}\right\}=0,
 \qquad \varepsilon_n\longrightarrow0.
\end{align}

\emph{Step 3: a measurable weak limit and preserved domination.}
Extend $\bar\omega\mapsto\mathbb A_{\bar\omega,j}$ by zero outside $\Omega_{\rm src}$, and also assign it the value zero at the omitted indices with $n_j(\bar\omega)<n_0$. These finitely many indices do not affect its subsequential limits. Let $\mathcal M_{\le1}(\mathcal Z_\Gamma)$ be the space of nonnegative finite Borel measures on $\mathcal Z_\Gamma$ with total mass at most one, equipped with weak convergence against continuous functions. Since $\mathcal Z_\Gamma$ is compact metrizable, this measure space is compact metrizable. Fix a metric $d_{\rm w}$ inducing its weak topology. For each $\bar\omega$, the set of subsequential limits
\begin{align*}
 \mathscr A(\bar\omega)
 =\bigcap_{m\ge1}
 \overline{\{\mathbb A_{\bar\omega,j}:j\ge m\}}
\end{align*}
is nonempty and compact in $\mathcal M_{\le1}(\mathcal Z_\Gamma)$.
For every fixed $\lambda\in\mathcal M_{\le1}(\mathcal Z_\Gamma)$, compactness gives
\begin{align*}
 \operatorname{dist}_{d_{\rm w}}(\lambda,\mathscr A(\bar\omega))
 =\sup_{m\ge1}\inf_{j\ge m}
 d_{\rm w}(\lambda,\mathbb A_{\bar\omega,j}).
\end{align*}
The right-hand side is Borel in $\bar\omega$. Testing $\lambda$ in a countable dense subset of this measure space proves that $\mathscr A$ is a measurable compact-valued multifunction. Hence, the Kuratowski--Ryll-Nardzewski  selection theorem supplies a Borel selection
$\mathbb A_{\bar\omega}\in\mathscr A(\bar\omega)$.

Fix $\bar\omega\in\Omega_{\rm src}$ and pass to a subsequence along which
$\mathbb A_{\bar\omega,j}$ converges weakly to $\mathbb A_{\bar\omega}$.
All limits in this step are taken along this subsequence.
By \eqref{eq:finite-noise-transport-order} and continuity of total mass,
\begin{align}\label{eq:Aomega-lower-bound}
 \mathbb A_{\bar\omega}(\mathcal Z_\Gamma)
 \ge\frac{a_*}{2L_\Gamma}.
\end{align}
Set $\mathbb A_{\bar\omega}^{ \mathcal Y_\Gamma}=(\operatorname{proj}_{\mathcal Y_\Gamma})_*\mathbb A_{\bar\omega}$.
The continuity of $\operatorname{proj}_{\mathcal Y_\Gamma}$ gives
$\mathbb A_{\bar\omega,j}^{\mathcal Y_\Gamma}\Rightarrow\mathbb A_{\bar\omega}^{ \mathcal Y_\Gamma}$.
Using \eqref{eq:extraction-base-match},
\begin{align*}
 \int_{\mathcal Y_\Gamma}
 d_\Omega(\pi_\Omega z,\bar\omega)\,
 \mathbb A_{\bar\omega}^{ \mathcal Y_\Gamma}(\dd(i,Q,z))
 =\lim_j\int_{\mathcal Y_\Gamma}
 d_\Omega(\pi_\Omega z,\bar\omega)\,
 \mathbb A_{\bar\omega,j}^{\mathcal Y_\Gamma}(\dd(i,Q,z))\le\lim_j\varepsilon_{n_j(\bar\omega)}=0.
\end{align*}
Consequently,
\begin{align}\label{eq:limit-base-support}
 \mathbb A_{\bar\omega}
 \{(i,Q,z,q):\pi_\Omega z\ne\bar\omega\}=0.
\end{align}

The coordinate domination \eqref{eq:bundle-domination} also passes to the limit. Indeed, for continuous $H\ge0$ on $\mathcal Z_\Gamma$, the function
\begin{align*}
 (i,Q,z)\longmapsto
 \int_{\overline Q}H(i,Q,z,q)\,\dd q
\end{align*}
is continuous on $\mathcal Y_\Gamma$. Therefore
\begin{align*}
 \int H\,\dd\mathbb A_{\bar\omega}
 &\le C_0\int_{\mathcal Y_\Gamma}
 \left(\int_{\overline Q}H(i,Q,z,q)\,\dd q\right)
 \mathbb A_{\bar\omega}^{ \mathcal Y_\Gamma}(\dd(i,Q,z)).
\end{align*}
The order of finite Radon measures is determined by these tests, giving
\begin{align}\label{eq:bundle-domination-limit}
 \mathbb A_{\bar\omega}
 \le C_0\sum_{(i,Q)\in\mathcal J_\Gamma}
 \left(
 \mathbb A_{\bar\omega}^{ \mathcal Y_\Gamma}|_{\{(i,Q)\}\times\Gamma_{i,Q}}
 \otimes{\rm vol}|_{\overline Q}
 \right).
\end{align}

For a nonnegative bounded Lipschitz function $\phi$ on $X$, continuity of $e_\Gamma$, \eqref{eq:finite-noise-projection-error}, \eqref{eq:finite-noise-transport-order} and Proposition~\ref{prop:correspondence-Markov-measures} yield
\begin{align*}
 \int_X\phi\,\dd(e_\Gamma)_*\mathbb A_{\bar\omega}
 =\lim_j\int_X\phi\,\dd\zeta_{\bar\omega,j}\le\lim_j\int_X\phi\,\dd
 (f_{\theta^{-n_j(\bar\omega)}\bar\omega}^{\,n_j(\bar\omega)})_*\rho=\int_X\phi\,\dd\mu_{\bar\omega},
\end{align*}
therefore giving 
\begin{align}\label{eq:finite-noise-cluster-order}
 (e_\Gamma)_*\mathbb A_{\bar\omega}\le\mu_{\bar\omega}.
\end{align}

\emph{Step 4: absolutely continuous conditionals on the unstable stack.}
Recall that $\mathcal S\subset Y_*$ is the unstable stack from
Proposition~\ref{prop:subordinate-partitions}, and $\mathscr P$
partitions $\mathcal S$ into local unstable manifold pieces.
For each center $z\in\Gamma\subset\mathcal S$, the evaluation map $\widehat e_\Gamma$ defined in \eqref{eq:evaluation-map} 
retains the noise coordinate of $z$ and selects a point on its
local unstable manifold. By \eqref{eq:unstable-in-atoms} and
\eqref{eq:uniform-plaque-margin}, the entire piece parametrized
by $\overline Q$ lies in $\mathscr P(z)$. Hence
\begin{align*}
 \widehat e_\Gamma(i,Q,z,q)\in\mathscr P(z)\subset\mathcal S\subset Y_*,
\end{align*}
and the definition of the quotient map gives
\begin{align}\label{eq:labelled-unstable-quotient}
 \mathcal Q_{\mathscr P}\bigl(\widehat e_\Gamma(i,Q,z,q)\bigr)
 =\mathcal Q_{\mathscr P}(z).
\end{align}
Define
\begin{align*}
 \mathbb A=\int_{\Omega_{\rm src}}\mathbb A_{\bar\omega}\,\Prob(\dd\bar\omega),
 \qquad
 \nu=(\widehat e_\Gamma)_*\mathbb A.
\end{align*}
Note that the measures $\mathbb A_{\bar\omega,j}$ in \eqref{eq:Aomegaj} record mass together with the noise coordinates $\pi_\Omega z_{a,l}$, which converge uniformly to $\bar\omega$ by \eqref{eq:extraction-base-match}.
By \eqref{eq:limit-base-support}, the limit
$\mathbb A_{\bar\omega}$ is concentrated on labels with
noise coordinate $\bar\omega$, and integrating these kernels
therefore retains the noise coordinate. 
Since $\widehat e_\Gamma(\mathcal Z_\Gamma)\subset\mathcal S$,
we have $\nu(Y_*\setminus\mathcal S)=0$.
For a Borel set $B\subset Y$, write
$B_{\bar\omega}=\{x:(\bar\omega,x)\in B\}$. Then by \eqref{eq:evaluation-map},  \eqref{eq:limit-base-support} and \eqref{eq:finite-noise-cluster-order},
\begin{align}\label{eq:nu-submeasure}
\begin{split}
  \nu(B)=\int_{\Omega_{\rm src}}
  (\widehat e_\Gamma)_*\mathbb A_{\bar\omega}(B)\,\Prob(\dd\bar\omega)&=\int_{\Omega_{\rm src}}
  (e_\Gamma)_*\mathbb A_{\bar\omega}(B_{\bar\omega})\,\Prob(\dd\bar\omega)\\
  &\le\int_\Omega\mu_{\bar\omega}(B_{\bar\omega})\,\Prob(\dd\bar\omega)=\mu(B).
\end{split}
\end{align}
Moreover, by \eqref{eq:Aomega-lower-bound}, 
\begin{align*}
 \nu(Y_*)=\mathbb A(\mathcal Z_\Gamma)
 \ge\frac{a_*}{2L_\Gamma}\Prob(\Omega_{\rm src})>0.
\end{align*}

We next identify the conditional measures of $\nu$ on $\mathscr P$. 
Let $\mathbb A^{\mathcal Y_{\Gamma}}=(\operatorname{proj}_{\mathcal Y_{\Gamma}})_*\mathbb A$.
Integrating \eqref{eq:bundle-domination-limit} in $\bar\omega$ and applying the Radon--Nikodym theorem gives a Borel function $r$ such that, on each component $\Gamma_{i,Q}\times\overline Q$,
\begin{align*}
 \mathbb A(\dd y,\dd q)
 =r(y,q)\,\mathbb A^{\mathcal Y_{\Gamma}}(\dd y)\,\dd q,
 \qquad 0\le r(y,q)\le C_0,
 \qquad y=(i,Q,z).
\end{align*}
For every Borel $B\subset\mathcal Y_\Gamma$, the marginal identity gives
\begin{align*}
 \mathbb A^{\mathcal Y_{\Gamma}}(B)
 =\mathbb A(\operatorname{proj}_{\mathcal Y_{\Gamma}}^{-1}B)
 =\int_B\left(\int_{\overline Q}r(y,q)\,\dd q\right)\mathbb A^{\mathcal Y_{\Gamma}}(\dd y).
\end{align*}
Hence by uniqueness of the Radon--Nikodym density, 
\begin{align}\label{eq:labelled-density-normalization}
 \int_{\overline Q}r(y,q)\,\dd q=1
 \qquad\text{for }\mathbb A^{\mathcal Y_{\Gamma}}\text{-almost every }y=(i,Q,z).
\end{align}
Disintegrate $\mathbb A^{\mathcal Y_\Gamma}$ over the map
$(i,Q,z)\mapsto\mathcal Q_{\mathscr P}(z)$, and denote its conditional
probabilities by $\mathbb A^{\mathcal Y_\Gamma}_s$,
$s\in\mathcal S/\mathscr P$.
By \eqref{eq:labelled-unstable-quotient} and
\eqref{eq:labelled-density-normalization}, its quotient measure satisfies
\begin{align*}
 \bigl[(i,Q,z)\mapsto\mathcal Q_{\mathscr P}(z)\bigr]_*
 \mathbb A^{\mathcal Y_\Gamma}
 =(\mathcal Q_{\mathscr P})_*\nu.
\end{align*}
For $(\mathcal Q_{\mathscr P})_*\nu$-almost every $s$, define
\begin{align*}
 \nu_s
 =\int_{\mathcal Y_\Gamma}
 \bigl[\widehat e_\Gamma(y,\cdot)\bigr]_*
 \bigl(r(y,q)\,\dd q\bigr)\,\mathbb A^{\mathcal Y_{\Gamma}}_s(\dd y).
\end{align*}
These are probability measures on $Y_*$ by \eqref{eq:labelled-density-normalization}.
Equation~\eqref{eq:labelled-unstable-quotient} implies that $\nu_s$ is supported on $\mathcal Q_{\mathscr P}^{-1}\{s\}$, and
\begin{align*}
 \nu(B)=\int_{\mathcal S/\mathscr P}\nu_s(B)\,((\mathcal Q_{\mathscr P})_*\nu)(\dd s)
\end{align*}
for every Borel $B\subset Y_*$. Thus $\nu_s$ are the conditional probabilities of $\nu$ on $\mathscr P$.

Since $\nu\le\mu$ by \eqref{eq:nu-submeasure}, we have $(\mathcal Q_{\mathscr P})_*\nu\le (\mathcal Q_{\mathscr P})_*\mu= \bar\mu_\mathscr P$ as in \eqref{eq:quotient}, so the geometric volume identity \eqref{eq:leaf-volume-kernel} holds for $(\mathcal Q_{\mathscr P})_*\nu$-almost every $s$.
For each such $s$, the area formula, \eqref{eq:true-plaque-J-bounds} and \eqref{eq:labelled-unstable-quotient} give
\begin{align*}
 \nu_s(B)
 =\int_{\mathcal Y_\Gamma}\int_{\overline Q}
 \mathbf1_B(\widehat e_\Gamma(y,q))r(y,q)\,\dd q\,
 \mathbb A^{\mathcal Y_{\Gamma}}_s(\dd y)&\le\frac{C_0}{J_\Gamma^-}
 \int_{\mathcal Y_\Gamma}
 \nu_s^\mathscr P\bigl(B\cap\widehat e_\Gamma(\{y\}\times\overline Q)\bigr)\,
 \mathbb A^{\mathcal Y_{\Gamma}}_s(\dd y)\\
 &\le\frac{C_0}{J_\Gamma^-}\nu_s^\mathscr P(B).
\end{align*}
Therefore $\nu_s\ll \nu_s^\mathscr P$ for $(\mathcal Q_{\mathscr P})_*\nu$-almost every $s$, which finishes the proof of Proposition~\ref{prop:source-unstable-component}. 
\end{proof}

\subsection{Ergodic upgrade and proof of Theorem~\ref{thm:noise-induced-volume-transport}}

The preceding construction gives an absolutely continuous component on a local unstable stack. We now propagate this component along the dynamics and use ergodicity to recover the whole stationary measure, thereby completing the proof  of Theorem~\ref{thm:noise-induced-volume-transport}.  Recall the subordinate partition $\widetilde{\mathscr P}$ from Proposition~\ref{prop:subordinate-partitions}. All conditional measures and leaf volumes are taken on the common Borel realizations of Proposition~\ref{prop:subordinate-partitions}.

\begin{proof}[Proof of Theorem~\ref{thm:noise-induced-volume-transport}]
It suffices to show the SRB property of the Markov sample measures $\mu_{\omega}$ in the sense of \Cref{def:SRB}. The entropy formula then follows directly from  \cite[Theorem~A]{LuoZhao2024}. 

\emph{Step 1: a common reference measure on unstable atoms.}
We first pass absolute continuity from $\mathscr P$ to
$\widetilde{\mathscr P}$ by the standard disintegration argument
used in the proof of \cite[Lemma~5.1]{LuoZhao2024}.
Since $\nu\le\mu$ and $\mu\left(Y_* \backslash \mathcal{S}_*\right)=0$ by Proposition~\ref{prop:subordinate-partitions}, we have 
\begin{align*}
  0=\nu\left(Y_* \backslash \mathcal{S}_*\right)=\int_{\mathcal{S} / \mathscr{P}} \nu_s\left(Y_* \backslash \mathcal{S}_*\right)\left(\left(\mathcal{Q}_{\mathscr{P}}\right)_* \nu\right)(\dd s),
\end{align*}
showing that  $\nu_s(\mathcal Q_{\mathscr P}^{-1}\{s\}\cap\mathcal S_*)=1$ for $(\mathcal Q_{\mathscr P})_*\nu$-almost every $s$. 
For each such $s$, the $\widetilde{\mathscr P}$-atoms meeting
$\mathcal Q_{\mathscr P}^{-1}\{s\}\cap\mathcal S_*$
are contained in $\mathcal Q_{\mathscr P}^{-1}\{s\}$ and contain
disjoint nonempty relatively open subsets of this manifold.
By second countability, they form a countable family whose union
has full $\nu_s$-measure.
By transitivity and uniqueness of disintegration, the
$\widetilde{\mathscr P}$-conditionals are the normalized restrictions
\begin{align*}
 \frac{\nu_s|_D}{\nu_s(D)}
 \ll\operatorname{vol}^{u}|_D,
 \qquad D\subset\mathcal Q_{\mathscr P}^{-1}\{s\},\quad \nu_s(D)>0,
\end{align*}
where we used
$\nu_s\ll\operatorname{vol}^{u}|_{\mathcal Q_{\mathscr P}^{-1}\{s\}}$ from Proposition~\ref{prop:source-unstable-component}.
Thus $\nu$ has absolutely continuous
$\widetilde{\mathscr P}$-conditionals.

Use the volume kernel $\nu_s^{\widetilde{\mathscr P}}$ in \eqref{eq:leaf-volume-kernel} to define the finite measure 
\begin{align*}
 \mathbb M_{\widetilde{\mathscr P}}(B)=\int_{\widetilde{\mathcal S}/\widetilde{\mathscr P}}\frac{\nu_s^{\widetilde{\mathscr P}}(B)}{1+\nu_s^{\widetilde{\mathscr P}}(\mathcal Q_{\widetilde{\mathscr P}}^{-1}\{s\})}\,\bar\mu_{\widetilde{\mathscr P}}(\dd s), \quad B \in \mathcal{B}\left(Y_*\right). 
\end{align*}
As $\nu_s^{\widetilde{\mathscr{P}}}\left(\mathcal{Q}_{\widetilde{\mathscr{P}}}^{-1}(\mathbb{B})\right)=\mathbf{1}_{\mathbb{B}}(s)\nu_s^{\widetilde{\mathscr{P}}}\left(\mathcal{Q}_{\widetilde{\mathscr{P}}}^{-1}\{s\}\right)$ for any Borel $\mathbb B\subset \widetilde{\mathcal S}/\widetilde{\mathscr P}$,  and 
\begin{align*}
  \left(\mathcal{Q}_{\widetilde{\mathscr{P}}}\right)_* \mathbb{M}_{\widetilde{\mathscr{P}}}(\mathbb{B})=\mathbb{M}_{\widetilde{\mathscr{P}}}\left(\mathcal{Q}_{\widetilde{\mathscr{P}}}^{-1}(\mathbb{B})\right)= \int_{\mathbb{B}} \frac{\nu_s^{\widetilde{\mathscr{P}}}\left(\mathcal{Q}_{\widetilde{\mathscr{P}}}^{-1}\{s\}\right)}{1+\nu_s^{\widetilde{\mathscr{P}}}\left(\mathcal{Q}_{\widetilde{\mathscr{P}}}^{-1}\{s\}\right)} \bar{\mu}_{\widetilde{\mathscr{P}}}(\mathrm{d} s),
\end{align*}
we have $\left(\mathcal{Q}_{\widetilde{\mathscr{P}}}\right)_* \mathbb{M}_{\widetilde{\mathscr{P}}} \sim \bar{\mu}_{\widetilde{\mathscr{P}}}$, and its conditional on $\mathcal Q_{\widetilde{\mathscr P}}^{-1}\{s\}$ is $\nu_s^{\widetilde{\mathscr P}}/\nu_s^{\widetilde{\mathscr P}}(\mathcal Q_{\widetilde{\mathscr P}}^{-1}\{s\})$. Consequently, for every finite $\sigma\le\mu$, comparison of disintegrations gives
\begin{align}\label{eq:xi-AC-reference-equivalence}
 \sigma\text{ has absolutely continuous $\widetilde{\mathscr P}$-conditionals}
 \quad\Longleftrightarrow\quad \sigma\ll\mathbb M_{\widetilde{\mathscr P}}.
\end{align}

\emph{Step 2: preservation under forward iteration.}
Fix $j\ge1$. By invariance of the unstable manifolds and the injectivity assumptions in Assumption~\ref{ass:regular-markov-pesin}, $\Phi^j$ is injective and restricts to a local $C^1$ diffeomorphism between unstable manifolds. The area formula therefore preserves absolute continuity with respect to induced leaf volume.
More precisely, let $\widetilde\nu_s$ be the conditional probability of $\nu$ on $\mathcal Q_{\widetilde{\mathscr P}}^{-1}\{s\}$. Step 1 and the area formula give
\begin{align*}
 (\Phi^j)_*\widetilde\nu_s
 \ll\operatorname{vol}^{u}|_{\Phi^j(\mathcal Q_{\widetilde{\mathscr P}}^{-1}\{s\})}
 \qquad\text{for }(\mathcal Q_{\widetilde{\mathscr P}})_*\nu\text{-almost every }s.
\end{align*}
By injectivity, these pushforwards are the conditional probabilities of $\Phi_*^j\nu$ on the image partition, whose atoms are $\Phi^j(\mathcal Q_{\widetilde{\mathscr P}}^{-1}\{s\})$. This partition is again subordinate to unstable manifolds on its conull domain. Applying the common-refinement argument from the proof of \cite[Lemma~5.1]{LuoZhao2024}, as in Step 1, shows that $\Phi_*^j\nu$ also has absolutely continuous $\widetilde{\mathscr P}$-conditionals. Since $\Phi_*^j\nu\le\Phi_*^j\mu=\mu$,
\eqref{eq:xi-AC-reference-equivalence}, together with Step 1, gives
\begin{align*}
 \Phi_*^j\nu\ll\mathbb M_{\widetilde{\mathscr P}},
 \qquad j\ge0.
\end{align*} 

\emph{Step 3: ergodic averaging.}
Let $h=\dd\nu/\dd\mu$. Since $\nu\le\mu$, we have $0\le h\le1$. On $Y_*$ the natural extension $\Phi$ is invertible by \Cref{prop:sample-martingale}; invariance of $\mu$ thus gives
\begin{align*}
 \frac{\dd}{\dd\mu}\left(\frac1N\sum_{j=0}^{N-1}\Phi_*^j\nu\right)
 =\frac1N\sum_{j=0}^{N-1}h\circ\Phi^{-j}.
\end{align*}
Birkhoff's ergodic theorem applied to $\Phi^{-1}$ yields
\begin{align*}
 \frac1N\sum_{j=0}^{N-1}h\circ\Phi^{-j}
 \longrightarrow\int h\,\dd\mu=\nu(Y_*)>0
 \qquad\mu\text{-almost everywhere}.
\end{align*}
The averages lie in $[0,1]$, so dominated convergence gives
\begin{align*}
 \int_{Y_*}\left|\frac1N\sum_{j=0}^{N-1}h\circ\Phi^{-j}-\nu(Y_*)\right|\,\dd\mu
 \longrightarrow0.
\end{align*}
Equivalently, $N^{-1}\sum_{j=0}^{N-1}\Phi_*^j\nu$ converges to $\nu(Y_*)\mu$ in total variation. By Step 2, every average is absolutely continuous with respect to the same measure $\mathbb M_{\widetilde{\mathscr P}}$. Consequently, if $\mathbb M_{\widetilde{\mathscr P}}(B)=0$, then
\begin{align*}
  \nu(Y_*)\mu(B)=\lim_{N\to\infty}\frac1N\sum_{j=0}^{N-1}\Phi_*^j\nu(B)=0.
\end{align*}
Since $\nu(Y_*)>0$, we obtain $\mu\ll\mathbb M_{\widetilde{\mathscr P}}$. Equivalence~\eqref{eq:xi-AC-reference-equivalence}, applied with $\sigma=\mu$, proves that $\mu$ has absolutely continuous $\widetilde{\mathscr P}$-conditionals. Since $\widetilde{\mathscr P}$ is subordinate to unstable manifolds,
the assumed positive Lyapunov exponent implies that the sample family
$\{\mu_\omega\}$ is a random SRB family in the sense of \Cref{def:SRB}.
\end{proof}

\section{Navier--Stokes applications}
\label{sec:ns-applications}

We apply Theorem~\ref{thm:noise-induced-volume-transport} to the stochastic Navier--Stokes equations with two classes of degenerate forcing, on $L^2$ vorticity for Brownian forcing and on $L^2$ velocity for bounded block forcing, thereby completing the proof of \Cref{thm:main-application-NS}.

\subsection{Saturating finite-rank Brownian forcing}
Consider the 2D Navier--Stokes equation in vorticity form 
\begin{align}\label{eq:finite-rank-ns}
 \dd w+\bigl[\nu Aw+B(\mathcal Kw,w)\bigr]\dd t
 =F\,\dd t+\sum_{j=1}^d g_j\,\dd W_j(t),\qquad \nu>0,
\end{align}
imposed on the real mean-zero vorticity space $H=L^2_0(\T^2;\R)$, where $A=-\Delta$, $\mathcal K$ denotes the Biot--Savart operator, $B(u,v)=u\cdot\nabla v$, $F\in C^\infty(\T^2)\cap H$ is a fixed deterministic force, the $W_j$ are independent two-sided real Brownian motions, and $g_j\in C^\infty(\T^2)\cap H$.  Write $Qa=\sum_{j=1}^d a_jg_j$. We call the Brownian forcing
\emph{saturating} if there exists a finite symmetric set
$I\subset\mathbb Z^2\setminus\{0\}$ generating $\mathbb Z^2$
and containing two non-parallel vectors of different lengths
such that
\begin{align}\label{eq:brownian-hormander}
 \operatorname{span}\{\cos(k\cdot x),\sin(k\cdot x):k\in I\}
 \subset\operatorname{Ran}Q.
\end{align}
For instance, one may take
$I=\{\pm(1,0),\pm(1,1)\}$. By \cite[Corollary~4.5]{HM06} and \cite[Section~5.2]{GHHM18},
this condition implies the H\"ormander condition of
\cite[Assumption~D.2]{HM11} and approximate controllability
of \eqref{eq:finite-rank-ns}.

We realize the noise in the block form of Section~\ref{sec:settings-main}. Set
\begin{align*}
 \mathscr E&=\{\xi\in C([0,1];\R^d):\xi(0)=0\},\\
 \mathcal U&=\{h\in H^1([0,1];\R^d):h(0)=0\},
 \text{ with } \|h\|_{\mathcal U}=\|\dot h\|_{L^2(0,1)}.
\end{align*}
Equip $\mathscr E$ with the uniform norm and Wiener measure $\ell$, and let $\iota:\mathcal U\hookrightarrow\mathscr E$ be the inclusion. For a two-sided Brownian motion, the blocks $\omega_n(t)=W(n+t)-W(n)$, $0\le t\le1$, are independent with law $\ell$. Concatenation identifies the noise space with $(\Omega,\Prob)=(\mathscr E^{\mathbb Z},\ell^{\mathbb Z})$ and the time-one Wiener shift with the left shift $\theta$. We keep using the noise notation in \Cref{sec:settings-main}. 

For every $\xi\in\mathscr E$, the substitution $w=v+Q\xi$ defines a pathwise solution through the deterministic equation
\begin{align}\label{eq:brownian-pathwise-equation}
 \partial_t v+\nu A(v+Q\xi)
 +B\bigl(\mathcal K(v+Q\xi),v+Q\xi\bigr)=F,
 \qquad v(0)=x.
\end{align}
Put $S(x,\xi)=v(1)+Q\xi(1)$. Thus $f_\omega(x)=S(x,\omega_0)$ is the time-one map of the solution operator to \eqref{eq:finite-rank-ns},  and with $\Phi(\omega,x)=(\theta\omega,f_\omega x)$ both have exactly the form used in Section~\ref{sec:settings-main}; the kernel \eqref{eq:markov-kernel} is the Navier--Stokes transition kernel $P_1$.

\begin{theorem}
Under \eqref{eq:brownian-hormander}, the time-one transition kernel $P_1$
of \eqref{eq:finite-rank-ns} has a unique stationary probability measure
$\rho$ on $H$. The associated Markovian RDS with stationary law $\rho$
satisfies all the hypotheses of Theorem~\ref{thm:noise-induced-volume-transport}
except possibly \ref{P:positive}. Consequently, under \ref{P:positive},
the conclusions of Theorem~\ref{thm:main-application-NS} hold for this
Brownian forcing.
\end{theorem}

\begin{proof}
The proof proceeds by verifying the hypotheses of Theorem~\ref{thm:noise-induced-volume-transport}. 
\begin{itemize}[leftmargin=*]
\item \emph{Verification of \ref{P:ergodic}.} Under \eqref{eq:brownian-hormander}, the autonomous case of the exponential-mixing theorem in \cite{LiuLu2025} gives a unique stationary probability measure $\rho$ for $P_1$. See also \cite{GHHM18}, where unique ergodicity was proved. By \cite[Theorem~2.1.7(ii)--(iii)]{Arnold}, the one-sided system ( $Y^{+}, \mathbb{P}^{+} \otimes \rho, \Phi^{+}$) is ergodic, proving (P1).

\item \emph{Verification of \ref{P:pesin}.}
The standard regularity theory for the resolving map, applied to \eqref{eq:brownian-pathwise-equation}, gives locally analytic dependence on the initial state and the continuous driving path; see \cite[Section~2.4]{KuksinShirikyan} and the analytic implicit-function argument in \cite[Section~7.3]{KNS20}. In particular, $S$ has continuous state derivatives of every finite order. Positive-time parabolic smoothing makes $D_xS(x,\xi)$ compact on $H$, thus giving the essential exponent $-\infty$ and verifying \eqref{eq:geometric-essential-exponent}. The solution maps and their tangent maps are injective by classical backward uniqueness; see \cite[Chapter~III, Section~6]{Temam1997}.

The random attractor theory for additive two-dimensional Navier--Stokes equations gives a strictly invariant random compact set $K(\omega)$ carrying the canonical sample measures $\mu_{\omega}$ associated with $\rho$ through \Cref{prop:correspondence-Markov-measures}; see \cite[Theorem~7.4]{CrauelFlandoli} and \cite{KuksinShirikyan}. It remains to verify the neighborhood estimate \eqref{eq:geometric-regularity}. Following precisely the same argument as in \cite[Lemma~4.6, Corollary~4.6.1 and the proof of Theorem~4.7]{CFL18}, we have 
\begin{align}\label{eq:brownian-attractor-fourth-moment}
  \E R_K^4<\infty, \quad \text{ where } R_K(\omega):=\sup_{x\in K(\omega)}\|x\|_H. 
\end{align}
We claim that, for $R\ge1$ and $\xi\in\mathscr E$,
\begin{align}\label{eq:brownian-log-jet-bound}
 \log^+\|S(\cdot,\xi)\|_{C^2(B_H(0,R),H)}
 \le C(1+R^2)e^{C\|\xi\|_\infty},
\end{align}
where $\|\xi\|_\infty:=\sup_{0\le t\le1}|\xi(t)|_{\mathbb R^d}$ and $C$ depends only on $\nu$, $F$ and the noise profiles. Put $z=Q\xi$ and $v=w-z$. Since the noise profiles are smooth, the transport cancellation and the usual energy estimate give
\begin{align*}
 \frac{\mathrm d}{\mathrm dt}\|v\|_H^2+\nu\|v\|_{H^1}^2
 \le C(1+\|\xi\|_\infty)\|v\|_H^2+C(1+\|\xi\|_\infty^4).
\end{align*}
Gronwall's inequality therefore yields
\begin{align*}
 C_R:=1+\sup_{\|x\|_H\le R}
 \left(\sup_{0\le t\le1}\|w^x(t)\|_H^2
 +\int_0^1\|w^x(t)\|_{H^1}^2\,\mathrm dt\right)
 \le C(1+R^2)e^{C\|\xi\|_\infty},
\end{align*}
where $w^x$ denotes the solution starting from $x$. The pathwise bounds for the first and second state variations in
\cite[Lemma~4.10(3) and Appendix~A, proof of Lemma~4.10(4)]{HM06} give
\begin{align*}
 \sup_{\|x\|_H\le R}
 \left(\|D_xS(x,\xi)\|+\|D_x^2S(x,\xi)\|\right)
 \le Ce^{CC_R}.
\end{align*}
Together with the state bound, this proves \eqref{eq:brownian-log-jet-bound}. 

Since $B(K(\omega),1)\subset B_H(0,1+R_K(\omega))$, \eqref{eq:brownian-log-jet-bound}, \eqref{eq:brownian-attractor-fourth-moment} and H\"older's inequality yield
\begin{align*}
 \E\log^+\|f_\omega\|_{C^2(B(K(\omega),1),H)}\le C\bigl(\E(1+R_K^2)^2\bigr)^{1/2}
 \bigl(\E e^{2C\|\omega_0\|_\infty}\bigr)^{1/2}<\infty.
\end{align*}
The last factor is finite by the Gaussian exponential integrability of the Brownian supremum. This is exactly \eqref{eq:geometric-regularity}. 

\item \emph{Verification of \ref{N:coordinates}.}
The Cameron--Martin theorem gives $\mathsf C(\ell)=\mathcal U$, verifying \ref{N:coordinates}; see \cite{Bogachev2010}.

\item \emph{Verification of \ref{N:regularity} and
\eqref{eq:main-dense-noise-range}.}
The implicit-function argument for
\eqref{eq:brownian-pathwise-equation} gives $C^2$ dependence on every
finite-dimensional Cameron--Martin slice. The derivative with respect
to the continuous driving path restricts to a bounded linear operator
$\mathbb DS(x,\xi):\mathcal U\to H$ for every $(x,\xi)$, since
$\|h\|_\infty\le\|h\|_{\mathcal U}$; see
\cite[Proposition~4.1 and Corollary~4.3]{HM11}.
More explicitly, writing $w=w^{x,\xi}$, we have
$\mathbb DS(x,\xi)h=v_h(1)$, where
\begin{align*}
 \partial_t v_h+\nu Av_h
 +B(\mathcal Kw,v_h)+B(\mathcal Kv_h,w)
 =Q\dot h,\qquad v_h(0)=0.
\end{align*}
This verifies \ref{N:regularity}.

Under the isometry $h\mapsto\dot h$ from $\mathcal U$ onto
$L^2(0,1;\mathbb R^d)$, the operator $\mathbb DS(x,\xi)$ agrees with the finite-time
Malliavin derivative. Under \eqref{eq:brownian-hormander}, the Malliavin nondegeneracy results of \cite[Theorem~6.7 and Lemma~8.3]{HM11}, together with \cite[Remark~4.18]{GHHM18}, imply that $\overline{\operatorname{Ran}\mathbb DS(x,\xi)}^{\,H}=H$ for every fixed $x\in H$ and $\ell$-almost every $\xi$. Fubini's theorem gives \eqref{eq:main-dense-noise-range}, with its left-hand side equal to one.
\end{itemize}
Thus all the hypotheses of Theorem~\ref{thm:noise-induced-volume-transport}, apart from \ref{P:positive}, have been verified. Under \ref{P:positive}, that theorem proves the Brownian-forcing case of Theorem~\ref{thm:main-application-NS}.
\end{proof}

\subsection{The bounded noise case}\label{sec:bounded-noise-NS}

Consider the Navier--Stokes equation
\begin{align}\label{eq:KS-NS}
 \partial_tu+\nu Au+B(u)=\eta(t),\qquad \nu>0,
\end{align}
in the space $H=L^2_{\mathrm{div},0}(\T^2;\R^2)$ of zero-mean divergence-free velocity fields, where $A=-\Pi\Delta$, $B(u)=\Pi((u\cdot\nabla)u)$, and $\Pi$ is the Leray projection. The external force $\eta$ is the bounded Haar-coloured noise of \cite{KNS20}, described below.

Let $I\subset\mathbb Z^2\setminus\{0\}$ be a finite symmetric set, and let $\mathcal H_I$ be its real Fourier velocity space, with the convention of \cite[Section~6]{KNS20}. Choose an orthonormal basis $\varphi_1,\ldots,\varphi_d$ of $\mathcal H_I$ and put $g_j=b_j\varphi_j$, where $b_j\ne0$. To describe the temporal dependence, put $h_*(t)=1$ on $[0,1)$. For $n\ge0$ and $0\le l<2^n$, let $h_{nl}$ equal $1$ and $-1$ on the left and right halves of $[l2^{-n},(l+1)2^{-n})$, respectively, and vanish elsewhere. Then $h_*$ together with the functions $2^{n/2}h_{nl}$ forms the complete orthonormal Haar basis of $L^2(0,1)$.

Let $\xi$ be a real random variable, and let all the variables $\xi_{j,*,r}$ and $\xi_{j,n,l,r}$, indexed by $1\le j\le d$, $r\in\mathbb Z$, $n\ge0$, and $0\le l<2^n$, be independent copies of $\xi$. Fix $C>0$ and $q>1$. Define the independent unit-time forcing blocks by
\begin{align}\label{eq:KS-Haar-block}
 \eta_r(t)=\sum_{j=1}^d g_j\left(\xi_{j,*,r}h_*(t)
 +C\sum_{n\ge0}(1+n)^{-q}\sum_{l=0}^{2^n-1}\xi_{j,n,l,r}h_{nl}(t)\right),
 \qquad 0\le t<1,
\end{align}
and concatenate them by $\eta(r+t)=\eta_r(t)$.  We impose the following saturation and scalar-density assumptions:
\begin{enumerate}[label=\textup{(KS\arabic*)},leftmargin=3.3em]
\item\label{KS:saturation} $I$ generates $\mathbb Z^2$ and contains non-parallel vectors $m,n$ with $|m|\ne|n|$;
\item\label{KS:scalar-law} the law of $\xi$ has a Lipschitz density $\rho_\xi$ satisfying $0\in\supp\rho_\xi\subset[-1,1]$.
\end{enumerate}
Condition~\ref{KS:saturation} makes $\mathcal H_I$ saturating; see \cite[Definition~4.3 and Proposition~6.1]{KNS20}. Under \ref{KS:scalar-law}, the series in \eqref{eq:KS-Haar-block} converges uniformly in time because $q>1$, and the blocks are uniformly bounded in $L^\infty(0,1;\mathcal H_I)$.

We now identify this system with the setting of Section~\ref{sec:settings-main}. Set $\mathscr E=\mathcal U=L^2(0,1;\mathcal H_I)$, take $\iota=\Id$, and let $\ell$ be the common law of the blocks $\eta_r$. For an arbitrary deterministic block $\zeta\in\mathscr E$, define
\begin{align*}
 S(u_0,\zeta)=u(1;u_0,\zeta),
\end{align*}
where $u(t;u_0,\zeta)$ solves \eqref{eq:KS-NS} on $[0,1]$ with initial state $u_0$ and forcing $\eta(t)=\zeta(t)$. Thus $\zeta$ denotes the forcing argument of the solution map, while $\eta_r$ is a random block with law $\ell$. The map $S$ is defined on all of $H\times\mathscr E$. Under \ref{KS:scalar-law}, $\supp\ell$ is compact and contains the origin; see \cite[Section~5.2]{KNS20}. Take $(\Omega,\Prob)=(\mathscr E^{\mathbb Z},\ell^{\mathbb Z})$ with the left shift $\theta$, and set $f_\omega(u)=S(u,\omega_0)$. Independence of the forcing blocks gives exactly the Markovian RDS of Section~\ref{sec:settings-main}; its transition kernel $P$ is the time-one kernel of \eqref{eq:KS-NS}. 

\begin{theorem}
Under \ref{KS:saturation}--\ref{KS:scalar-law}, equation~\eqref{eq:KS-NS} driven by \eqref{eq:KS-Haar-block} has a unique stationary probability measure $\rho$ for its time-one transition kernel, and the associated Markovian RDS satisfies all the hypotheses of Theorem~\ref{thm:noise-induced-volume-transport} except possibly \ref{P:positive}. Consequently, under \ref{P:positive}, the conclusions of Theorem~\ref{thm:main-application-NS} hold for this bounded forcing.
\end{theorem}

\begin{proof}
We verify the hypotheses of Theorem~\ref{thm:noise-induced-volume-transport}.
\begin{itemize}[leftmargin=*]
\item \emph{Verification of \ref{P:ergodic}.}
Under \ref{KS:saturation}--\ref{KS:scalar-law}, \cite[Theorem~4.4, Remark~4.5 and Section~5.2]{KNS20} gives a unique stationary probability measure $\rho$ for the time-one transition kernel of \eqref{eq:KS-NS} driven by \eqref{eq:KS-Haar-block}. By \cite[Theorem~2.1.7(ii)--(iii)]{Arnold}, the one-sided system $(Y^+,\Prob^+\otimes\rho,\Phi^+)$ is ergodic, proving \ref{P:ergodic}.

\item \emph{Verification of \ref{P:pesin}.}
By \cite[Theorem~7.3]{KNS20}, $S:H\times\mathscr E\to H$ is jointly analytic, with derivatives bounded on bounded subsets. In particular,
\begin{align*}
 \sup_{\zeta\in\supp\ell}\|S(\cdot,\zeta)\|_{C^2(B_H(0,R),H)}<\infty
 \qquad\text{for every }R<\infty.
\end{align*}
The derivative evaluations are jointly Borel, and the local norms are measurable by countable dense evaluations. Positive-time smoothing makes $D_uS(u,\zeta)$ compact, giving $\ell_\alpha=-\infty$ in \eqref{eq:geometric-essential-exponent}. The solution maps and their tangent maps are injective by classical backward uniqueness; see \cite[Chapter~III, Section~6]{Temam1997}.

By \cite[Section~4.1]{KNS20}, there is a common compact absorbing set $\mathcal X\subset H$ carrying $\rho$. Together with the mixing result above, the discrete-time version of \cite[Theorem~4.2.17]{KuksinShirikyan} shows that $K(\omega):=\supp\mu_\omega\subset\mathcal X$ is a strictly invariant random compact set carrying the sample measures. Since $\mathcal X$ is bounded, the preceding uniform $C^2$ estimate gives \eqref{eq:geometric-regularity}. This completes the verification of \ref{P:pesin}.

\item \emph{Verification of \ref{N:coordinates}.}
By independence and \ref{KS:scalar-law}, $L^1$-continuity of translations of the finite-dimensional coordinate densities implies that the algebraic span of the tensor-product Haar basis lies in $\mathsf C(\ell)$. This span is dense in $\mathcal U$, proving \ref{N:coordinates}.

\item \emph{Verification of \ref{N:regularity} and \eqref{eq:main-dense-noise-range}.}
Joint analyticity of $S$ on $H\times\mathscr E$ gives a bounded noise derivative $\mathbb DS(u,\zeta):\mathcal U\to H$ and $C^2$ dependence on every finite-dimensional noise slice, proving \ref{N:regularity}. Under \ref{KS:saturation}, observability and the argument in the proof of \cite[Theorem~4.4]{KNS20} give
\begin{align*}
 \overline{\operatorname{Ran}\mathbb DS(u,\zeta)}^{\,H}=H
 \qquad\text{for every fixed }u\in\mathcal X
 \text{ and }\ell\text{-almost every }\zeta.
\end{align*}
Since $\rho(\mathcal X)=1$, Fubini's theorem gives
\begin{align*}
 (\rho\otimes\ell)\bigl\{(u,\zeta):
 \overline{\operatorname{Ran}\mathbb DS(u,\zeta)}^{\,H}=H\bigr\}=1,
\end{align*}
which implies \eqref{eq:main-dense-noise-range}.
\end{itemize}
Under \ref{P:positive}, Theorem~\ref{thm:noise-induced-volume-transport} now applies.
\end{proof}

\textbf{Use of generative artificial intelligence}.
OpenAI ChatGPT  was used to assist with proof auditing and manuscript preparation. The authors take full responsibility for the mathematical content.

\renewcommand{\bibfont}{\small}

\end{document}